\documentclass[11pt]{article}
\usepackage[a4paper,margin=26mm]{geometry}
\usepackage[T1]{fontenc}
\usepackage{lmodern}
\usepackage{amsmath,amssymb,amsthm,mathtools,mathrsfs,microtype}
\usepackage{tikz}
\usetikzlibrary{arrows.meta,decorations.markings}
\usepackage[colorlinks=true,linkcolor=blue,citecolor=blue,urlcolor=blue]{hyperref}
\numberwithin{equation}{section}
\newtheorem{theorem}{Theorem}[section]
\newtheorem{auxiliaryproposition}{Proposition}[section]
\newtheorem{lemma}[theorem]{Lemma}
\newtheorem{proposition}[theorem]{Proposition}
\newtheorem{corollary}[theorem]{Corollary}
\newtheorem*{conjecture}{Conjecture}
\theoremstyle{remark}
\theoremstyle{definition}\newtheorem{rhproblem}[theorem]{Riemann--Hilbert problem}
\newcommand{\tr}{\operatorname{tr}}
\newcommand{\diag}{\operatorname{diag}}
\newcommand{\Res}{\operatorname*{res}}

\newcommand{\Ai}{\operatorname{Ai}}
\allowdisplaybreaks[2]
\title{The Tracy--Widom distribution for $\beta=2n$ and the matrix Painlev\'e II equation}
\author{
  Dong Wang\thanks{School of Mathematical Sciences, University of Chinese Academy of Sciences, Beijing, P.~R.~China 100049 \newline
    email: \href{mailto:wangdong@wangd-math.xyz}{\protect\nolinkurl{wangdong@wangd-math.xyz}}}
   \and   
    Shuai-Xia Xu\thanks{Institut Franco-Chinois de l’Energie Nucl\'eaire, Sun Yat-sen University, Guangzhou, P.~R.~China 510275 \newline
    e-mail: \href{mailto:xushx3@mail.sysu.edu.cn}{\protect\nolinkurl{xushx3@mail.sysu.edu.cn}}}
}

\begin{document}\maketitle
\begin{abstract}
We study the Tracy--Widom distribution for $\beta=2n$, $n\ge3$, through
a $2n\times2n$ Riemann--Hilbert (RH) problem associated with the matrix
Painlev\'e~II equation. We prove that the RH problem at the physical
coupling $\rho=1/n$ is uniquely solvable for every real $t$, and obtain an
integral representation of $F_{2n}$ involving the Hamiltonian and the trace
of the solution of the matrix Painlev\'e~II equation. We also obtain a
representation in terms of the Hastings--McLeod solution and a solution of an
$n$-component auxiliary linear system. By analyzing a family of RH problems
depending on a coupling parameter, we derive asymptotics for the particles
and Hamiltonian. We then obtain the left- and right-tail asymptotics of
$F_{2n}$, including the constant term in the left tail, thereby proving the
tail formulas conjectured by Borot, Eynard, Majumdar and Nadal and by
Borot and Nadal for $\beta=2n$.
\end{abstract}
\tableofcontents

\section{Introduction}
Our main object is the soft-edge distribution of the largest particle
in the Gaussian $\beta$-ensemble. For $\beta>0$, this ensemble has
joint probability density on $\mathbb R^N$
\begin{equation}\label{intro:beta-ensemble}
 p_{N,\beta}(\lambda_1,\ldots,\lambda_N)
 =\frac1{Z_{N,\beta}}
 \prod_{1\le j<k\le N}|\lambda_j-\lambda_k|^\beta
 \exp\!\left(-\frac\beta4\sum_{j=1}^N\lambda_j^2\right),
\end{equation}
where $Z_{N,\beta}$ is the normalizing integral over $\mathbb R^N$.
If $\lambda_{\max}^{(N)}=\max_{1\le j\le N}\lambda_j$, our convention
throughout is
\begin{equation}\label{intro:Fbeta-limit}
 F_\beta(t)=\lim_{N\to\infty}
 \mathbb P\!\left(N^{1/6}\bigl(\lambda_{\max}^{(N)}-2\sqrt N\bigr)
                  \le t\right),\qquad t\in\mathbb R.
\end{equation}
The existence of this limit for every $\beta>0$ follows from
Ram\'irez, Rider and Vir\'ag \cite[Theorem~1.1]{RRV}.

For $\beta=2$, Tracy and Widom identified $F_2$ with the Fredholm
determinant of the Airy kernel and obtained a Painlev\'e II
representation \cite{TW2}. Let $u$ be the Hastings--McLeod
solution \cite{HM}, characterized by
\begin{equation}\label{intro:HM}
u''(t)=tu(t)+2u(t)^3,\qquad u(t)\sim\Ai(t)\quad(t\to+\infty).
\end{equation}
Then
\begin{equation}\label{intro:F2}
F_2(t)=\exp\!\left(-\int_t^\infty(x-t)u(x)^2\,dx\right).
\end{equation}
Its two tails satisfy
\begin{equation}\label{intro:F2-tails}
\begin{aligned}
\log F_2(t)&=-\frac{|t|^3}{12}-\frac18\log|t|
 +\frac1{24}\log2+\zeta'(-1)+O(|t|^{-3}),
 &&t\to-\infty,\\
F_2(t)&=1-\frac{e^{-4t^{3/2}/3}}{16\pi t^{3/2}}
 \bigl(1+O(t^{-3/2})\bigr),&&t\to+\infty.
\end{aligned}
\end{equation}
Here $\zeta$ denotes the Riemann zeta function. Tracy and Widom
obtained the left-tail expansion up to its constant and conjectured
the value displayed above. The value of this constant was first proved by Deift,
Its and Krasovsky \cite{DIK}.

Tracy and Widom also established the Painlev\'e representations
for $\beta=1,4$ \cite{TW4}. In the common Gaussian normalization
used throughout this paper, these are
\begin{equation}\label{intro:classical-formulas}
\begin{aligned}
F_1(t)&=F_2(t)^{1/2}
 \exp\!\left(-\frac12\int_t^\infty u(x)\,dx\right),\\
F_4(t)&=F_2(2^{2/3}t)^{1/2}
 \cosh\!\left(\frac12\int_{2^{2/3}t}^\infty u(x)\,dx\right).
\end{aligned}
\end{equation}
As $t\to-\infty$, the left tails are
\begin{equation}\label{intro:classical-left}
\begin{aligned}
\log F_1(t)&=-\frac{|t|^3}{24}-\frac{|t|^{3/2}}{3\sqrt2}
 -\frac1{16}\log|t|+\frac12\zeta'(-1)-\frac{11}{48}\log2
 +O(|t|^{-3/2}),\\
\log F_4(t)&=-\frac{|t|^3}{6}+\frac{\sqrt2}{3}|t|^{3/2}
 -\frac1{16}\log|t|+\frac12\zeta'(-1)-\frac{37}{48}\log2
 +O(|t|^{-3/2}).
\end{aligned}
\end{equation}
Baik, Buckingham and DiFranco \cite{BBD} gave another proof of the
constant for $\beta=2$ and determined the constants for $\beta=1,4$.
The right-tail asymptotics for $\beta=1,4$ are
\begin{equation}\label{intro:classical-right}
\begin{aligned}
F_1(t)&=1-\frac{e^{-2t^{3/2}/3}}{4\sqrt\pi\,t^{3/4}}
 \bigl(1+O(t^{-3/2})\bigr),\\
F_4(t)&=1-\frac{e^{-8t^{3/2}/3}}{512\pi t^3}
 \bigl(1+O(t^{-3/2})\bigr),\qquad t\to+\infty.
\end{aligned}
\end{equation}
The right tails for $\beta=1,2,4$ follow from the Painlev\'e
representations and the Airy asymptotics; see also
\cite[Theorem~1.4]{BN}.

Under suitable assumptions, the distributions $F_1$ and $F_2$ also
arise at the spectral edge of real symmetric and complex Hermitian
Wigner matrices, respectively.
Soshnikov established edge universality for a class of Wigner matrices
using the moment method \cite{Soshnikov-edge}. Later, Tao and Vu
proved universality up to the edge by a comparison method
\cite{TaoVu-edge}, while Erd\H{o}s, Yau and Yin obtained edge
universality for generalized Wigner matrices using a local semicircle
law and eigenvalue rigidity \cite{EYY-rigidity}. Beyond random matrix
theory, $F_2$ appears as a
one-point fluctuation law for curved growth in the KPZ universality
class; see the surveys \cite{Deift-universality,Corwin-KPZ} and the
monograph \cite{Forrester-book} for further background.

The distribution $F_\beta$ also describes the soft-edge limit of
more general $\beta$-ensembles. For regular one-cut potentials and
$\beta\geq1$, Bourgade, Erd\H{o}s and Yau established edge universality
in \cite{BEY-edge}. For every $\beta>0$, Krishnapur, Rider and Vir\'ag
proved convergence to the stochastic Airy operator for uniformly
convex polynomial potentials \cite{KRV}. Bekerman, Figalli and
Guionnet proved edge universality for sufficiently smooth regular
one-cut potentials by using transport maps and loop equations
\cite{BFG-transport}. In the discrete setting, Borodin, Gorin and
Guionnet developed the discrete loop-equation framework in
\cite{BGG-discrete}, and Guionnet and Huang established edge
universality for a class of discrete $\beta$-ensembles with
$\beta\geq1$ \cite{GH-discrete}.

A natural problem is to find representations of $F_\beta$ for general
$\beta>0$ analogous to the Tracy--Widom integral formulas in the
classical cases. Dumitriu and Edelman \cite{DE} realized the Gaussian $\beta$-ensemble
\eqref{intro:beta-ensemble} as the eigenvalue distribution of a real
symmetric tridiagonal matrix. Its diagonal entries are independent
$N(0,2/\beta)$ variables, and its positive $(j,j+1)$ entries are
independent $\beta^{-1/2}\chi_{(N-j)\beta}$ variables, independent of
the diagonal entries. This construction provides a matrix model for
every $\beta>0$. Following the proposal of Edelman and Sutton \cite{ES},
Ram\'irez, Rider and Vir\'ag \cite{RRV} showed that the rescaled upper
eigenvalues converge to the negatives of the eigenvalues of the
stochastic Airy operator
\begin{equation}\label{intro:stochastic-airy}
 \mathcal A_\beta=-\frac{d^2}{dy^2}+y+
                  \frac2{\sqrt\beta}\,b'(y),\qquad y>0,
\end{equation}
with Dirichlet condition at $0$, where $b$ is standard Brownian motion.
In particular, if $\Lambda_0$ is the lowest eigenvalue, then
$F_\beta(t)=\mathbb P(-\Lambda_0\le t)$. Gorin and Shkolnikov
later studied the associated stochastic Airy semigroup \cite{GS}.

Bloemendal and Vir\'ag \cite[Theorem~1.7]{BV} characterized $F_\beta$
through a parabolic boundary-value problem. For $\beta>0$, let $F(w,t)$
be the unique bounded solution on $\mathbb R^2$ of
\begin{equation}\label{intro:BV-pde}
 \partial_t F+\frac2\beta\partial_w^2F+(t-w^2)\partial_w F=0,
\end{equation}
subject to
\begin{equation}\label{intro:BV-boundaries}
 \lim_{\substack{w\to+\infty\\t\to+\infty}}F(w,t)=1,
 \qquad
 \lim_{w\to-\infty}F(w,t)=0.
\end{equation}
The second limit holds uniformly for $t$ bounded above. Then
\begin{equation}\label{intro:BV-distribution}
 F_\beta(t)=\lim_{w\to+\infty}F(w,t).
\end{equation}
This characterization also leads to numerical methods for general
$\beta$; see Trogdon and Zhang \cite{TZ}.

An important problem is to determine the asymptotic behavior of
$F_\beta(t)$ as $t\to\pm\infty$ for general $\beta>0$. Using loop
equations and a double-scaling limit of a formal large-$N$ expansion,
Borot, Eynard, Majumdar and Nadal proposed the following conjecture for
the left tail, and Borot and Nadal proposed one for the right tail.

\begin{conjecture}[Borot--Eynard--Majumdar--Nadal \cite{BEMN}]
As $t\to-\infty$,
\begin{equation}\label{intro:general-left}
 \begin{aligned}
 \log F_\beta(t)={}&-\frac\beta{24}|t|^3
  +\frac{\sqrt2}{3}\left(\frac\beta2-1\right)|t|^{3/2}\\
 &+\frac18\left(\frac\beta2+\frac2\beta-3\right)\log|t|
  +\chi_\beta+O(|t|^{-3/2}),
 \end{aligned}
\end{equation}
where
\begin{equation}\label{intro:general-constant}
 \begin{aligned}
 \chi_\beta={}&\frac\beta2\left(\frac1{12}-\zeta'(-1)\right)
 +\frac{\gamma}{6\beta}-\frac14\log(2\pi)
 -\frac12\log\frac\beta2\\
 &+\left[\frac{17}{8}-\frac{25}{24}
 \left(\frac\beta2+\frac2\beta\right)\right]\log2\\
 &+\int_0^\infty\frac{1}{e^{\beta x/2}-1}
 \left(\frac{x}{e^x-1}-1+\frac{x}{2}-\frac{x^2}{12}\right)
 \frac{dx}{x^2}.
 \end{aligned}
\end{equation}
Here $\gamma$ is Euler's constant.
\end{conjecture}

\begin{conjecture}[Borot--Nadal \cite{BN}]
As $t\to+\infty$,
\begin{equation}\label{intro:general-right}
 F_\beta(t)=1-
 \frac{\Gamma(\beta/2)}{2\pi(4\beta)^{\beta/2}}
 t^{-3\beta/4}e^{-2\beta t^{3/2}/3}
 \bigl(1+O(t^{-3/2})\bigr).
\end{equation}
\end{conjecture}

For $\beta=1,2,4$, these conjectures agree with the Painlev\'e
asymptotics in \eqref{intro:F2-tails}, \eqref{intro:classical-left}
and \eqref{intro:classical-right}. For general $\beta>0$, Ram\'irez, Rider and Vir\'ag
\cite[Theorem~1.3]{RRV} proved the leading tail exponents, and Dumaz
and Vir\'ag \cite{DV} determined the exponent of the polynomial factor
in the right tail. Their results give
\begin{equation}\label{intro:leading-tail}
 \begin{aligned}
 \log F_\beta(t)&=-\frac\beta{24}|t|^3+o(|t|^3),
 &&t\to-\infty,\\
 \log\bigl(1-F_\beta(t)\bigr)
 &=-\frac{2\beta}{3}t^{3/2}-\frac{3\beta}{4}\log t+o(\log t),
 &&t\to+\infty.
 \end{aligned}
\end{equation}
For further discussion of gap asymptotics, see Its and Prokhorov
\cite{IP} and Forrester \cite{Forrester-spacing}.

In this paper we focus on even $\beta=2n$, its Calogero--Painlev\'e and
Riemann--Hilbert representations, and its left-tail and right-tail
expansions. We recall that for even positive integers $\beta$, Rumanov
discovered a finite-dimensional integrable structure associated with the
Bloemendal--Vir\'ag equation \cite{Rumanov}. His construction
gives a $2\times2$ Lax pair with $\beta/2$ interacting particles
governed by a Calogero system with a time-dependent quartic potential.
His systems are equivalent, after rescaling and parameter specialization,
to the multi-component Painlev\'e II systems introduced by Takasaki
\cite[Section~V.E.3]{Takasaki}, which we call
the Calogero--Painlev\'e systems. Bertola, Cafasso and Rubtsov
\cite{BCR} established their isomonodromic Lax pair formulations.
Their work provides a Riemann--Hilbert approach to these systems.

Most subsequent progress concerned the special case $\beta=6$.
For $\beta=6$, Rumanov reduced the auxiliary equations to a three-component
linear system with Painlev\'e~II coefficients and obtained a
representation of the logarithmic derivative of $F_6$
\cite{Rumanov-six}. The identification of the solution satisfying the
probabilistic boundary conditions requires further analysis.
Grava, Its, Kapaev and Mezzadri \cite{GIKM} related Rumanov's pair to
the standard Painlev\'e~II Lax pair by a gauge transformation. They
justified the occurrence of the Hastings--McLeod solution and formulated
boundary-value questions for the auxiliary system. Li also studied this
system in the preprint \cite{Li}.

For $\beta=6$, Its and Prokhorov
\cite[Theorem~1.9 and Corollary~1.10]{IP} studied the associated
$6\times6$ RH problem and selected monodromy data for special particle
solutions with the asymptotic behavior stated below. The corresponding
three particles $x_1(t),x_2(t),x_3(t)$ are the eigenvalues of a solution
of matrix Painlev\'e II. They satisfy
\begin{equation}
\ddot x_j=2x_j^3+tx_j-\frac16
-\frac29\sum_{k\ne j}\frac1{(x_j-x_k)^3},\qquad j=1,2,3,
\label{struct:particle-pii}
\end{equation}
and their asymptotic behavior as $t\to\pm\infty$ is given, up to
permutation, by
\begin{equation}\label{global:tail-tplus}
\begin{aligned}
x_1(t)&=\frac1{6t}+O(t^{-7/4}),\\
x_{2,3}(t)&=\frac1{6t}\pm\frac{i}{\sqrt2\,t^{1/4}}
+O(t^{-7/4}),\qquad t\to+\infty,
\end{aligned}
\end{equation}
and
\begin{equation}\label{global:tail-tminus}
\begin{aligned}
x_1(t)&=-\sqrt{\frac{-t}{2}}+\frac{13}{36t}
+O((-t)^{-7/4}),\\
x_{2,3}(t)&=-\sqrt{\frac{-t}{2}}+\frac4{9t}
\pm\frac{i}{2^{3/4}(-t)^{1/4}}
+O((-t)^{-7/4}),\qquad t\to-\infty.
\end{aligned}
\end{equation}
Rumanov's representation relates $F_6$ to the particle solutions
through an integral involving the Calogero--Painlev\'e Hamiltonian and
the sum $x_1+x_2+x_3$ \cite{Rumanov,Rumanov-six,IP}. Thus the
asymptotic behavior of the appropriate particle solutions is relevant
to the tails of $F_6$. For their selected monodromy data, Its and
Prokhorov \cite[Theorem~1.9 and Corollary~1.10]{IP} proved
solvability of the RH problem for sufficiently large $|t|$ and obtained
the asymptotics above. They expected these particles to give the solution
associated with $F_6$ and raised the questions in
\cite[Remark~1.11]{IP}. In the general even-$\beta$ setting, these
questions take the following form:
\begin{enumerate}
\item solvability for every real $t$ of the physical specialization
of RH Problem~\ref{rh:family} at $\rho=1/n$, with the selected monodromy
data, and smooth existence of the corresponding particle solution;
\item identification of the distribution reconstructed from this
particle solution with $F_{2n}$, including uniqueness for the
particle boundary-value problem with asymptotics as $t\to\pm\infty$
and verification of the
global Bloemendal--Vir\'ag conditions;
\item rigorous evaluation of the left-tail constant $\chi$ (denoted by
$\chi_{2n}$ here).
\end{enumerate}
We note that \cite[Remark~1.11]{IP} focuses on the case $\beta=6$,
but Its and Prokhorov also expect the results to hold for all even
$\beta$.

Sheng, Xu and Zhao \cite{SXZ} extended the RH analysis of Its and
Prokhorov to a special $n$-particle solution and obtained asymptotic
expansions of the particles and Hamiltonian as $t\to\pm\infty$. If this
solution gives the Hamiltonian representation of $F_{2n}$, their
results yield the conjectured left-tail expansion through the logarithmic
term. Global RH solvability, the identification with $F_{2n}$ and the
evaluation of the left-tail constant remained open in their work.

In the present paper we formulate a
coupling-dependent RH problem and develop its asymptotic analysis as
$t\to\pm\infty$. At the coupling corresponding to $\beta=2n$, we use
the particle and Hamiltonian asymptotics to study a representation of
$F_{2n}$. We also use the coupling deformation to evaluate the left-tail
constant and identify it with the constant for $F_{2n}$ using the
matrix-to-probability representation. The scalar
representation also gives the right-tail asymptotics independently of
that identification.

\subsection{Statement of the main results}

Let $n\ge3$ and $\rho\in\mathbb C$, and put
\begin{equation}\label{eq:parameters}
 \beta=2n,\qquad \theta=\frac1n-\frac12,\qquad
 \Lambda_\rho=\rho\diag(1,\ldots,1,1-n).
\end{equation}
For $0\le\rho\le1/n$, let $q,p$ be
$n\times n$ matrices satisfying
\begin{equation}\label{eq:matrix}
 q_t=p,\qquad p_t=2q^3+tq+\theta I_n,\qquad [q,p]=\Lambda_\rho.
\end{equation}
We define
\begin{equation}\label{eq:H-and-K}
 H=\tr\left(\frac{p^2}{2}-\frac{q^4}{2}-\frac{tq^2}{2}-\theta q\right).
\end{equation}
Our first result concerns the particle and Hamiltonian asymptotics
for the $\rho$-family.

\begin{theorem}[Asymptotics of the Calogero--Painlev\'e II particles and Hamiltonian]\label{thm:physical-asymptotics}
Fix $n\ge3$, $0\le\rho\le1/n$ and $\theta=1/n-1/2$. There exists
$T_n>0$, independent of $\rho\in[0,1/n]$, such that RH
Problem~\ref{rh:family} is uniquely solvable for every real $t$ with
$|t|>T_n$. Wherever the problem is solvable, let
$q(t;\rho)=-i(m_1(t;\rho))_{12}$, where the subscripts $12$
denote the upper-right $n\times n$ block of the $2n\times2n$ coefficient
$m_1$ in \eqref{eq:infinity}, and let $x_j(t;\rho)$ be the eigenvalues of
$q(t;\rho)$. For $0<\rho\le1/n$, the particles have the expansions
\begin{align}
 x_j(t;\rho)={}&-i\sqrt{\frac\rho2}\,u_jt^{-1/4}-\frac\theta t
 -\frac{i\rho^{3/2}}{16\sqrt2}\bigl(u_j^3+3(2n-3)u_j\bigr)t^{-7/4}\notag\\
 &-\frac{\rho\theta}{3}\bigl(u_j^2+8(n-1)\bigr)t^{-5/2}
 +O(t^{-13/4}),\quad t\to+\infty,\label{eq:main-family-particle-plus}\\
 x_j(t;\rho)={}&-\sqrt{\frac{|t|}{2}}
 +\frac{i\sqrt\rho\,u_j}{2^{3/4}|t|^{1/4}}
 -\left(\frac\theta2+\frac{\rho(u_j^2+8n-8)}{12}\right)|t|^{-1}\notag\\
 &-\frac{i\sqrt\rho}{144\,2^{1/4}}
 \bigl(5\rho u_j^3+((70n-73)\rho+54\theta)u_j\bigr)|t|^{-7/4}
 +O(|t|^{-5/2}),\quad t\to-\infty,\label{eq:main-family-particle-minus}
\end{align}
where $u_1,\ldots,u_n$ are the zeros of the monic Hermite polynomial
$\operatorname{He}_n$ of degree $n$, orthogonal with respect to the
weight function $e^{-x^2/2}$ on $\mathbb R$.
For $0\le\rho\le1/n$, the associated Hamiltonian satisfies
\begin{align}
 H(t;\rho)&=\frac{n(n-1)\rho}{2}\sqrt t
 +\left(\frac{n\theta^2}{2}
 -\frac{n(n-1)(2n-3)\rho^2}{8}\right)\frac1t
 +O(t^{-5/2}),\quad t\to+\infty,\label{eq:main-family-H-plus}\\
 H(t;\rho)&=\frac{nt^2}{8}
 +\frac{n}{\sqrt2}\bigl(\theta+(n-1)\rho\bigr)\sqrt{|t|}\notag\\
 &\quad+\left(\frac n{16}+\frac{n\theta^2}{4}
 +\frac{3n(n-1)\rho\theta}{4}
 +\frac{n(n-1)^2\rho^2}{2}\right)\frac1{|t|}
 +O(|t|^{-7/4}), \label{eq:main-family-H-minus}
\end{align}
 as $t\to-\infty$. The error terms are uniform on compact subintervals of
$(0,1/n]$ and hold with differentiated remainders in smaller time
sectors. At $\rho=0$, the particles coalesce: $x_j(t;0)=-u_{\mathrm{HM}}(t)$,
where $u_{\mathrm{HM}}$ is the generalized Hastings--McLeod solution satisfying
\begin{equation}
 u_{\mathrm{HM}}''=2u_{\mathrm{HM}}^3+tu_{\mathrm{HM}}-\theta.
\end{equation}
\end{theorem}
For $\beta=6$ and $\rho=1/3$, the displayed coefficients in
\eqref{eq:main-family-particle-minus} and
\eqref{eq:main-family-particle-plus} agree, up to a permutation of
the particles, with \cite[(1.20) and (1.24)]{IP}, respectively.

Our second result expresses $F_{2n}$ in terms of the Hamiltonian $H$
and the trace of $q$ associated with the RH problem.
\begin{theorem}[Integral representation of the $\beta=2n$ Tracy--Widom distribution]\label{thm:structure}
Let $n\ge3$. The solution $\Psi(z;t,\rho)$ of
RH Problem~\ref{rh:family} corresponding to $\rho=1/n$ exists and is
unique for every $t\in\mathbb R$. The associated Hamiltonian $H$ and
particles $x_j$ satisfy the asymptotic formulas in
Theorem~\ref{thm:physical-asymptotics} with $\rho=1/n$. We have 
\begin{equation}\label{eq:conditional-physical}
 F_{2n}(-2^{-1/3}t)
 =\exp\!\left(\int_{-\infty}^t
 \left(H(v)-\frac n8v^2+\frac12\tr q(v)\right)dv\right),
 \qquad t\in\mathbb R.
\end{equation}
The integrand $H(t)-\frac n8t^2+\frac12\tr q(t)$ is real analytic on
$\mathbb R$ and belongs to $L^1((-\infty,b])$ for every real $b$.
In particular, the integral converges absolutely.
\end{theorem}


The following proposition gives another integral representation of $F_{2n}$
in terms of the Hastings--McLeod solution of Painlev\'e~II and a solution
of an auxiliary system of ordinary differential equations. 
\begin{auxiliaryproposition}[A scalar Hastings--McLeod representation]\label{thm:scalar-physical}
Let $n\ge3$, let $u$ be the positive Hastings--McLeod solution \eqref{intro:HM}, and put
$\Omega=u^4+su^2-(u')^2$. Let $(a_0,\ldots,a_{n-2},b_0)$ be the
solution of \eqref{eq:aux-a}--\eqref{eq:aux-b} selected by
\eqref{eq:forced-class}, and let $r_j$ be the differential polynomials
defined by \eqref{eq:sec52-ratio}. Then
\begin{equation}
 F_{2n}(n^{-2/3}s)=
 \exp\!\left(\frac1n\int_s^\infty\Omega(v)\,dv\right)
 \left(b_0(s)-\sum_{k=1}^{n-2}a_k(s)r_k(s)\right).
\end{equation}
\end{auxiliaryproposition}


The next result proves the conjectured asymptotic formulas
\eqref{intro:general-left} and \eqref{intro:general-right} for
$\beta=2n$.
\begin{theorem}[Large-gap expansions]\label{thm:tail}
Let $n\ge3$. As $t\to-\infty$,
\begin{equation}\label{eq:tail-conditional}
 \log F_{2n}(t)=-\frac n{12}|t|^3
 +\frac{\sqrt2(n-1)}3|t|^{3/2}
 +\frac{n+n^{-1}-3}{8}\log|t|+\chi_{2n}
 +O(|t|^{-3/2}),
\end{equation}
where
\begin{equation}\label{eq:chi-conjecture}
 \begin{split}
 \chi_{2n}={}&\frac{\zeta'(-1)}n
 -\sum_{j=1}^{n-1}\frac jn\log\Gamma\!\left(\frac jn\right)
 +\frac{n-1}{4}\log(2\pi)
 -\frac{6n+1}{12n}\log n\\
 &+\left(\frac{17}{8}-\frac{25}{24}(n+n^{-1})\right)\log2.
 \end{split}
\end{equation}
As $t\to+\infty$, the right tail satisfies
\begin{equation}\label{eq:main-right-tail}
 F_{2n}(t)=1-\frac{\Gamma(n)}{2\pi(8n)^n}\,
 t^{-3n/2}e^{-4nt^{3/2}/3}\left(1+O(t^{-3/2})\right).
\end{equation}
\end{theorem}
For $\beta=2n$, the expression for $\chi_{2n}$ in
\eqref{eq:chi-conjecture} is equivalent to the integral formula
\eqref{intro:general-constant}. This equivalence follows from the
evaluation by Borot, Eynard, Majumdar and Nadal
\cite[Appendix~C, (C.9) and (C.23)]{BEMN}; their parameter $\beta$
equals $n$ in our convention.

\subsection{Organization of the paper}
Section~\ref{sec:RH} introduces a family of $2n\times2n$ RH problems
with coupling parameter $\rho$, derives the associated matrix and particle
Painlev\'e~II equations and a differential identity for the Hamiltonian, and constructs
the polynomial Bloemendal--Vir\'ag pair.
Section~\ref{sec:steepest} studies the asymptotics of the RH problem
as $t\to\pm\infty$. Section~\ref{sec:physical-asymptotics} proves
Theorems~\ref{thm:physical-asymptotics} and~\ref{thm:tail}. For the
left-tail constant, we vary $\rho$ from $0$ to $1/n$ using the differential
identity \eqref{eq:early-action-variation}; the value at $\rho=0$
follows from the regularized
integrals of the generalized Hastings--McLeod solution \cite{DXZ}.
The right tail follows from Proposition~\ref{thm:scalar-physical} and
the asymptotic expansions obtained from the Airy function and the
auxiliary system. Section~\ref{sec:dressing} uses the RH asymptotics
to identify the polynomial pair constructed from scalar Painlev\'e~II
with the RH pair and proves the probabilistic identification in
Theorem~\ref{thm:structure}.
Appendix~\ref{app:local-models} gives the local parametrix models.
Appendix~\ref{app:positive-jumps} contains estimates for the positive-tail auxiliary system and the proof of Lemma~\ref{lem:physical-meromorphic}.

\subsection*{Acknowledgements}

Dong Wang was partially supported by the National Natural Science Foundation of China under grant number 12271502, and the University of Chinese Academy of Sciences start-up grant 118900M043. Shuai-Xia Xu was partially supported by the National Natural Science Foundation of China under grant numbers 12431008, 12371257 and 11971492. 

GPT-6 Astra, GPT-6.2 Astra and GPT-6.2 Astra (OpenAI) were used as a writing tool to resolve some technicalities. 
The authors provided the mathematical content and verified all AI-assisted output against independent checks. The authors take full responsibility for the accuracy and integrity of all content, including AI-assisted portions.

\section{The RH problem and matrix Painlev\'e II equation}\label{sec:RH}
\subsection{Formulation of the RH problem}
We formulate a family of $2n\times2n$ RH problems with coupling parameter
$\rho$; cf.\ \cite{BCR,IP}.
\label{sec:explicit-Stokes}
With $n$ and $\theta$ as in \eqref{eq:parameters}, we define the matrices
entering the Stokes matrices, extending the data of \cite{IP}. Set
\begin{equation}\label{eq:stokes-parameters}
 d=e^{\pi i\rho},\quad k=-e^{-\pi i\theta},\quad
 D=\diag(d,\ldots,d,d^{-(n-1)}),
\end{equation}
and write $E_{jk}$ for the matrix units and
$\sigma_3=\diag(1,-1)$. Define
\begin{equation}\label{eq:stokes-ABC}
 \begin{aligned}
 A&=\begin{pmatrix}
 kd^{-1}&0&\cdots&0&0\\
 d^{-2}-1&kd^{-3}&\ddots&\vdots&\vdots\\
 0&d^{-4}-1&\ddots&0&0\\
 \vdots&\ddots&\ddots&kd^{-(2n-3)}&0\\
 0&\cdots&0&d^{-2(n-1)}-1&kd^{-(n-1)}
 \end{pmatrix},\\[2mm]
 B&=\begin{pmatrix}
 0&1&0&\cdots&0\\
 0&0&1&\ddots&\vdots\\
 \vdots&\ddots&\ddots&\ddots&0\\
 0&\cdots&0&0&1\\
 0&\cdots&\cdots&0&0
 \end{pmatrix},\\[2mm]
 C&=\begin{pmatrix}
 -k^{-1}d&0&\cdots&0&0\\
 d^2-1&-k^{-1}d^3&\ddots&\vdots&\vdots\\
 0&d^4-1&\ddots&0&0\\
 \vdots&\ddots&\ddots&-k^{-1}d^{2n-3}&0\\
 0&\cdots&0&d^{2(n-1)}-1&-k^{-1}d^{n-1}
 \end{pmatrix}.
 \end{aligned}
\end{equation}
We characterize $\Psi(z;t,\rho)$ by the following RH problem.
\begin{rhproblem}[$\rho$-dependent $2n\times2n$ problem]\label{rh:family}
Fix $n\ge3$ and $\theta=1/n-1/2$. Let $\Gamma_j$ be the ray
$\arg z=(2j-1)\pi/6$, $j=1,\ldots,6$; see Figure~\ref{fig:family-rh-contour}.
Orient the rays and the negative real axis away from the origin; the $+$ side of each contour
lies to its left. For fixed $t$ and $\rho$, seek a $2n\times2n$
matrix $\Psi$ with the following properties:
\begin{enumerate}
\renewcommand{\labelenumi}{(\alph{enumi})}
\item $\Psi$ is analytic off the six rays and the negative real axis.
\item The boundary values of $\Psi$ satisfy
\begin{equation}
 \Psi_+(z)=\Psi_-(z)S_j,\quad z\in\Gamma_j,\qquad
 \Psi_+(z)=\Psi_-(z)e^{-2\pi i(I_2\otimes\Lambda_\rho)},
 \quad z\in\mathbb R_-.
\end{equation}
The Stokes matrices are
\begin{equation}\label{eq:special-Stokes}
 \begin{aligned}
 S_1&=U(A),&S_2&=N(B),&S_3&=U(C),\\
 S_4&=N(DAD^{-1}),&S_5&=U(DBD^{-1}),&
 S_6&=N(DCD^{-1}).
 \end{aligned}
\end{equation}
where
\begin{equation}
 U(X)=\begin{pmatrix}I_n&X\\0&I_n\end{pmatrix},\qquad
 N(X)=\begin{pmatrix}I_n&0\\X&I_n\end{pmatrix}.
\end{equation}
For an $m\times p$ matrix $X=(x_{jk})$ and an $n\times q$ matrix $Y$,
the Kronecker product is the $mn\times pq$ block matrix
\begin{equation}
 X\otimes Y=\begin{pmatrix}
 x_{11}Y&\cdots&x_{1p}Y\\
 \vdots&\ddots&\vdots\\
 x_{m1}Y&\cdots&x_{mp}Y
 \end{pmatrix}.
\end{equation}
\item As $z\to\infty$ in each sector,
\begin{equation}\label{eq:infinity}
 \Psi(z)=\left(I_{2n}+\frac{m_1}{z}+O(z^{-2})\right)
 z^{I_2\otimes\Lambda_\rho}e^{\Theta(z,t)}.
\end{equation}
Here
\begin{equation}
 \Theta(z,t)=\frac i2\left(\frac{z^3}{3}+tz\right)\diag(I_n,-I_n),
\end{equation}
and the powers use the branch $-\pi<\arg z<\pi$.
\item As $z\to0$ in each sector,
\begin{equation}
 \Psi(z)=G(z)z^{-\theta\diag(I_n,-I_n)}E(z;\rho),
\end{equation}
where $G$ is analytic and invertible at zero. The connection matrix
$E(z;\rho)$ is piecewise constant in $z$ and independent of $t$. Its
value in $|\arg z|<\pi/6$ is denoted by $E(\rho)$, and its values in
the other sectors are determined by the jump conditions. The power uses
the same branch as at infinity.
\end{enumerate}
\end{rhproblem}
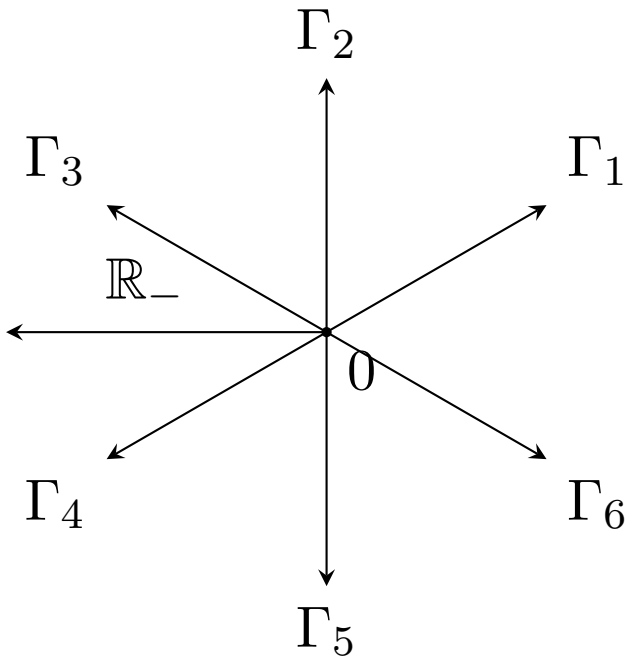
\begin{figure}[htbp]
\centering
\begin{tikzpicture}[>=stealth,scale=.8]
 \draw[->] (0,0) -- (30:2.1);
 \draw[->] (0,0) -- (90:2.1);
 \draw[->] (0,0) -- (150:2.1);
 \draw[->] (0,0) -- (210:2.1);
 \draw[->] (0,0) -- (270:2.1);
 \draw[->] (0,0) -- (330:2.1);
 \draw[->] (0,0) -- (180:2.65);
 \fill (0,0) circle (1.2pt);
 \node[below right] at (0,0) {$0$};
 \node[above right] at (30:2.1) {$\Gamma_1$};
 \node[above] at (90:2.1) {$\Gamma_2$};
 \node[above left] at (150:2.1) {$\Gamma_3$};
 \node[below left] at (210:2.1) {$\Gamma_4$};
 \node[below] at (270:2.1) {$\Gamma_5$};
 \node[below right] at (330:2.1) {$\Gamma_6$};
 \node[above] at (-1.5,0) {$\mathbb R_-$};
\end{tikzpicture}
\caption{Jump contour for RH Problem~\ref{rh:family}}
\label{fig:family-rh-contour}
\end{figure}
\begin{proposition}[Cyclic condition]\label{prop:cyclic}
For $n\ge3$ and every complex $\rho$, the matrices
\eqref{eq:special-Stokes} satisfy the cyclic condition
\begin{equation}\label{eq:cyclic}
 S_1S_2S_3e^{-2\pi i(I_2\otimes\Lambda_\rho)}S_4S_5S_6
 =E^{-1}e^{2\pi i\theta\diag(I_n,-I_n)}E,
\end{equation}
where $E=E(\rho)$ is the holomorphic connection matrix satisfying
\eqref{eq:cyclic}, normalized by \eqref{eq:origin-frame-minor}.
\end{proposition}
\begin{proof}
Put
\begin{equation}\label{eq:reflection-matrix-J}
 J=\begin{pmatrix}0&I_n\\I_n&0\end{pmatrix},\qquad
 \mathcal R=S_1S_2S_3(I_2\otimes D^{-1})J.
\end{equation}
Since $e^{-2\pi i(I_2\otimes\Lambda_\rho)}=I_2\otimes D^{-2}$, the
second row of \eqref{eq:special-Stokes} gives
\begin{equation}\label{eq:R-square}
 \mathcal R^2=S_1S_2S_3e^{-2\pi i(I_2\otimes\Lambda_\rho)}S_4S_5S_6.
\end{equation}
Direct multiplication of the matrices in \eqref{eq:special-Stokes}
gives
\begin{equation}\label{eq:R-poly}
 \mathcal R-\mathcal R^{-1}=(k-k^{-1})I_{2n}.
\end{equation}
The eigenvalues of $\mathcal R$ are $k$ and $-k^{-1}$.
Writing $\mathcal R=\bigl(\begin{smallmatrix}X&Y\\Z&W\end{smallmatrix}\bigr)$,
note that $Y=(I_n+AB)D^{-1}$ has $\det Y=d^{-n(n-1)}\ne0$.
By \eqref{eq:R-poly}, the $12$ block of
$\mathcal R^2-(k-k^{-1})\mathcal R-I_{2n}=0$ gives
$X+YWY^{-1}=(k-k^{-1})I_n$.
Taking traces yields $\tr\mathcal R=n(k-k^{-1})$,
so each eigenvalue has multiplicity $n$. Their squares are the distinct eigenvalues
$e^{-2\pi i\theta}$ and $e^{2\pi i\theta}$. Hence we can choose an
invertible matrix $E$ satisfying \eqref{eq:cyclic}.

We now construct explicitly a choice of $E$ that is holomorphic in
$\rho$. Define
\[
 \Pi_+=\frac{\mathcal R^2-e^{-2\pi i\theta}I_{2n}}
 {e^{2\pi i\theta}-e^{-2\pi i\theta}},\quad
 \Pi_-=I_{2n}-\Pi_+.
\]
These are the rank-$n$ spectral projectors onto the eigenspaces of
$\mathcal R^2$ with eigenvalues $e^{2\pi i\theta}$ and
$e^{-2\pi i\theta}$, respectively. They satisfy
\[
 \begin{gathered}
 \Pi_\pm^2=\Pi_\pm,\qquad
 \Pi_+\Pi_-=\Pi_-\Pi_+=0,\qquad
 \Pi_++\Pi_-=I_{2n},\\
 \mathcal R^2\Pi_\pm=e^{\pm2\pi i\theta}\Pi_\pm.
 \end{gathered}
\]
To construct $E$, we project the first $n$ coordinate vectors onto
these eigenspaces and set
\begin{equation}
 E^{-1}=\left[\Pi_+\binom{I_n}{0},
                \Pi_-\binom{I_n}{0}\right].
\end{equation}
The $21$ block of $\mathcal R^2$ is $(k-k^{-1})(I+BC)D^{-1}$, so
\begin{equation}\label{eq:origin-frame-det}
 \det E^{-1}=\frac{(-1)^n e^{\pi i\rho n(n-1)}}{(2\sin(\pi/n))^n}\ne0,
\end{equation}
and $E$ is well defined.
Moreover $\mathcal R^2=E^{-1}e^{2\pi i\theta\diag(I_n,-I_n)}E$ and
\begin{equation}\label{eq:origin-frame-minor}
 E\binom{I_n}{0}=\binom{I_n}{I_n},\qquad
 \begin{pmatrix}I_n&0\end{pmatrix}E\binom{I_n}{0}=I_n.
\end{equation}
\end{proof}

\subsection{Matrix Painlev\'e II and the particle system}
The following Lax pair is associated with the matrix Painlev\'e II
equation; see Bertola, Cafasso and Rubtsov \cite{BCR}.
\begin{proposition}[Lax pair]\label{prop:RH-reduction}
Let $n\ge3$, $q=-i(m_1)_{12}$ and $p=q_t$, where $m_1$ is given by
\eqref{eq:infinity}. The solution of RH Problem~\ref{rh:family} satisfies
\begin{equation}
 \Psi_z=\mathcal U\Psi,\qquad \Psi_t=\mathcal B\Psi,
\end{equation}
where
\begin{equation}\label{eq:Lax}
 \begin{aligned}
 \mathcal U&=\begin{pmatrix}
 \frac i2(z^2+t)I_n+iq^2&zq-ip-\theta I_n/z\\
 zq+ip-\theta I_n/z&-\frac i2(z^2+t)I_n-iq^2
 \end{pmatrix},\\
 \mathcal B&=\begin{pmatrix}izI_n/2&q\\q&-izI_n/2\end{pmatrix}.
 \end{aligned}
\end{equation}
Writing $a=(m_1)_{11}$ for the upper-left $n\times n$ block in
\eqref{eq:infinity}, we have
\begin{equation}\label{eq:m1-reflection}
 m_1=-Jm_1J=\begin{pmatrix}a&iq\\-iq&-a\end{pmatrix}.
\end{equation}
The diagonal block $a$ satisfies
\begin{equation}\label{eq:infinity-recursion}
 a+[\Lambda_\rho,a]=-i(q^4-p^2+tq^2+2\theta q),\qquad
 a_t=-iq^2.
\end{equation}
The matrices $q,p$ satisfy the matrix Painlev\'e II equations
\eqref{eq:matrix}.
\end{proposition}
\begin{proof}
Define
\begin{equation}\label{eq:Psi-reflection}
 \widehat\Psi(z)=
 \begin{cases}
 J\Psi(-z)J (I_2\otimes D),&\Im z>0,\\
 J\Psi(-z)J (I_2\otimes D^{-1}),&\Im z<0.
 \end{cases}
\end{equation}
By \eqref{eq:special-Stokes}, $\widehat\Psi$ satisfies the same jump
conditions as $\Psi$. At infinity,
\begin{equation}
 \widehat\Psi(z)=\left(I_{2n}-\frac{Jm_1J}{z}+O(z^{-2})\right)
 z^{I_2\otimes\Lambda_\rho}e^{\Theta(z,t)}.
\end{equation}
The cyclic condition gives the same behavior at the origin. Uniqueness therefore gives $\widehat\Psi=\Psi$, and comparison
at infinity proves \eqref{eq:m1-reflection}.

Next, we derive the Lax pair.  Let $E$ be the connection matrix in
the sector just above the positive axis. The connection matrix
$E_{\rm opp}$ in the opposite sector satisfies
$E_{\rm opp}J(I_2\otimes D)=E\mathcal R^{-1}$, where
$\mathcal R=S_1S_2S_3(I_2\otimes D^{-1})J$. The construction of $E$ in the
proof of Proposition~\ref{prop:cyclic} gives
\begin{equation}
 E\mathcal R^{-1}E^{-1}
 =\diag(e^{-i\pi\theta}I_n,-e^{i\pi\theta}I_n).
\end{equation}
The reflection identity and the behavior of $\Psi$ at zero therefore
give $G(0)=JG(0)\diag(I_n,-I_n)$. Consequently,
\begin{equation}
 \operatorname*{Res}_{z=0}(\Psi_z\Psi^{-1})
 =-\theta G(0)\diag(I_n,-I_n)G(0)^{-1}=-\theta J.
\end{equation}
The logarithmic derivatives $\Psi_z\Psi^{-1}$ and
$\Psi_t\Psi^{-1}$ have no jumps. Their behavior at infinity and at the
origin therefore determines them as a quadratic polynomial with a
simple pole at zero and a linear polynomial, respectively. Expanding
\eqref{eq:infinity} and using \eqref{eq:m1-reflection} gives
\eqref{eq:Lax}, with $p=q_t$ and $[q,p]=\Lambda_\rho$. The compatibility
condition then gives \eqref{eq:matrix}.

To obtain \eqref{eq:infinity-recursion}, work in a sector at infinity
and put $D_*=\Psi_{21}\Psi_{11}^{-1}$ and
$M=\Psi_{11}e^{-\Theta_{11}}z^{-\Lambda_\rho}=I_n+a/z+O(z^{-2})$.
The block equation
\[
 (D_*)_z=\mathcal U_{21}+\mathcal U_{22}D_*
          -D_*\mathcal U_{11}-D_*\mathcal U_{12}D_*
\]
gives, by comparing the coefficients of $z,1,z^{-1}$,
\[
 D_*=-\frac{iq}{z}+\frac{p}{z^2}
      +\frac{i(q^3+tq+\theta I_n)}{z^3}+O(z^{-4}).
\]
The first block row of \eqref{eq:Lax} now yields $M_t=qD_*M$ and
\[
 M_z=\left(\frac{\Lambda_\rho}{z}
  +\frac{i(q^4-p^2+tq^2+2\theta q)}{z^2}+O(z^{-3})\right)M
  -\frac{M\Lambda_\rho}{z}.
\]
Comparison at orders $z^{-1}$ in $M_t$ and $z^{-2}$ in $M_z$ proves
the two identities.
\end{proof}

For $\rho\ne0$, suppose that $q$ has distinct eigenvalues
$x_1,\ldots,x_n$. In an eigenbasis of $q$, the rank-one projector
$(\rho I_n-[q,p])/(n\rho)$ has diagonal entries $1/n$. A diagonal
rescaling of the eigenvectors brings it to $ee^T/n$, where
$e=(1,\ldots,1)^T$. The commutator relation in \eqref{eq:matrix}
then gives, for $j\ne k$,
\begin{equation}
 (x_j-x_k)p_{jk}=[q,p]_{jk}=-\rho,\qquad
 p_{jk}=-\frac{\rho}{x_j-x_k}.
\end{equation}
Write $q=UXU^{-1}$, where $X=\diag(x_1,\ldots,x_n)$, and put
$\Omega=U^{-1}U_t$. The relation $q_t=p$ gives
\begin{equation}
 \dot x_j=p_{jj},\qquad
 \Omega_{jk}=\frac{p_{jk}}{x_k-x_j},\quad j\ne k,
\end{equation}
where $p_{jk}$ are the entries of $U^{-1}pU$. Differentiating
$U^{-1}pU$ and using \eqref{eq:matrix}, we obtain
\begin{equation}
 \ddot x_j=(p_t)_{jj}+[U^{-1}pU,\Omega]_{jj}
 =(p_t)_{jj}+2\sum_{k\ne j}\frac{p_{jk}p_{kj}}{x_j-x_k}.
\end{equation}
Here $(p_t)_{jj}$ is the $jj$ entry of $p_t$ in the same eigenbasis.
Hence the particles satisfy
\begin{equation}\label{eq:particle}
 \ddot x_j=2x_j^3+tx_j+\theta
 -2\rho^2\sum_{k\ne j}\frac1{(x_j-x_k)^3}.
\end{equation}
For $\rho=0$ the commutator vanishes, so on any interval of simple
spectrum the particle equations decouple. For the RH solution at
$\rho=0$ the eigenvalues in fact coincide
(Proposition~\ref{prop:zero-reference}); we use the matrix formula
\eqref{eq:H-and-K} in this case.

Let $\mathcal F_\infty=\Psi e^{-\Theta}z^{-I_2\otimes\Lambda_\rho}$.
The Jimbo--Miwa--Ueno residue formula \cite{JMU,BCR,IP} gives
\begin{equation}\label{eq:JMU-definition}
 \partial_t\log\tau_{\rm JMU}
 =-\Res_{z=\infty}\tr\!\left(\mathcal F_\infty^{-1}
      (\mathcal F_\infty)_z\,\partial_t\Theta\right)
 =-i\tr a=2H.
\end{equation}
The last two equalities follow from \eqref{eq:m1-reflection} and the
trace of \eqref{eq:infinity-recursion}, respectively. When $q$ has
simple spectrum, the matrix Hamiltonian \eqref{eq:H-and-K} becomes
\begin{equation}\label{eq:particle-H}
 H=\sum_{j=1}^n\left(\frac{\dot x_j^2}{2}-\frac{x_j^4}{2}
 -\frac{t x_j^2}{2}-\theta x_j\right)
 -\rho^2\sum_{j<k}\frac1{(x_j-x_k)^2}.
\end{equation}
In the canonical variables $(x_k,y_k)=(x_k,\dot x_k)$, the particle system
\eqref{eq:particle} is equivalent to Hamilton's equations for
\eqref{eq:particle-H}:
\begin{equation}
 \begin{aligned}
 x_k'&=\frac{\partial H}{\partial y_k}=y_k,\\
 y_k'&=-\frac{\partial H}{\partial x_k}
 =2x_k^3+tx_k+\theta
 -2\rho^2\sum_{j\ne k}\frac1{(x_k-x_j)^3}.
 \end{aligned}
\end{equation}

\subsection{A differential identity for the Hamiltonian}
Following Its and Prokhorov \cite[Section~2]{IP-action} and 
Its, Lisovyy and Prokhorov \cite{ILP}, we derive a differential identity
for the Hamiltonian.

\begin{lemma}\label{lem:early-action}
Let $q=-i(m_1)_{12}$ and $p=q_t$, where $m_1$ is given by
\eqref{eq:infinity}. Then
\begin{equation}\label{eq:early-action-identity}
 H+\theta\tr q=\tr(pq_t)-H
 +\frac13\partial_t\bigl(2tH-\tr(pq)\bigr)
\end{equation}
and
\begin{equation}\label{eq:early-action-variation}
 \partial_\rho H+\theta\partial_\rho\tr q=\partial_t\!\left[\tr(p\partial_\rho q)+\frac13\partial_\rho\bigl(2tH-\tr(pq)\bigr)\right].
\end{equation}
\end{lemma}
\begin{proof}
The matrix Painlev\'e II equations and cyclicity of the trace give
\begin{equation}
 H_t=-\frac12\tr q^2,\qquad
 \partial_t\tr(pq)=\tr(p^2+2q^4+tq^2+\theta q).
\end{equation}
Consequently
\begin{equation}
 \begin{aligned}
 \partial_t\bigl(2tH-\tr(pq)\bigr)
 &=2H+2tH_t-\partial_t\tr(pq)\\
 &=-3\tr(q^4+tq^2+\theta q).
 \end{aligned}
\end{equation}
Together with $q_t=p$, these identities prove
\eqref{eq:early-action-identity}. With $\theta$ fixed, the matrix
Hamiltonian has no explicit dependence on $\rho$, and
\begin{equation}
 \begin{aligned}
 \partial_\rho H&=\tr(p\partial_\rho p-p_t\partial_\rho q),\\
 \partial_\rho\bigl(\tr(pq_t)-H\bigr)
 &=\partial_t\tr(p\partial_\rho q).
 \end{aligned}
\end{equation}
Differentiating \eqref{eq:early-action-identity} with respect to
$\rho$ gives \eqref{eq:early-action-variation}.
\end{proof}

\subsection{The infinity resonance}
Write $\Lambda=\Lambda_{1/n}$, with $\Lambda_\rho$ as in
\eqref{eq:parameters}.
\begin{proposition}\label{prop:resonance}
Let $\rho=1/n$, and let $q,p$ be given by
Proposition~\ref{prop:RH-reduction}. Define
\begin{equation}\label{eq:N}
 N=q^4-p^2+tq^2+2\theta q.
\end{equation}
Then we have 
\begin{equation}\label{eq:infinity-resonance-conditions}
 N_{nj}=0,\qquad 1\le j<n,
\end{equation}
and
\begin{equation}\label{eq:infinity-resonance-conservation}
 \frac{d}{dt}N_{nj}=0,\qquad 1\le j<n.
\end{equation}
\end{proposition}
\begin{proof}
By \eqref{eq:infinity-recursion} at $\rho=1/n$, the multiplier of $a_{nj}$ is
$1+\Lambda_{nn}-\Lambda_{jj}=0$ for $j<n$, so $N_{nj}=0$.
Differentiation of \eqref{eq:N} in the displayed order gives
\begin{equation}
 N_t=q^2+[\Lambda,q^2].
\end{equation}
Its $(n,j)$ entries vanish for $j<n$, proving both assertions.
\end{proof}

\subsection{Cyclic coordinates and the Bloemendal--Vir\'ag pair}\label{sec:scalar}
\subsubsection{Cyclic coordinates}\label{sec:cyclic-coordinates}
Put $c_n=(2n)^{1/3}$ and set
\begin{equation}\label{eq:scales}
 s=-n(2n)^{-1/3}t.
\end{equation}
Let $\ell=e_n^T$ and $A=-c_nq$, and suppose that
$\ell,\ell A,\ldots,\ell A^{n-1}$ are linearly independent.
For the physical solution at $\rho=1/n$, these rows are linearly
independent for all sufficiently large $|s|$; see
Section~\ref{sec:physical-P-tails}.
Let $P$ be the characteristic polynomial of $A$, and let $V$ be the
polynomial of degree less than $n$ determined by the second identity below:
\begin{subequations}
\begin{align}
 P(x,s)&=\det(xI_n-A(s)),\label{eq:cyclic-P}\\
 \ell p&=-c_n^{-2}\ell V(A).\label{eq:cyclic-V}
\end{align}
\end{subequations}
The determinant defining $P$ makes sense without cyclicity. The
independence of the rows $\ell A^k$, $0\le k<n$, ensures that
\eqref{eq:cyclic-V} determines all $n$ coefficients of $V$ uniquely.
\begin{proposition}[The cyclic polynomial equations]\label{prop:cyclic-polynomial-flows}
Let $\rho=1/n$, with $q,p$ as in
Proposition~\ref{prop:RH-reduction}. Define
\begin{equation}\label{eq:cyclic-T}
 T(x,s)=\left[\frac{V(x,s)P_x(x,s)}{P(x,s)}\right]_+,
\end{equation}
where $[\cdot]_+$ retains the nonnegative powers of $x$ in the
Laurent expansion of $V(x,s)P_x(x,s)/P(x,s)$ as $x\to\infty$ with $s$
fixed. Equivalently, $T$ is the quotient in polynomial division of
$VP_x$ by $P$ in $x$. Then
\begin{align}
 nP_s&=VP_x-P_{xx}-TP,\label{eq:P-flow}\\
 nV_s-VV_x+2x^3-2sx+n-2-V_{xx}+2T_x&=P\mathcal J,\label{eq:V-flow}\\
 x^4-V^2-2sx^2+2(n-2)x-2V_x+2T&=4PR-4c_nH,\label{eq:residue-polynomial}
\end{align}
where $\mathcal J,R$ are polynomials. The last equation is
equivalent to the resonance conditions \eqref{eq:infinity-resonance-conditions}
on the cyclic chart.
\end{proposition}
\begin{proof}
The change of variables \eqref{eq:scales} gives
\begin{equation}\label{eq:cyclic-scaled-matrix}
 A_s=\frac{c_n^2}{n}p,\qquad [A,A_s]=-2\Lambda,\qquad
 n^2A_{ss}=2A^3-2sA+(n-2)I_n,\qquad
 \ell A_s=-\frac1n\ell V(A).
\end{equation}
First suppose that $A$ has distinct eigenvalues $\lambda_j$.
In an eigenbasis let $r$ and $d$ be the coordinates of $\ell$ and
$e_n$, respectively. By the second identity in
\eqref{eq:cyclic-scaled-matrix}, $d_jr_j=1/n$ and
$(A_s)_{kj}=2d_kr_j/(\lambda_k-\lambda_j)$ for $k\ne j$ in this basis.
Since $(A_s)_{jj}=\lambda_j'$, the fourth identity gives
\begin{equation}
 n\lambda_j'=2\sum_{k\ne j}\frac1{\lambda_j-\lambda_k}-V(\lambda_j).
\end{equation}
Evaluation at the zeros of $P$ now gives
\eqref{eq:P-flow}; the quotient is $T$ by expansion at infinity.

For completeness, the same flow also holds at repeated eigenvalues.
Put $D_*=A_s$, $G_*=(xI_n-A)^{-1}$ and $w=\tr G_*=P_x/P$.
Since $\tr(\Lambda G_*)=0$ and
$\tr(\Lambda(G_*D_*+D_*G_*))=-\tr(G_*[A,D_*^2])/2=0$,
we have $\ell G_*e_n=w/n$ and
\[
 n\tr(G_*D_*)=\tfrac{n^2}{2}\ell(G_*D_*+D_*G_*)e_n
 =-\tr(V(A)G_*)+w^2-\tr(G_*^2).
\]
Here we used $[G_*,D_*]=-2G_*\Lambda G_*$ and
$\ell D_*=-\ell V(A)/n$. Since $\tr(V(A)G_*)=V(x)w-T$ and
$P_{xx}/P=w^2-\tr(G_*^2)$, Jacobi's determinant formula yields
\eqref{eq:P-flow}.

To obtain \eqref{eq:V-flow}, note that
$\operatorname{tr}(\Lambda A^k)=0$, so
\begin{equation}
 \ell A^k\Lambda=\frac1n\bigl(\ell A^k-\operatorname{tr}(A^k)\ell\bigr).
\end{equation}
Consequently, for $j\ge1$,
\begin{equation}\label{eq:cyclic-row-commutation}
 \ell A^jA_s=-\frac1n\ell\!\left[V(A)A^j+2jA^{j-1}
 -2\sum_{k=0}^{j-1}\operatorname{tr}(A^k)A^{j-1-k}\right].
\end{equation}
Differentiating $\ell A_s=-\ell V(A)/n$, using
\eqref{eq:cyclic-row-commutation} and the equation for $A_{ss}$ in
\eqref{eq:cyclic-scaled-matrix}, gives
\begin{equation}
 \ell\bigl(nV_s-VV_x+2x^3-2sx+n-2-V_{xx}+2T_x\bigr)(A)=0.
\end{equation}
Cayley--Hamilton and the independence of
the cyclic rows imply that the polynomial is divisible by $P$, proving
\eqref{eq:V-flow}. This argument uses only cyclicity.

Put
\begin{equation}\label{eq:cyclic-W}
 W(x)=x^4-V^2-2sx^2+2(n-2)x-2V_x+2T.
\end{equation}
The same ordered multiplication gives
\begin{equation}\label{eq:cyclic-ordered-N}
 c_n^4\ell p^2=\ell\bigl(V^2+2V_x-2T\bigr)(A),\qquad
 c_n^4\ell N=\ell W(A),
\end{equation}
where $N$ is defined in \eqref{eq:N}. By
Proposition~\ref{prop:resonance}, $N_{nj}=0$ for $j<n$.
Divide $W$ by $P$. By
Cayley--Hamilton and cyclicity of $\ell$, its remainder is constant if
and only if $N_{nj}=0$ for $j<n$. To find this constant, observe that
\begin{equation}
 \tr N=-2H,\qquad \tr(\Lambda N)=0.
\end{equation}
The second identity follows from $\Lambda=[q,p]$ and cyclicity of the
trace. Since $\Lambda=I_n/n-e_n\ell$, it follows that
$N_{nn}=-2H/n$. Thus the constant remainder is
$c_n^4N_{nn}=-4c_nH$, because $c_n^3=2n$. This proves
\eqref{eq:residue-polynomial}.
\end{proof}

\subsubsection{The rank-two Lax pair}
\begin{proposition}[The polynomial Lax pair]\label{prop:cyclic-polynomial-pair}
Let $P,V,\mathcal J,R$ be as in
Proposition~\ref{prop:cyclic-polynomial-flows}, and let $T$ be given by
\eqref{eq:cyclic-T}. Put $c=(s^2-4c_nH)/(2n)$ and define
\begin{equation}\label{eq:polynomial-pair}
 L=\begin{pmatrix}
 (x^2-s+V)/2&P\\ R&(x^2-s-V)/2
 \end{pmatrix},\qquad
 B=\begin{pmatrix}
 (-x+c-T/n)/2&-P_x/n\\
 R_x/n-\mathcal J/(2n)&(-x+c+T/n)/2
 \end{pmatrix}.
\end{equation}
The matrices $L$ and $B$ satisfy
$L_s-B_x+[L,B]=0$. If $Y=(f,g)^T$ satisfies $Y_x=LY$ and $Y_s=BY$,
then its first component satisfies
\begin{equation}\label{eq:scaled-BV}
 nf_s+f_{xx}+(s-x^2)f_x=0.
\end{equation}
Under the rescaling $G(X,\tau)=f(n^{1/3}X,n^{2/3}\tau)$, this becomes
\begin{equation}\label{eq:rescaled-BV}
 G_\tau+\frac1nG_{XX}+(\tau-X^2)G_X=0.
\end{equation}
\end{proposition}
\begin{proof}
Put $a=(x^2-s+V)/2$. The first spatial equation and
\eqref{eq:residue-polynomial} give
\begin{equation}
 f_{xx}+(s-x^2)f_x=(a_x-\det L)f+P_xg,
 \qquad \det L=a_x+nB_{11}.
\end{equation}
Since $nB_{12}=-P_x$, the first time equation gives
\eqref{eq:scaled-BV}. The chain rule for the rescaling in the statement
then gives \eqref{eq:rescaled-BV}.

We now verify the zero-curvature condition. Write
$\mathcal C=L_s-B_x+[L,B]$. Its trace vanishes, and
\eqref{eq:P-flow} gives
\begin{equation}
 n\mathcal C_{12}=nP_s-VP_x+P_{xx}+TP=0.
\end{equation}
Differentiating
\eqref{eq:residue-polynomial} in $x$ and using \eqref{eq:V-flow} gives
\begin{equation}
 nV_s+T_x=P\mathcal J-2P_xR-2PR_x,
\end{equation}
so $\mathcal C_{11}=\mathcal C_{22}=0$. The remaining entry satisfies
\begin{equation}
 \begin{aligned}
 2nP\mathcal C_{21}={}&nT_s+T_{xx}+VT_x-P_x\mathcal J
 +4P_{xx}R+4P_xR_x-nx^2+2nc_nH_s.
 \end{aligned}
\end{equation}
Put $w=P_x/P$. Since $P=\det(xI_n-A)$,
\begin{equation}
 w=\frac n{x}+\frac{\tr A}{x^2}+\frac{\tr A^2}{x^3}
 +O(x^{-4}),\qquad x\to\infty.
\end{equation}
Differentiating $T=[Vw]_+$ and using
\eqref{eq:P-flow}--\eqref{eq:residue-polynomial} gives
\begin{equation}
 \begin{aligned}
 nT_s+T_{xx}+VT_x-P_x\mathcal J+4P_{xx}R+4P_xR_x
 &=\left[2x^3w+x^4w_x-2sxw-2sx^2w_x\right]_+\\
 &=nx^2-\tr A^2.
 \end{aligned}
\end{equation}
The Hamiltonian equation and \eqref{eq:scales} give
$H_s=\tr A^2/(2nc_n)$. Thus $P\mathcal C_{21}=0$, and the monicity of $P$
implies $\mathcal C_{21}=0$.

\end{proof}

\section{Asymptotic analysis of the RH problem}\label{sec:tails}\label{sec:steepest}
We follow the transformations and contour orientations in
\cite[Section~4]{IP} and \cite[Section~3]{SXZ}.

For $t>0$, put
\begin{equation}
 g(\lambda)=\frac{\lambda^3}{3}+\lambda.
\end{equation}
We introduce the first transformation
\begin{equation}\label{eq:positive-Phi-transform}
 \Phi(\lambda)=t^{-\frac12(I_2\otimes\Lambda_\rho)}\Psi(\sqrt t\,\lambda).
\end{equation}
Then $\Phi$ satisfies the following RH problem.
\begin{rhproblem}\label{rh:rho-Phi}
\begin{enumerate}
\item $\Phi$ is analytic away from the six Stokes rays and the negative real axis;
see Figure~\ref{fig:family-rh-contour}.
\item The jumps are
\begin{equation}
 \Phi_+(\lambda)=\Phi_-(\lambda)
 \begin{cases}
 S_j,&\lambda\in\Gamma_j,\quad j=1,\ldots,6,\\
 e^{-2\pi i(I_2\otimes\Lambda_\rho)},&\lambda\in\mathbb R_-.
 \end{cases}
\end{equation}
\item As $\lambda\to\infty$,
\begin{equation}\label{eq:positive-rescaled-Phi}
 \begin{aligned}
 \Phi(\lambda)&=\left(I_{2n}+\frac{\Phi_1}{\lambda}+O(\lambda^{-2})\right)
 \lambda^{I_2\otimes\Lambda_\rho}
 e^{\frac i2t^{3/2}g(\lambda)\diag(I_n,-I_n)},\\
 \Phi_1&=\frac1{\sqrt t}t^{-\frac12(I_2\otimes\Lambda_\rho)}
 m_1t^{\frac12(I_2\otimes\Lambda_\rho)}.
 \end{aligned}
\end{equation}
\item As $\lambda\to0$ in each sector,
\begin{equation}\label{eq:positive-Phi-origin}
 \Phi(\lambda)=t^{-\frac12(I_2\otimes\Lambda_\rho)}G(\sqrt t\lambda)
 t^{-\theta\diag(I_n,-I_n)/2}\lambda^{-\theta\diag(I_n,-I_n)}
 E(\sqrt t\lambda;\rho),
\end{equation}
where $G$ and $E(z;\rho)$ are as in RH Problem~\ref{rh:family}.
\end{enumerate}
\end{rhproblem}

\subsection{Deformation of the jump curves as $t\to+\infty$}
Define
\begin{equation}
\begin{aligned}
 \Theta_1&=\diag\bigl(1,d^2,\ldots,d^{2(n-1)},
 d^{-2},d^{-4},\ldots,d^{-2(n-1)},1\bigr),\\
 \Theta_2&=J\Theta_1J.
\end{aligned}
\end{equation}
Set
\begin{equation}
 K_+=S_1S_2S_3\Theta_1,\qquad K_-=\Theta_2S_4S_5S_6.
\end{equation}


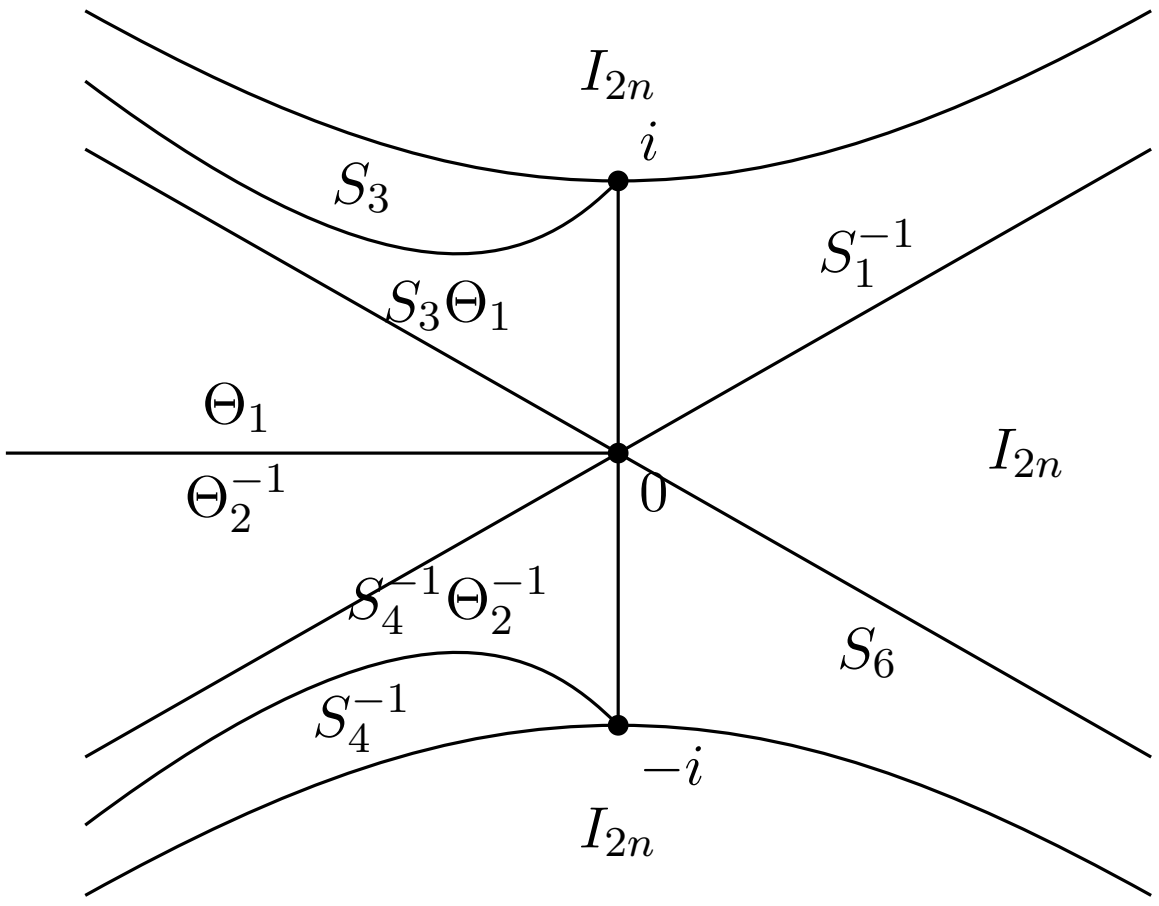
\begin{figure}[htbp]
\centering
\begin{tikzpicture}[scale=1.5,line width=.6pt]
  \draw (-2.35,1.95) .. controls (-1.45,1.45) and (-.75,1.2) .. (0,1.2)
        .. controls (.75,1.2) and (1.45,1.45) .. (2.35,1.95);
  \draw (-2.35,-1.95) .. controls (-1.45,-1.45) and (-.75,-1.2) .. (0,-1.2)
        .. controls (.75,-1.2) and (1.45,-1.45) .. (2.35,-1.95);
  \draw (0,1.2) -- (0,-1.2);
  \draw (-2.35,1.34) -- (0,0) -- (2.35,1.34);
  \draw (-2.35,-1.34) -- (0,0) -- (2.35,-1.34);
  \draw (-2.7,0) -- (0,0);
  \draw (0,1.2) .. controls (-.35,.85) and (-.9,.55) .. (-2.35,1.64);
  \draw (0,-1.2) .. controls (-.35,-.85) and (-.9,-.55) .. (-2.35,-1.64);
  \node at (0,1.67) {$I_{2n}$};
  \node at (-1.13,1.17) {$S_3$};
  \node at (-.75,.65) {$S_3\Theta_1$};
  \node at (-1.68,.20) {$\Theta_1$};
  \node at (-1.68,-.20) {$\Theta_2^{-1}$};
  \node at (-.75,-.65) {$S_4^{-1}\Theta_2^{-1}$};
  \node at (-1.13,-1.17) {$S_4^{-1}$};
  \node at (1.1,.88) {$S_1^{-1}$};
  \node at (1.1,-.88) {$S_6$};
  \node at (1.8,0) {$I_{2n}$};
  \node at (0,-1.67) {$I_{2n}$};
  \fill (0,1.2) circle (1.3pt) node[above right] {$i$};
  \fill (0,0) circle (1.3pt) node[below right] {$0$};
  \fill (0,-1.2) circle (1.3pt) node[below right] {$-i$};
\end{tikzpicture}
\caption{The piecewise constant matrix $M_1$; cf.\
\cite[Figure~4]{IP}.}
\label{fig:rho-positive-multiplier}
\end{figure}

\begin{figure}[htbp]
\centering
\begin{tikzpicture}[scale=1.05,>=stealth,line width=.6pt]
  \draw[->] (0,1.15) .. controls (.75,1.13) and (1.45,1.32) .. (2.15,1.72)
    node[above] {$\pi_1$};
  \draw[->] (0,1.15) -- (0,2.02) node[right] {$\pi_2$};
  \draw[->] (0,1.15) .. controls (-.75,1.13) and (-1.45,1.32) .. (-2.15,1.72)
    node[above] {$\pi_3$};
  \draw[->] (0,-1.15) .. controls (-.75,-1.13) and (-1.45,-1.32) .. (-2.15,-1.72)
    node[below] {$\pi_4$};
  \draw[->] (0,-1.15) -- (0,-2.02) node[right] {$\pi_5$};
  \draw[->] (0,-1.15) .. controls (.75,-1.13) and (1.45,-1.32) .. (2.15,-1.72)
    node[below] {$\pi_6$};
  \draw[->] (0,1.15) -- (0,.13) node[midway,right] {$\pi_7$};
  \draw[->] (0,-1.15) -- (0,-.13) node[midway,right] {$\pi_8$};
  \draw[->] (0,1.15) .. controls (-.24,.91) and (-.72,.18) .. (-2.15,1.41)
    node[left] {$\pi_9$};
  \draw[->] (0,-1.15) .. controls (-.24,-.91) and (-.72,-.18) .. (-2.15,-1.41)
    node[left] {$\pi_{10}$};
  \fill (0,1.15) circle (1.4pt) node[above right,xshift=2pt] {$i$};
  \fill (0,0) circle (1.4pt) node[right] {$0$};
  \fill (0,-1.15) circle (1.4pt) node[below right,xshift=2pt] {$-i$};
\end{tikzpicture}
\caption{The jump contour for $Z$; cf.\
\cite[Figure~5]{IP}.}
\label{fig:rho-positive-contour}
\end{figure}
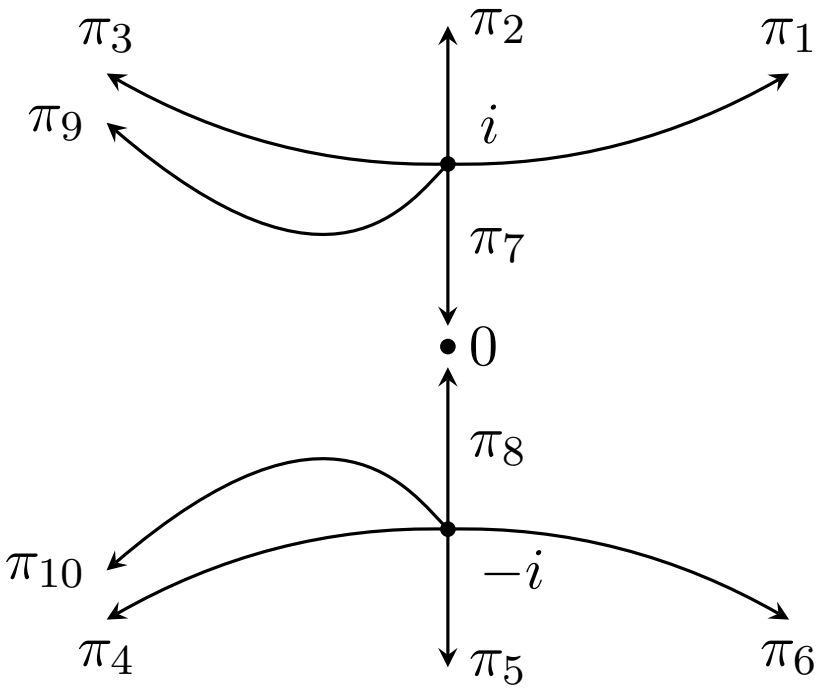

The phase is the same as in \cite[Section~4]{IP}, and the contour
deformation follows the same argument. Let $\pi_1,\ldots,\pi_{10}$ be the oriented contours in
Figure~\ref{fig:rho-positive-contour}, with the same ordering of the six Stokes arcs, the
segments from $\pm i$ to $0$, and the two logarithmic cuts. We may
choose the Stokes arcs explicitly as
\begin{equation}
 \begin{aligned}
 \pi_1,\pi_3&:\quad \lambda=x+i\sqrt{1+x^2/3},
 &&x>0,\ x<0,\\
 \pi_4,\pi_6&:\quad \lambda=x-i\sqrt{1+x^2/3},
 &&x<0,\ x>0,\\
 \pi_2&:\quad \lambda=iy,\quad y>1,
 &\pi_5&:\quad \lambda=-iy,\quad y>1.
 \end{aligned}
\end{equation}
All six are oriented away from the saddle. The cuts $\pi_9,\pi_{10}$
are oriented away from $i,-i$, respectively, as in
Figure~\ref{fig:rho-positive-contour}. Near their initial points
they leave in the directions
$
 \arg(\lambda-i)=-\frac{3\pi}{4} $ and $ \arg(\lambda+i)=\frac{3\pi}{4}.
$

The piecewise
constant transformation $Z=\Phi M_1$ gives the following RH problem.
\begin{rhproblem}\label{rh:rho-Z}
\begin{enumerate}
\item $Z$ is analytic outside $\widetilde\Gamma=\bigcup_{j=1}^{10}\pi_j$;
see Figure~\ref{fig:rho-positive-contour}.
\item The jumps are
\begin{equation}\label{eq:positive-Z-jumps-explicit}
 Z_+(\lambda)=Z_-(\lambda)
 \begin{cases}
 S_j,&\lambda\in\pi_j,\quad j=1,\ldots,6,\\
 K_+^{-1},&\lambda\in\pi_7,\\
 K_-^{-1},&\lambda\in\pi_8,\\
 \Theta_1,&\lambda\in\pi_9,\\
 \Theta_2,&\lambda\in\pi_{10}.
 \end{cases}
\end{equation}
We denote the jump matrix by $J_Z$.
\item As $\lambda\to\infty$,
\begin{equation}
 Z(\lambda)=\left(I_{2n}+O(\lambda^{-1})\right)
 \lambda^{I_2\otimes\Lambda_\rho}C_\infty(\lambda)
 e^{\frac i2t^{3/2}g(\lambda)\diag(I_n,-I_n)}, 
\end{equation}
where  $-\pi<\arg\lambda<\pi$. Here  $C_\infty$ is piecewise
constant, equal to $I_{2n}$ in the sector containing the positive real
axis, with jumps
\begin{equation}
 C_{\infty,+}=C_{\infty,-}
 \begin{cases}
 \Theta_1,&\lambda\in\pi_9,\\
 \Theta_2,&\lambda\in\pi_{10},\\
 e^{2\pi i(I_2\otimes\Lambda_\rho)},&\lambda\in\mathbb R_-.
 \end{cases}
\end{equation}

\item As $\lambda\to0$ in each sector, $Z$ has the form
\eqref{eq:positive-Phi-origin} multiplied on the right by $M_1(\lambda)$.
\end{enumerate}
\end{rhproblem}
%

The second transformation is
\begin{equation}\label{eq:positive-gauge}
 S(\lambda)=G_+Z(\lambda)e^{-t^{3/2}\frac{i}{2}g(\lambda)\diag(I_n,-I_n)}G_+^{-1},
 \qquad G_+=t^{I_2\otimes D_{1}}
 e^{\frac23t^{3/2}(I_2\otimes D_{2})}.
\end{equation}
Here
\begin{equation}\label{eq:general-Lambda5}
 D_{1}=\diag\left(\frac{\rho(n^2-1)}4
                  -\frac{3\rho}{4}j(j-1)\right)_{j=1}^n,\qquad
 D_{2}=\diag(-1,0,1,\ldots,n-2).
\end{equation}
The matrix $S$ satisfies the following RH problem.
\begin{rhproblem}\label{rh:rho-S}
\begin{enumerate}
\item $S$ is analytic in $\mathbb C\setminus\widetilde\Gamma$, where
$\widetilde\Gamma$ is shown in Figure~\ref{fig:rho-positive-contour}.
\item The jumps are
\begin{equation}\label{eq:exact-transformed-jump}
 \begin{aligned}
 S_+(\lambda)={}&S_-(\lambda)J_S(\lambda), \quad J_S(\lambda)=G_+
 e^{t^{3/2}\frac{i}{2}g(\lambda)\diag(I_n,-I_n)}
 J_Z(\lambda)\\
 &\times e^{-t^{3/2}\frac{i}{2}g(\lambda)\diag(I_n,-I_n)}G_+^{-1}.
 \end{aligned}
\end{equation}
Here $J_Z$ is defined in \eqref{eq:positive-Z-jumps-explicit}.
\item As $\lambda\to\infty$,
\begin{equation}\label{eq:positive-S-infinity-explicit}
 S(\lambda)=\left(I_{2n}+O(\lambda^{-1})\right)
 \lambda^{I_2\otimes\Lambda_\rho}C_\infty(\lambda).
\end{equation}
\item The behavior of $S$ near $\lambda=0$  is determined
by \eqref{eq:positive-gauge} and the behavior of $Z$ at the origin.
\end{enumerate}
\end{rhproblem}

The jumps are exponentially close to the identity away from $0$,
$\pm i$ and the cuts $\pi_9,\pi_{10}$; see \cite{IP}.

\subsection{The global parametrix as $t\to+\infty$}
The global parametrix satisfies the following RH problem.
\begin{rhproblem}\label{rh:rho-positive-outer}
\begin{enumerate}
\item $P^{(\infty)}$ is analytic in $\mathbb C\setminus(\pi_9\cup\pi_{10})$,
where the cuts $\pi_9\cup\pi_{10}$ are shown in Figure~\ref{fig:rho-positive-contour}.
\item The jumps are
\begin{equation}
 P^{(\infty)}_+(\lambda)=P^{(\infty)}_-(\lambda)
 \begin{cases}
 \Theta_1,&\lambda\in\pi_9,\\
 \Theta_2,&\lambda\in\pi_{10}.
 \end{cases}
\end{equation}
\item As $\lambda\to\infty$,
$P^{(\infty)}(\lambda)=(I_{2n}+O(\lambda^{-1}))
\lambda^{I_2\otimes\Lambda_\rho}C_\infty(\lambda)$.
\end{enumerate}
\end{rhproblem}

To write the solution explicitly, set
\[
\begin{aligned}
 D_{3}&=\diag\bigl(0,-\rho,\ldots,-(n-1)\rho,
                         \rho,2\rho,\ldots,(n-1)\rho,0\bigr),\\
 D_{4}&=JD_{3}J,\qquad
 D_{3}+D_{4}=I_2\otimes\Lambda_\rho.
\end{aligned}
\]
The solution is
\begin{equation}\label{eq:outer-plus}
 P^{(\infty)}(\lambda)=(\lambda-i)^{D_{3}}
                              (\lambda+i)^{D_{4}}.
 \end{equation}
 Here the powers use cuts along $\pi_9$ and $\pi_{10}$, respectively,
and agree with the principal powers in the sector containing the
positive real axis.
Its expansion at infinity is
\begin{equation}\label{eq:positive-outer-infinity-coefficient}
 P^{(\infty)}(\lambda)=\left(I_{2n}+\frac{i(D_{4}-D_{3})}\lambda
 +O(\lambda^{-2})\right)
 \lambda^{I_2\otimes\Lambda_\rho}C_\infty(\lambda).
\end{equation}


\subsection{Local parametrix near $\lambda=i$}
Write $\tau=t^{3/2}$ and $v_j=e^{2\pi i j\rho}$ for
$1\le j<n$. Let
\begin{equation}\label{eq:rho-positive-local-matrices}
 [\hat U_{1,i}]_{12}=\begin{pmatrix}
 0&0&\cdots&0&0\\
 v_1^{-1}-1&0&\cdots&0&0\\
 0&v_2^{-1}-1&\ddots&\vdots&\vdots\\
 \vdots&\ddots&\ddots&0&0\\
 0&\cdots&0&v_{n-1}^{-1}-1&0
 \end{pmatrix}.
\end{equation}
\begin{equation}\label{eq:rho-positive-local-matrix-3}
 [\hat U_{3,i}]_{12}=\begin{pmatrix}
 0&0&\cdots&0&0\\
 v_1-1&0&\cdots&0&0\\
 0&v_2-1&\ddots&\vdots&\vdots\\
 \vdots&\ddots&\ddots&0&0\\
 0&\cdots&0&v_{n-1}-1&0
 \end{pmatrix}.
\end{equation}
Let $U_\delta(i)=\{\lambda\in\mathbb C:|\lambda-i|<\delta\}$, where
$0<\delta<1/2$. The local parametrix satisfies the following RH problem.
\begin{rhproblem}\label{rh:rho-positive-i}
\begin{enumerate}
\item $P^{(i)}$ is analytic in $U_\delta(i)\setminus\widetilde\Gamma$;
see the contour near $i$ in Figure~\ref{fig:rho-positive-contour}.
\item The jumps are
\begin{equation}
 P^{(i)}_+(\lambda)=P^{(i)}_-(\lambda)
 \begin{cases}
 U_{k,i}(\lambda),&\lambda\in U_\delta(i)\cap\pi_k,\quad k=1,2,3,7,\\
 \Theta_1,&\lambda\in U_\delta(i)\cap\pi_9,
 \end{cases}
\end{equation}
where
\begin{align}
 U_{1,i}&=\begin{pmatrix}I_n&t^{D_{1}}e^{(ig+2/3)\tau}
 [\hat U_{1,i}]_{12}t^{-D_{1}}\\0&I_n\end{pmatrix},\qquad
 U_{2,i}=\begin{pmatrix}I_n&0\\
 t^{D_{1}}e^{-(ig+2/3)\tau}Bt^{-D_{1}}&I_n\end{pmatrix},\\
 U_{3,i}&=\begin{pmatrix}I_n&t^{D_{1}}e^{(ig+2/3)\tau}
 [\hat U_{3,i}]_{12}t^{-D_{1}}\\0&I_n\end{pmatrix},\qquad
 U_{7,i}=(U_{1,i}U_{2,i}U_{3,i}\Theta_1)^{-1}.
\end{align}
\item On the boundary $\partial U_\delta(i)$, as $t\to+\infty$,
\begin{equation}
 P^{(i)}(\lambda)=\bigl(I_{2n}+O(t^{-3/4})\bigr)P^{(\infty)}(\lambda).
\end{equation}
\end{enumerate}
\end{rhproblem}
Define a conformal mapping near $i$ by
\begin{equation}\label{eq:weber-coordinate}
 \varphi_1(\lambda)=2\left(\frac{i}{2}g(\lambda)+\frac13\right)^{1/2},
\end{equation}
where the branch of $\varphi_1$ is chosen so that
$\varphi_1(\lambda)=i\sqrt2(\lambda-i)+O((\lambda-i)^2)$ as
$\lambda\to i$. For $j=1,\ldots,n-1$, define
\begin{equation}\label{eq:weber-coeff}
 a_j=-\frac{i e^{-2\pi i j\rho}\sqrt{2\pi}}{\Gamma(j\rho)},\qquad
 b_j=-\frac{i e^{2\pi i j\rho}\Gamma(1+j\rho)}{\sqrt{2\pi}},
 \qquad a_jb_j=-j\rho.
\end{equation}
Using the parabolic-cylinder parametrix $\Phi^{(\mathrm{PC})}_{a_j,b_j}$
in Appendix~\ref{app:pc-model}, we construct
\begin{equation}\label{eq:local-form}
 \begin{aligned}
 P^{(i)}(\lambda)={}&E^{(i)}(\lambda,t)P_2
 \operatorname{diag}\bigl(\Phi^{(\mathrm{PC})}_{a_1,b_1}(t^{3/4}\varphi_1(\lambda)),\ldots,
 \Phi^{(\mathrm{PC})}_{a_{n-1},b_{n-1}}(t^{3/4}\varphi_1(\lambda)),
 e^{t^{3/2}(\frac i2g(\lambda)+1/3)\sigma_3}\bigr)P_2^{-1}\\
 &\times e^{-t^{3/2}(\frac i2g(\lambda)+1/3)\diag(I_n,-I_n)}
 t^{-I_2\otimes D_{1}},\\
 E^{(i)}(\lambda,t)={}&P^{(\infty)}(\lambda)
 \varphi_1(\lambda)^{-D_{3}}
 t^{I_2\otimes D_{1}-\frac34D_{3}}.
 \end{aligned}
\end{equation}
Here $P_2$ is the permutation matrix
\begin{equation}
 P_2=(e_2,e_{n+1},e_3,e_{n+2},\ldots,e_n,e_{2n-1},e_1,e_{2n}).
\end{equation}
The jumps follow from \eqref{eq:appendix-weber-first-jumps}, and the
expansion \eqref{eq:appendix-weber-asymptotic} gives, on
$\partial U_\delta(i)$ as $t\to+\infty$,
\begin{equation}\label{eq:weber-matching-explicit}
 P^{(i)}(\lambda)P^{(\infty)}(\lambda)^{-1}
 =I_{2n}+O(t^{-3/4}).
\end{equation}
The continuation to $a_j=0$ in Appendix~\ref{app:pc-model} makes
this matching uniform through $\rho=0$.

By the symmetry \eqref{eq:Psi-reflection}, a local parametrix
$P^{(-i)}$ near $\lambda=-i$ is constructed similarly and satisfies
a matching condition analogous to \eqref{eq:weber-matching-explicit}
on $\partial U_\delta(-i)$.

\subsection{Local parametrix near $\lambda=0$ as $t\to+\infty$}
We formulate the local problem with the two segments oriented away from $0$.
\begin{rhproblem}\label{rh:rho-positive-origin-model}
\begin{enumerate}
\item $P^{(0)}$ is analytic in $U_\delta(0)$ away from the
segments $\pi_7^{-1}$ and $\pi_8^{-1}$. For an oriented contour
$\Gamma$, $\Gamma^{-1}$ denotes the same contour with its orientation
reversed; see Figure~\ref{fig:rho-positive-contour}.
\item Its jumps are
\begin{equation}\label{eq:rho-positive-origin-local-jumps}
 \begin{aligned}
 P^{(0)}_+(\lambda)={}&P^{(0)}_-(\lambda)
 e^{\frac i2t^{3/2}g(\lambda)\diag(I_n,-I_n)}
 \begin{cases}
 G_+K_+G_+^{-1},&\lambda\in U_\delta(0)\cap\pi_7^{-1},\\
 G_+K_-G_+^{-1},&\lambda\in U_\delta(0)\cap\pi_8^{-1}
 \end{cases}\\
 &\times e^{-\frac i2t^{3/2}g(\lambda)\diag(I_n,-I_n)}.
 \end{aligned}
\end{equation}
\item On the boundary $\partial U_\delta(0)$, as $t\to+\infty$,
\begin{equation}
 P^{(0)}(\lambda)=
 \bigl(I_{2n}+O(t^{-3/2})\bigr)P^{(\infty)}(\lambda).
\end{equation}
\end{enumerate}
\end{rhproblem}
Define the $\rho$-dependent exponent matrix
\begin{equation}\label{eq:rho-bessel-exponent}
 D_{5}=\operatorname{diag}\left(
 \frac{\rho}{2}-\frac14,\frac{3\rho}{2}-\frac14,\ldots,
 \frac{(2n-3)\rho}{2}-\frac14,
 \frac{(n-1)\rho}{2}-\frac14\right).
\end{equation}
Let $A_0$ denote the diagonal part of the Stokes matrix $A$ in
\eqref{eq:stokes-ABC}. For each fixed $n\ge3$, set
$U_0=A_0(1-k^{-2})$ and $L_0=A_0^{-1}(k^2-1)$, and define
\begin{equation}\label{eq:positive-origin-sector-corrections}
 \begin{aligned}
 T_1={}&I_{2n}-
 \frac{U(U_0)N(L_0)-\cos(2\pi\theta)I_{2n}}
 {2\sin^2(2\pi\theta)}\\
 &\qquad\times
 \bigl(G_+K_+K_-G_+^{-1}-U(U_0)N(L_0)\bigr),\\
 T_2={}&U(-U_0)T_1G_+K_+G_+^{-1}.
 \end{aligned}
\end{equation}
These matrices satisfy the algebraic equations
\begin{equation}\label{eq:positive-origin-algebraic-equations}
 \begin{aligned}
 U(U_0)T_2&=T_1G_+K_+G_+^{-1},\\
 N(L_0)T_1&=T_2G_+K_-G_+^{-1}.
 \end{aligned}
\end{equation}
Here is a verification that the two jump equations are compatible.
Write $\widehat K_\pm=G_+K_\pm G_+^{-1}$. Direct multiplication
shows that, in each $n\times n$ block, $K_\pm$ and $K_\pm^{-1}$
have entries only on the diagonal and first superdiagonal. The
diagonal parts of $K_+,K_-$ in this sense are $U(U_0),N(L_0)$.
By \eqref{eq:general-Lambda5}, the first superdiagonal acquires
a factor $O(t^N e^{-2t^{3/2}/3})$ for some fixed $N$.
Thus $X=\widehat K_+\widehat K_-$ tends to $X_0=U(U_0)N(L_0)$.
Since $\Theta_1\Theta_2=I_2\otimes D^{-2}$, $X$ is conjugate
to $\mathcal R^2$ in \eqref{eq:R-square}. Both $X$ and its limit
therefore satisfy
\[
 (X-\cos(2\pi\theta)I_{2n})^2=-\sin^2(2\pi\theta)I_{2n}.
\]
Applying this identity to the two factors in
\eqref{eq:positive-origin-sector-corrections} gives $X_0T_1=T_1X$.
This proves the second jump equation once the first is used to define
$T_2$. Both $T_j-I_{2n}$ have the same exponential bound as above.
Conjugation in \eqref{eq:positive-origin-conjugated-correction} costs
at most $e^{C\delta t^{3/2}}$ since $\varphi_3(0)=0$.

Let $\nu=1/2-\theta=1-1/n$, and let $\Phi^{(\mathrm B)}_\nu$ be the Bessel
matrix in Appendix~\ref{app:bessel-model}.
Define the conformal mapping near $\lambda=0$ by
\begin{equation}\label{eq:positive-origin-conformal-map}
 \varphi_3(\lambda)=\frac{i}{2}g(\lambda).
\end{equation}
Using \eqref{eq:app-bessel-model}, we construct
\begin{equation}\label{eq:general-Bessel}
 \begin{aligned}
 \Phi_B(t^{3/2}\varphi_3(\lambda))&=e^{-i\pi(\sigma_3\otimes D_{5})}
 (\Phi^{(\mathrm B)}_\nu(t^{3/2}\varphi_3(\lambda))\otimes I_n)e^{i\pi(\sigma_3\otimes D_{5})},\\
 P^{(0)}(\lambda)&=P^{(\infty)}(\lambda)
 \Phi_B(t^{3/2}\varphi_3(\lambda))
 \begin{cases}
 T_1,&\Re\lambda>0,\\
 T_2,&\Re\lambda<0
 \end{cases}\\
 &\qquad\times
 e^{-t^{3/2}\varphi_3(\lambda)\diag(I_n,-I_n)}.
 \end{aligned}
\end{equation}
For a sufficiently small fixed $\delta>0$,  we have uniformly on
$\partial U_\delta(0)$ that 
\begin{equation}\label{eq:positive-origin-conjugated-correction}
 e^{t^{3/2}\varphi_3(\lambda)\diag(I_n,-I_n)}T_j
 e^{-t^{3/2}\varphi_3(\lambda)\diag(I_n,-I_n)}
 =I_{2n}+O(e^{-ct^{3/2}}),\qquad j=1,2,
\end{equation}
for some $c>0$, as $t\to+\infty$.
The matrix $P^{(0)}(\lambda)$ satisfies the jump condition
\eqref{eq:rho-positive-origin-local-jumps} and, on the boundary
$\partial U_\delta(0)$, the matching condition
\begin{equation}\label{eq:general-Bessel-matching}
 P^{(0)}(\lambda)P^{(\infty)}(\lambda)^{-1}
 =I_{2n}+O(t^{-3/2}),\qquad t\to+\infty,
\end{equation}
for a sufficiently small fixed $\delta>0$, uniformly for $\rho$ in a
compact complex neighborhood of $[0,1/n]$.

\subsection{Deformation of the jump curves as $t\to-\infty$}
\begin{figure}[htbp]
\centering
\begin{tikzpicture}[scale=1.05,>=stealth,line width=.6pt]
  \draw[->] (1.65,0) .. controls (1.65,.55) and (2.12,.95) .. (2.55,1.48)
    node[above] {$\pi_1$};
  \draw[->] (0,0) -- (0,1.7) node[left] {$\pi_2$};
  \draw[->] (-1.65,0) .. controls (-1.65,.55) and (-2.12,.95) .. (-2.55,1.48)
    node[above] {$\pi_3$};
  \draw[->] (-1.65,0) .. controls (-1.65,-.55) and (-2.12,-.95) .. (-2.55,-1.48)
    node[below] {$\pi_4$};
  \draw[->] (0,0) -- (0,-1.7) node[right] {$\pi_5$};
  \draw[->] (1.65,0) .. controls (1.65,-.55) and (2.12,-.95) .. (2.55,-1.48)
    node[below] {$\pi_6$};
  \draw[->] (0,0) -- (1.65,0) node[midway,above] {$\pi_7$};
  \draw[->] (0,0) -- (-1.65,0) node[midway,above] {$\pi_8$};
  \draw[->] (1.65,0) .. controls (1.32,.28) and (.98,.65) .. (.98,1.64)
    node[pos=.62,right] {$\gamma_4$};
  \draw[->] (0,0) .. controls (.25,.35) and (.47,.9) .. (.66,1.64)
    node[above] {$\gamma_{2,+}$};
  \draw[->] (0,0) .. controls (-.25,-.35) and (-.47,-.9) .. (-.66,-1.64)
    node[below] {$\gamma_{2,-}^{-1}$};
  \draw[->] (-1.65,0) .. controls (-1.32,-.28) and (-.98,-.65) .. (-.98,-1.64)
    node[pos=.62,left] {$\gamma_3$};
  \fill (-1.65,0) circle (1.4pt) node[above left] {$-\sqrt2$};
  \fill (0,0) circle (1.4pt) node[below right] {$0$};
  \fill (1.65,0) circle (1.4pt) node[above right] {$\sqrt2$};
\end{tikzpicture}
\caption{The jump contour for $\hat T$; cf.\
\cite[Figure~16]{IP}.}
\label{fig:rho-negative-contour}
\end{figure}
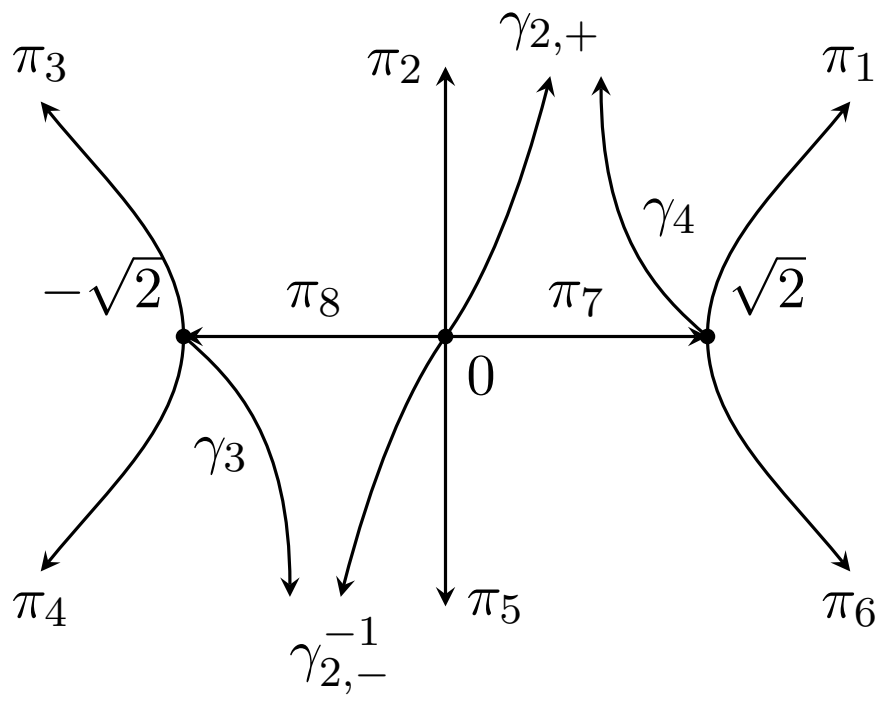

For $t<0$, set
\begin{equation}\label{eq:negative-rescaled-unknown}
 \hat\Phi(\lambda)=(-t)^{-\frac12(I_2\otimes\Lambda_\rho)}
 \Psi(\sqrt{-t}\,\lambda,t).
\end{equation}
As $\lambda\to\infty$,
\begin{equation}\label{eq:negative-rescaled-infinity}
 \hat\Phi(\lambda)=\left(I_{2n}+O(\lambda^{-1})\right)
 \lambda^{I_2\otimes\Lambda_\rho}
 e^{\frac i2(-t)^{3/2}(\lambda^3/3-\lambda)\diag(I_n,-I_n)}.
\end{equation}
The scaled matrix has the same constant jump matrices as $\Psi$. For
the contour deformation we use the phase
\begin{equation}
 \hat g(\lambda)=\frac{(2-\lambda^2)^{3/2}}6,
\end{equation}
where the branch in the exterior regions is chosen such that
\begin{equation}\label{eq:negative-phase-infinity}
 \hat g(\lambda)=-\frac{i\lambda^3}{6}+\frac{i\lambda}{2}
 -\frac{i}{4\lambda}+O(\lambda^{-3}),\qquad \lambda\to\infty.
\end{equation}
Across each of the four lens boundaries in
Figure~\ref{fig:rho-negative-contour} we take $\hat g_+=-\hat g_-$.
Thus in each lens the expansion at infinity has the opposite sign,
as required by the off-diagonal factor in
\eqref{eq:negative-S-infinity-explicit}. In the reference sector
just above the positive real axis at the origin,
$\hat g(0)=\sqrt2/3$.
The critical points are $0$ and $\pm\sqrt2$. Put
\begin{equation}\label{eq:Lambda10-general}
 D_{6}=\diag\left(\frac{\theta+\rho}{2},
 \frac{\theta+3\rho}{2},\ldots,
 \frac{\theta+(2n-3)\rho}{2},\frac{\theta+(n-1)\rho}{2}\right).
\end{equation}
Then $A_0=-e^{-2\pi iD_{6}}$. We also define the trace-zero
matrix
\begin{equation}\label{eq:Lambda9-general}
 D_{7}=\diag\left[
 \frac{3\theta}{2}\left(j-\frac{n+1}{2}\right)
 +\frac{3\rho}{2}\left(j(j-1)-\frac{n^2-1}{3}\right)
 \right]_{j=1}^n.
\end{equation}
Set $D_{8}=\frac{2\sqrt2}{3}\diag(1,0,\ldots,2-n)$.

\begin{figure}[htbp]
\centering
\begin{tikzpicture}[scale=1.05,>=stealth,line width=.6pt]
  \draw[->] (1.65,0) .. controls (1.65,.55) and (2.12,.95) .. (2.55,1.48)
    node[above] {$\pi_1$};
  \draw[->] (0,0) -- (0,1.7) node[left] {$\pi_2$};
  \draw[->] (-1.65,0) .. controls (-1.65,.55) and (-2.12,.95) .. (-2.55,1.48)
    node[above] {$\pi_3$};
  \draw[->] (-1.65,0) .. controls (-1.65,-.55) and (-2.12,-.95) .. (-2.55,-1.48)
    node[below] {$\pi_4$};
  \draw[->] (0,0) -- (0,-1.7) node[right] {$\pi_5$};
  \draw[->] (1.65,0) .. controls (1.65,-.55) and (2.12,-.95) .. (2.55,-1.48)
    node[below] {$\pi_6$};
  \draw[->] (0,0) -- (1.65,0) node[midway,above] {$\pi_7$};
  \draw[->] (0,0) -- (-1.65,0) node[midway,above] {$\pi_8$};
  \draw[->] (0,0) .. controls (-.25,-.35) and (-.47,-.9) .. (-.66,-1.64)
    node[left] {$\gamma_{2,-}^{-1}$};
  \fill (-1.65,0) circle (1.4pt) node[above left] {$-\sqrt2$};
  \fill (0,0) circle (1.4pt) node[below right] {$0$};
  \fill (1.65,0) circle (1.4pt) node[above right] {$\sqrt2$};
\end{tikzpicture}
\caption{The jump contour for $\hat Z$; cf.\
\cite[Figure~14]{IP}.}
\label{fig:rho-negative-intermediate-contour}
\end{figure}
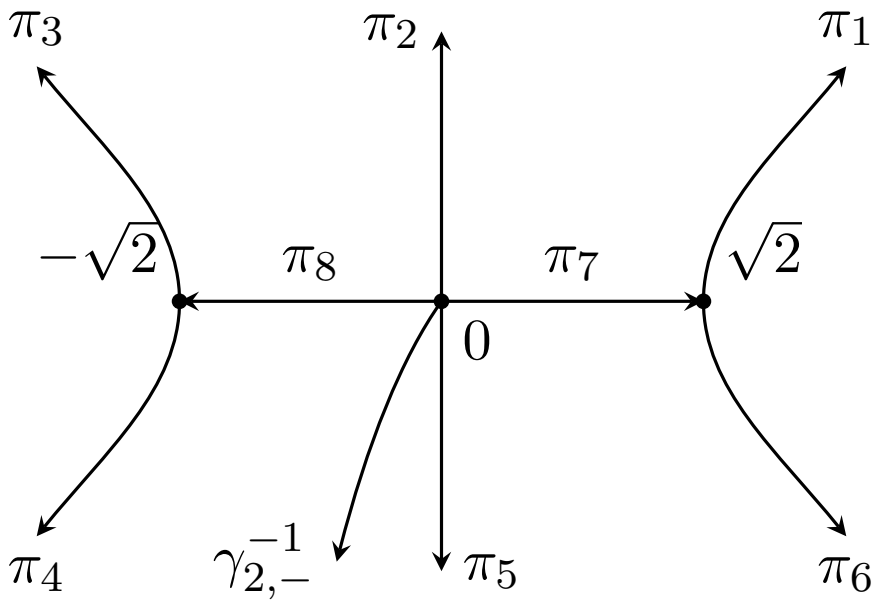

We deform the jump contour to the one shown in
Figure~\ref{fig:rho-negative-intermediate-contour}, with the indicated
orientations, following \cite[(4.7)--(4.16)]{SXZ} and
\cite[Section~5]{IP}. The corresponding piecewise constant transformation is
\begin{equation}\label{eq:negative-Z-transform}
 \hat Z(\lambda)=\hat\Phi(\lambda)M_2(\lambda).
\end{equation}
Here $M_2(\lambda)=I_{2n}$ in the region containing the real interval
$(\sqrt2,\infty)$. Its other values follow by continuing across the
union of the old and new contours with
$M_{2,+}=J_{\hat\Phi}^{-1}M_{2,-}J_{\hat Z}$, taking each absent jump
to be the identity and using a common orientation on coincident arcs.
In particular, moving the formal cut past the fourth ray requires
$FS_4=\widetilde S_4F$, with the factors in this order.
Then $\hat Z$ satisfies the following RH problem.
\begin{rhproblem}\label{rh:rho-negative-Z}
\begin{enumerate}
\item $\hat Z$ is analytic away from the contour in
Figure~\ref{fig:rho-negative-intermediate-contour}.
\item The jumps are
\begin{equation}\label{eq:negative-Z-jumps-explicit}
 \hat Z_+(\lambda)=\hat Z_-(\lambda)
 \begin{cases}
 S_j,&\lambda\in\pi_j,\quad j=1,2,3,5,6,\\
 \widetilde S_4,&\lambda\in\pi_4,\\
 S_6S_1,&\lambda\in\pi_7,\\
 S_3\widetilde S_4,&\lambda\in\pi_8,\\
 F,&\lambda\in\gamma_{2,-}^{-1}.
 \end{cases}
\end{equation}
Here $F=I_2\otimes D^{-2}$, $\widetilde A=D^{-1}AD$ and
$\widetilde S_4=N(\widetilde A)=FS_4F^{-1}$.
We denote the jump matrix by $J_{\hat Z}$.
\item At infinity $\hat Z$ has the normalization
\eqref{eq:negative-rescaled-infinity}, with the cut of the power of
$\lambda$ moved to $\gamma_{2,-}^{-1}$.
\item As $\lambda\to0$ in each sector,
\begin{equation}\label{eq:negative-Z-origin-general}
 \hat Z(\lambda)=(-t)^{-\frac12(I_2\otimes\Lambda_\rho)}G(\sqrt{-t}\lambda)
 (-t)^{-\theta\diag(I_n,-I_n)/2}\lambda^{-\theta\diag(I_n,-I_n)}
 E(\sqrt{-t}\lambda;\rho)M_2(\lambda).
\end{equation}
\end{enumerate}
\end{rhproblem}

\begin{figure}[htbp]
\centering
\begin{tikzpicture}[scale=1.5,line width=.6pt]
  \draw (-1.7,0) -- (1.7,0);
  \draw (0,0) .. controls (.28,.32) and (.52,.91) .. (.75,1.72);
  \draw (1.7,0) .. controls (1.25,.27) and (.95,.69) .. (1.02,1.72);
  \draw (0,0) .. controls (-.28,-.32) and (-.52,-.91) .. (-.75,-1.72);
  \draw (-1.7,0) .. controls (-1.25,-.27) and (-.95,-.69) .. (-1.02,-1.72);
  \node at (-.9,.65) {$I_{2n}$};
  \node at (.8,.8) {$\Sigma_1$};
  \node at (-.8,-.8) {$\Sigma_2$};
  \node at (.9,-.65) {$I_{2n}$};
  \fill (-1.7,0) circle (1.3pt) node[above left] {$-\sqrt2$};
  \fill (0,0) circle (1.3pt) node[above left] {$0$};
  \fill (1.7,0) circle (1.3pt) node[below right] {$\sqrt2$};
\end{tikzpicture}
\caption{The piecewise constant matrix $M_3$; cf.\
\cite[Figure~15]{IP}.}
\label{fig:rho-negative-multiplier}
\end{figure}
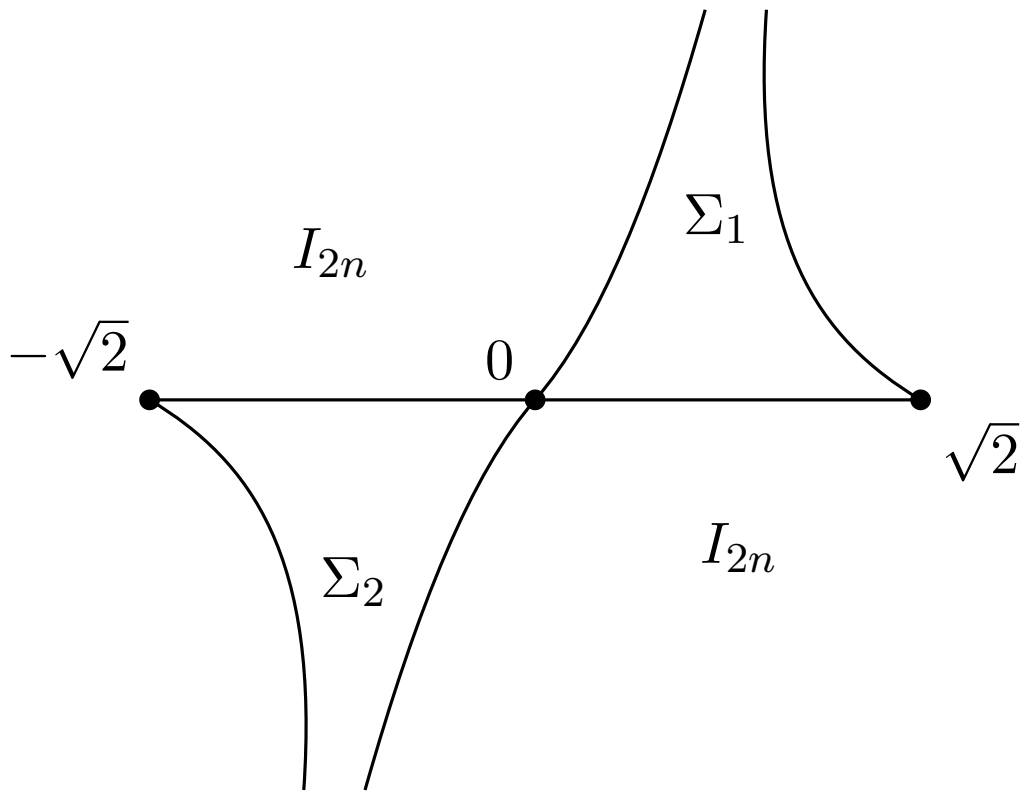

Let
\begin{equation}\label{eq:negative-lens-matrices}
 \Sigma_1=\begin{pmatrix}0&-A_0\\A_0^{-1}&0\end{pmatrix},\qquad
 \Sigma_2=\begin{pmatrix}0&A_0^{-1}\\-A_0&0\end{pmatrix}.
\end{equation}
We deform the contours in
Figure~\ref{fig:rho-negative-intermediate-contour} to those in
Figure~\ref{fig:rho-negative-contour} by opening lenses, and define
the piecewise constant matrix $M_3(\lambda)$ by its sector values in
Figure~\ref{fig:rho-negative-multiplier}.

The second transformation is
\begin{equation}\label{eq:negative-T-transform}
 \hat T(\lambda)=\hat Z(\lambda)M_3(\lambda).
\end{equation}
The matrix $\hat T$ satisfies the following RH problem.
\begin{rhproblem}\label{rh:rho-negative-T}
\begin{enumerate}
\item $\hat T$ is analytic away from the contour in
Figure~\ref{fig:rho-negative-contour}.
\item The jumps are
\begin{equation}\label{eq:negative-T-jumps-explicit}
 \hat T_+(\lambda)=\hat T_-(\lambda)
 \begin{cases}
 S_j,&\lambda\in\pi_j,\quad j=1,2,3,5,6,\\
 \widetilde S_4,&\lambda\in\pi_4,\\
 S_6S_1\Sigma_1,&\lambda\in\pi_7,\\
 S_3\widetilde S_4\Sigma_2,&\lambda\in\pi_8,\\
 \Sigma_1,&\lambda\in\gamma_4,\\
 \Sigma_1^{-1},&\lambda\in\gamma_{2,+},\\
 \Sigma_2^{-1}F,&\lambda\in\gamma_{2,-}^{-1},\\
 \Sigma_2,&\lambda\in\gamma_3.
 \end{cases}
\end{equation}
We denote the jump matrix by $J_{\hat T}$.
\item At infinity, with the moved formal cut,
\begin{equation}
 \hat T(\lambda)=\left(I_{2n}+O(\lambda^{-1})\right)
 \lambda^{I_2\otimes\Lambda_\rho}
 e^{\frac i2(-t)^{3/2}(\lambda^3/3-\lambda)\diag(I_n,-I_n)}
 \widehat C_\infty(\lambda),
\end{equation}
where $\widehat C_\infty(\lambda)$ takes the same constant values as
$M_3(\lambda)$ in the unbounded regions.
\item The behavior of $\hat T$ near $\lambda=0$ in each sector is
determined by \eqref{eq:negative-Z-origin-general} and
\eqref{eq:negative-T-transform}.
\end{enumerate}
\end{rhproblem}

The final transformation is
\begin{equation}\label{eq:negative-transformations}
 \hat S=G_-\hat T e^{(-t)^{3/2}\hat g(\lambda)\diag(I_n,-I_n)}G_-^{-1},
 \qquad G_-=(-t)^{-I_2\otimes D_{7}}
 e^{(-t)^{3/2}(I_2\otimes D_{8})}.
\end{equation}
The matrix $\hat S$ satisfies the following RH problem.
\begin{rhproblem}\label{rh:rho-negative-S}
\begin{enumerate}
\item $\hat S$ is analytic away from the contour in
Figure~\ref{fig:rho-negative-contour}.
\item The jumps are
\begin{equation}\label{eq:negative-transformed-jump}
 \hat S_+(\lambda)=\hat S_-(\lambda)G_-
 e^{-(-t)^{3/2}\hat g_-\diag(I_n,-I_n)}
 J_{\hat T}(\lambda)
 e^{(-t)^{3/2}\hat g_+\diag(I_n,-I_n)}G_-^{-1},
\end{equation}
where $\hat g_\pm=\hat g_\pm(\lambda)$.
\item As $\lambda\to\infty$,
\begin{equation}\label{eq:negative-S-infinity-explicit}
 \hat S(\lambda)=\left(I_{2n}+O(\lambda^{-1})\right)
 \lambda^{I_2\otimes\Lambda_\rho}\widehat C_\infty(\lambda).
\end{equation}
\item The behavior at the origin in each sector follows from
\eqref{eq:negative-transformations} and the origin behavior of $\hat T$.
\end{enumerate}
\end{rhproblem}


\subsection{The global parametrix as $t\to-\infty$}
The global parametrix satisfies the following RH problem.
\begin{rhproblem}\label{rh:rho-negative-outer}
\begin{enumerate}
\item $\hat P^{(\infty)}$ is analytic in
$\mathbb C\setminus(\gamma_4\cup\gamma_{2,+}\cup
\gamma_{2,-}^{-1}\cup\gamma_3)$; see the cuts in
Figure~\ref{fig:rho-negative-contour}.
\item The jumps are
\begin{equation}
 \hat P^{(\infty)}_+(\lambda)=\hat P^{(\infty)}_-(\lambda)
 \begin{cases}
 \Sigma_1,&\lambda\in\gamma_4,\\
 \Sigma_1^{-1},&\lambda\in\gamma_{2,+},\\
 \Sigma_2^{-1}F,&\lambda\in\gamma_{2,-}^{-1},\\
 \Sigma_2,&\lambda\in\gamma_3.
 \end{cases}
\end{equation}
\item As $\lambda\to\infty$,
$\hat P^{(\infty)}(\lambda)=(I_{2n}+O(\lambda^{-1}))
\lambda^{I_2\otimes\Lambda_\rho}\widehat C_\infty(\lambda)$. \end{enumerate}
\end{rhproblem}
To write the solution explicitly, set
\begin{equation}\label{eq:negative-outer-scalar-functions}
 \upsilon(\lambda)=\left(\frac{\lambda-\sqrt2}{\lambda+\sqrt2}\right)^{1/4},\qquad
 \delta(\lambda)=\frac{\sqrt{\lambda^2-2}+i\sqrt2}
 {\sqrt{\lambda^2-2}-i\sqrt2},\qquad
 K_0=\frac1{\sqrt2}\begin{pmatrix}1&-1\\1&1\end{pmatrix}.
\end{equation}
The solution is
\begin{equation}\label{eq:outer-minus-full}
 \hat P^{(\infty)}(\lambda)=e^{i\pi\diag(I_n,-I_n)/4}
 (K_0\upsilon(\lambda)^{\sigma_3}K_0^{-1}\otimes I_n)\,
 \delta(\lambda)^{\sigma_3\otimes D_{6}}\lambda^{I_2\otimes\Lambda_\rho}e^{-i\pi\diag(I_n,-I_n)/4}.
\end{equation}
Here the roots and logarithm in \eqref{eq:negative-outer-scalar-functions}
have cuts along $\gamma_4$, $\gamma_{2,+}$, $\gamma_{2,-}^{-1}$
and $\gamma_3$. In the sectors where $\widehat C_\infty=I_{2n}$,
the branches are normalized by
\[
 \sqrt{\lambda^2-2}\sim\lambda,\qquad
 \upsilon(\lambda)\to1,\qquad \log\delta(\lambda)\to0,
 \qquad \lambda\to\infty.
\]
In the upper and lower lenses, respectively, they are normalized by
\[
 \sqrt{\lambda^2-2}\sim-\lambda,\qquad
 \upsilon(\lambda)\to\mp i,\qquad \log\delta(\lambda)\to\pm2\pi i,
 \qquad \lambda\to\infty.
\]
These branches are continued analytically within each region.
The power $\lambda^{I_2\otimes\Lambda_\rho}$ has its cut along
$\gamma_{2,-}^{-1}$ and agrees with the principal power on the positive
real axis.
With $\sigma_2=\bigl(\begin{smallmatrix}0&-i\\ i&0\end{smallmatrix}\bigr)$,
its expansion at infinity is
\begin{equation}\label{eq:negative-outer-infinity-coefficient}
 \hat P^{(\infty)}(\lambda)=\left(I_{2n}+\frac{\hat P^{(\infty)}_1}\lambda
 +O(\lambda^{-2})\right)\lambda^{I_2\otimes\Lambda_\rho}
 \widehat C_\infty(\lambda),\qquad
 \hat P^{(\infty)}_1=2i\sqrt2\,\sigma_3\otimes D_{6}
 +\frac1{\sqrt2}\sigma_2\otimes I_n.
\end{equation}
The sector factors in \eqref{eq:negative-S-infinity-explicit} and
\eqref{eq:negative-outer-infinity-coefficient} cancel in the error matrix.
By \eqref{eq:m1-reflection}, its first coefficient satisfies
$R_1=-JR_1J$. 

\subsection{Local parametrix near $\lambda=\sqrt2$}
The retained jumps near $\sqrt2$ are
\begin{equation}\label{eq:rho-airy-plus-jumps-matrix}
 U_{1,\sqrt2}=U_{7,\sqrt2}^{-1}=
 \begin{pmatrix}I_n&e^{-2(-t)^{3/2}\hat g(\lambda)}A_0\\0&I_n\end{pmatrix},
 \qquad
 U_{6,\sqrt2}=\begin{pmatrix}I_n&0\\
 -e^{2(-t)^{3/2}\hat g(\lambda)}A_0^{-1}&I_n\end{pmatrix}.
\end{equation}
The remaining retained jump is $\Sigma_1$. The matrix $A_0$ is the
diagonal part of $A$ in \eqref{eq:stokes-ABC}. The local parametrix
satisfies the following RH problem.
\begin{rhproblem}\label{rh:rho-airy-plus}
\begin{enumerate}
\item $P^{(\sqrt2)}(\lambda)$ is analytic for
$\lambda\in U_{\hat\delta}(\sqrt2)\setminus
(\pi_1\cup\pi_6\cup\pi_7^{-1}\cup\gamma_4)$; see the
corresponding arcs near $\sqrt2$ in Figure~\ref{fig:rho-negative-contour}.
\item The jumps are
\begin{equation}
 P^{(\sqrt2)}_+(\lambda)=P^{(\sqrt2)}_-(\lambda)
 \begin{cases}
 U_{1,\sqrt2},&\lambda\in U_{\hat\delta}(\sqrt2)\cap\pi_1,\\
 U_{6,\sqrt2},&\lambda\in U_{\hat\delta}(\sqrt2)\cap\pi_6,\\
 U_{7,\sqrt2}^{-1},&\lambda\in U_{\hat\delta}(\sqrt2)\cap\pi_7^{-1},\\
 \Sigma_1,&\lambda\in U_{\hat\delta}(\sqrt2)\cap\gamma_4.
 \end{cases}
\end{equation}
\item On the boundary $\partial U_{\hat\delta}(\sqrt2)$,
$P^{(\sqrt2)}(\lambda)=(I_{2n}+O((-t)^{-3/2}))\hat P^{(\infty)}(\lambda)$ as $t\to-\infty$.
\end{enumerate}
\end{rhproblem}
Let $\Phi^{(\mathrm{Ai})}$ be the Airy parametrix in
Appendix~\ref{app:airy-model}, and put
$D_{\mathrm{Ai},\pm}=e^{\pm i\pi(\sigma_3\otimes (D_{6}-I_n/4))}$.
Define the conformal mapping \begin{equation}\label{eq:rho-airy-coordinates}
 \varphi_4(\lambda)=\left(\frac32\hat g(\lambda)\right)^{2/3},\qquad
 \varphi_4(\lambda)=-2^{1/6}(\lambda-\sqrt2)
 +O((\lambda-\sqrt2)^2).
\end{equation}
The parametrix at $\sqrt2$ is constructed by
\begin{equation}\label{eq:airy-two-parametrices}
 P^{(\sqrt2)}(\lambda)=E^{(\sqrt2)}(\lambda)
 \bigl(\Phi^{(\mathrm{Ai})}((-t)\varphi_4(\lambda))\otimes I_n\bigr)
 D_{\mathrm{Ai},+}(\sigma_3\otimes I_n)e^{(-t)^{3/2}\hat g(\lambda)\diag(I_n,-I_n)},
\end{equation}
where
\begin{equation}\label{eq:rho-airy-prefactors}
 E^{(\sqrt2)}(\lambda)=\hat P^{(\infty)}(\lambda)D_{\mathrm{Ai},-}
 (\sigma_3\otimes I_n)(K_0\otimes I_n)
 \varphi_4(\lambda)^{\diag(I_n,-I_n)/4}(-t)^{\diag(I_n,-I_n)/4}.
\end{equation}

The expansion \eqref{eq:app-airy-asymptotic} gives, on
$\partial U_{\hat\delta}(\sqrt2)$ as $t\to-\infty$,
\begin{equation}\label{eq:airy-matching-explicit}
 P^{(\sqrt2)}(\lambda)\hat P^{(\infty)}(\lambda)^{-1}
 =I_{2n}+O((-t)^{-3/2}).
\end{equation}
By the symmetry \eqref{eq:Psi-reflection}, a local parametrix
$P^{(-\sqrt2)}$ near $\lambda=-\sqrt2$ is constructed similarly and
satisfies a matching condition analogous to \eqref{eq:airy-matching-explicit}
on $\partial U_{\hat\delta}(-\sqrt2)$.

%
\subsection{Local parametrix near $\lambda=0$ as $t\to-\infty$}

We formulate the local RH problem with the exact jumps.
\begin{rhproblem}\label{rh:rho-negative-origin-model}
\begin{enumerate}
\item $\hat P^{(0)}(\lambda)$ is analytic for
$\lambda\in U_{\hat\delta}(0)\setminus
(\pi_2\cup\pi_5\cup\pi_7\cup\pi_8\cup
\gamma_{2,+}\cup\gamma_{2,-}^{-1})$; see the corresponding arcs near
$0$ in Figure~\ref{fig:rho-negative-contour}.
\item Number the six origin rays counterclockwise as
$\pi_7$, $\gamma_{2,+}$, $\pi_2$, $\pi_8$,
$\gamma_{2,-}^{-1}$ and $\pi_5$. On the $k$th ray, the jump is
\begin{equation}\label{eq:negative-origin-exact-jumps}
 \hat P^{(0)}_+(\lambda)=\hat P^{(0)}_-(\lambda)
 E_{c,-}(\lambda)^{-1}J_{\epsilon,k}E_{c,+}(\lambda).
\end{equation}
Let $\mathrm I$ and $\mathrm{II}$ be the regions to the left and right
of $\gamma_{2,-}^{-1}\cup\gamma_{2,+}$, respectively. Put $c=\sqrt2/3$
and define
\begin{equation}\label{eq:negative-origin-right-factor}
 E_c(\lambda)=\begin{cases}
 e^{(-t)^{3/2}(\hat g(\lambda)+c)\diag(I_n,-I_n)}
 (-t)^{I_2\otimes D_{7}},&\lambda\in\mathrm I,\\
 e^{(-t)^{3/2}(\hat g(\lambda)-c)\diag(I_n,-I_n)}
 (-t)^{I_2\otimes D_{7}},&\lambda\in\mathrm{II}.
 \end{cases}
\end{equation}
Define
\begin{equation}\label{eq:negative-origin-exponential-gauges}
 E_\pm=e^{(-t)^{3/2}(I_2\otimes D_{8}\mp c\diag(I_n,-I_n))}.
\end{equation}
The exact constant jump factors are
\begin{equation}\label{eq:negative-origin-constant-jumps}
 J_{\epsilon,k}=\begin{cases}
 E_+S_6S_1\Sigma_1E_+^{-1},&k=1,\\
 \Sigma_1^{-1},&k=2,\\
 S_2,&k=3,\\
 E_-S_3\widetilde S_4\Sigma_2E_-^{-1},&k=4,\\
 \Sigma_2^{-1}F,&k=5,\\
 S_5,&k=6.
 \end{cases}
\end{equation}
\item On the boundary $\partial U_{\hat\delta}(0)$,
$\hat P^{(0)}(\lambda)=(I_{2n}+O((-t)^{-3/4}))\hat P^{(\infty)}(\lambda)$
as $t\to-\infty$.
\end{enumerate}
\end{rhproblem}

Let $\Omega_1$ be the sector between $\pi_5$ and $\pi_7$, and let
$\Omega_{j+1}$ follow $\Omega_j$ across the $j$th ray in the order
specified above. Put
\begin{equation}
 X_R=\sum_{j=1}^{n-1}\ell_jE_{j+1,j},\qquad
 X_L=D^{-1}X_RD,
\end{equation}
where, for $1\le j<n$,
\begin{equation}\label{eq:ell-sine-general}
 \ell_j=4e^{i\pi[(2j-n\delta_{j,n-1})\rho+1/n]}
 \sin(\pi j\rho)\sin\!\left(\pi\left(\frac1n+j\rho\right)\right).
\end{equation}
For $k\in\{1,\ldots,6\}$, define the retained constant jump factors by
\begin{equation}\label{eq:negative-origin-retained-jumps}
 J_{0,k}=\begin{cases}
 N(X_R),&k=1,\\
 \Sigma_1^{-1},&k=2,\\
 S_2,&k=3,\\
 U(X_L),&k=4,\\
 \Sigma_2^{-1}F,&k=5,\\
 S_5,&k=6
 \end{cases}.
\end{equation}
Define
\begin{equation}\label{eq:negative-origin-sector-corrections}
 \begin{aligned}
 T_1={}&I_{2n}-
 \frac{\displaystyle\prod_{m=1}^6J_{0,m}
       -\cos(2\pi\theta)I_{2n}}
      {2\sin^2(2\pi\theta)}\\
 &\qquad\times\left(
 \prod_{m=1}^6J_{\epsilon,m}-\prod_{m=1}^6J_{0,m}\right),\\
 T_{j+1}={}&J_{0,j}^{-1}T_jJ_{\epsilon,j},\qquad 1\le j\le5.
 \end{aligned}
\end{equation}
The matrix $T_1$ is chosen to 
satisfy the algebraic equation
\begin{equation}\label{eq:negative-origin-algebraic-equation}
 \left(\prod_{j=1}^6J_{0,j}\right)T_1
 =T_1\left(\prod_{j=1}^6J_{\epsilon,j}\right).
\end{equation}

Indeed, write $X_\epsilon=\prod_{j=1}^6J_{\epsilon,j}$ and
$X_0=\prod_{j=1}^6J_{0,j}$ in the indicated order.
By \eqref{eq:negative-origin-constant-jumps},
$X_\epsilon=E_+S_6\mathcal R^2S_6^{-1}E_+^{-1}$.
To see the limiting product, put $\tau=(-t)^{3/2}$. In
$S_6S_1\Sigma_1$ the diagonal blocks are identity plus a first
subdiagonal, the $12$ block is diagonal, and the $21$ block has
only first and second subdiagonals. In $S_3\widetilde S_4\Sigma_2$
the roles of the off-diagonal blocks are reversed. Each step below
the diagonal contributes $e^{-2c\tau}$ under the $D_8$ conjugation.
The remaining exponential factor in $E_\pm$ compensates exactly
one step in the $21$ and $12$ blocks, respectively. The surviving
coefficients are $\ell_j$ and $D_{jj}\ell_j/D_{j+1,j+1}$, by
\eqref{eq:stokes-ABC}. Hence $J_{\epsilon,j}-J_{0,j}=O(e^{-2c\tau})$.
The same quadratic identity as for
\eqref{eq:positive-origin-sector-corrections} applies to $X_\epsilon$
and its limit $X_0$. It gives \eqref{eq:negative-origin-algebraic-equation},
so the recursion closes after the sixth ray and
$T_j=I_{2n}+O(e^{-2c\tau})$. Since the corresponding $\hat g\pm c$
vanishes quadratically, conjugation on the matching circle costs
at most $e^{C\hat\delta^2\tau}$.

To solve the RH problem, define the conformal mapping
\begin{equation}\label{eq:rho-origin-conformal-coordinate}
 \varphi_6(\lambda)=
 \begin{cases}
 2\sqrt{c+\hat g(\lambda)},&\lambda\in\mathrm I,\\
 2\sqrt{c-\hat g(\lambda)},&\lambda\in\mathrm{II},
 \end{cases}
\end{equation}
where $\varphi_6(\lambda)=2^{1/4}\lambda+O(\lambda^2)$ as $\lambda\to0$. Using the Whittaker
parametrix $\Phi^{(\mathrm W)}_{\alpha_j,\beta_j}$
in Appendix~\ref{app:whittaker-model}, we obtain, for
$\lambda\in\Omega_j$,
\begin{equation}\label{eq:rho-origin-parametrix-source}
 \begin{aligned}
 \hat P^{(0)}(\lambda)={}&E^{(0)}(\lambda)P_5
 \operatorname{diag}\Bigl(\Phi^{(\mathrm W)}_{\alpha_1,\beta_1}((-t)^{3/4}\varphi_6(\lambda)),\ldots,\\
 &\qquad\Phi^{(\mathrm W)}_{\alpha_{n-1},\beta_{n-1}}((-t)^{3/4}\varphi_6(\lambda)),
 e^{(-t)^{3/2}\varphi_6(\lambda)^2\sigma_3/4}
 \bigl((-t)^{3/4}\varphi_6(\lambda)\bigr)^{\theta\sigma_3}\Bigr)
 P_5^{-1}M_4^{-1}T_j\\
 &\times\begin{cases}
 e^{(-t)^{3/2}(\hat g+c)\diag(I_n,-I_n)}(-t)^{I_2\otimes D_{7}},
 &\lambda\in\mathrm I,\\
 e^{(-t)^{3/2}(\hat g-c)\diag(I_n,-I_n)}(-t)^{I_2\otimes D_{7}},
 &\lambda\in\mathrm{II},
 \end{cases}
 \end{aligned}
\end{equation}
Here $M_4=\Sigma_1$ in $\mathrm I$ and $M_4=I_{2n}$ in
$\mathrm{II}$, and $P_5$ is the permutation matrix
\begin{equation}
 P_5=(e_1,e_{n+2},e_2,e_{n+3},\ldots,e_{n-1},e_{2n},e_n,e_{n+1}).
\end{equation}
For $1\le j<n$, put $\nu_j=j\rho+1/(2n)$.
The parameters of $\Phi^{(\mathrm W)}_{\alpha_j,\beta_j}$ are
\begin{equation}\label{eq:whittaker-parameters}
 \begin{aligned}
 \mu&=\frac12-\frac{1}{2n},\\
 \alpha_j&=-\frac{iD_{jj}e^{-2\pi i\nu_j}2^{2\nu_j-1}}{\pi D_{j+1,j+1}}
       \Gamma(1+j\rho)\Gamma\!\left(\frac1n+j\rho\right),\qquad
 \beta_j=\frac{2j\rho}{\alpha_j}.
 \end{aligned}
\end{equation}
The analytic prefactor is
\begin{equation}\label{eq:rho-origin-prefactor-source}
 E^{(0)}(\lambda)=\hat P^{(\infty)}(\lambda)M_4
 \varphi_6(\lambda)^{-(2\sigma_3\otimes D_{6}+I_2\otimes\Lambda_\rho)}(-t)^{-\frac32\sigma_3\otimes D_{6}-\frac34I_2\otimes\Lambda_\rho-I_2\otimes D_{7}}.
\end{equation}
The prefactor has the form $E^{(0)}=H_c (-t)^{-\frac32\sigma_3\otimes D_{6}-\frac34I_2\otimes\Lambda_\rho-I_2\otimes D_{7}}$, where $H_c$ is
analytic and invertible at the origin. In the reference sector,
\begin{equation}\label{eq:general-origin-prefactor}
 H_c(0)=(K_0\otimes I_n)^{-1}
 2^{-(14\sigma_3\otimes D_{6}+I_2\otimes\Lambda_\rho)/4}
 e^{i\pi\sigma_3\otimes D_{6}}.
\end{equation}
By \eqref{eq:Lambda10-general} and \eqref{eq:Lambda9-general}, the
diagonal exponent of $-t$ in \eqref{eq:rho-origin-prefactor-source}
has equal entries in positions $j$ and $n+j+1$ for $1\le j<n$.
Thus this power of $-t$ commutes with the embedded Whittaker
coefficients and cancels in the matching.
Similarly to \eqref{eq:positive-origin-conjugated-correction}, for a
sufficiently small fixed $\hat\delta>0$, uniformly on
$\partial U_{\hat\delta}(0)$,
\begin{equation}\label{eq:negative-origin-correction-estimate}
 \begin{aligned}
 &e^{-(-t)^{3/2}(\hat g(\lambda)\pm c)\diag(I_n,-I_n)}T_j
 e^{(-t)^{3/2}(\hat g(\lambda)\pm c)\diag(I_n,-I_n)}\\
 &\qquad=I_{2n}+O(e^{-c_0(-t)^{3/2}}),\qquad j=1,\ldots,6,
 \end{aligned}
\end{equation}
where the upper sign is used in $\mathrm I$ and the lower sign in
$\mathrm{II}$, for some $c_0>0$ as $t\to-\infty$, uniformly for $\rho$
in a sufficiently small complex neighborhood of $[0,1/n]$.
The matrix $\hat P^{(0)}(\lambda)$ satisfies the jump condition
\eqref{eq:negative-origin-exact-jumps} and, on the boundary
$\partial U_{\hat\delta}(0)$, the matching condition
\begin{equation}\label{eq:Whittaker-matching-general}
 \hat P^{(0)}(\lambda)\hat P^{(\infty)}(\lambda)^{-1}
 =I_{2n}+O((-t)^{-3/4}),\qquad t\to-\infty,
\end{equation}
for a sufficiently small fixed $\hat\delta>0$, uniformly for $\rho$ in
a compact complex neighborhood of $[0,1/n]$.

\subsection{The error RH problem}\label{sec:error-rh-problem}
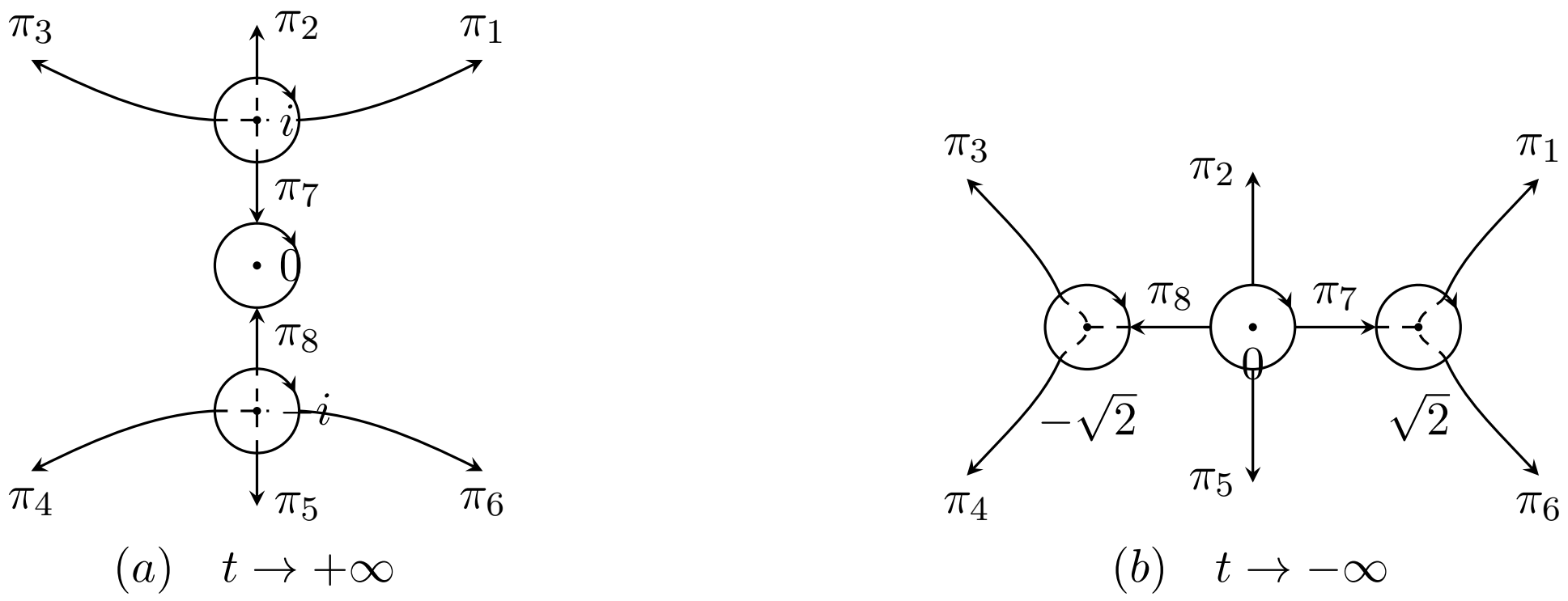
\begin{figure}[htbp]
\centering
\begin{minipage}[t]{.47\textwidth}
\centering
\begin{tikzpicture}[scale=.82,>=stealth,line width=.6pt,
  circlearrow/.style={postaction={decorate},decoration={markings,
    mark=at position .18 with {\arrow{stealth}}}}]
  \draw[dashed] (-.42,1.45)--(.12,1.45);
  \draw[dashed] (.39,1.45)--(.42,1.45);
  \draw[dashed] (0,1.03)--(0,1.87);
  \draw[dashed] (-.42,-1.45)--(.12,-1.45);
  \draw[dashed] (0,-1.87)--(0,-1.03);
  \foreach \y in {1.45,0,-1.45} {
    \draw[circlearrow] (0,\y+.42) arc[start angle=90,end angle=-270,radius=.42];
    \fill (0,\y) circle (1.15pt);
  }
  \draw[->] (.42,1.45) .. controls (1.0,1.48) and (1.55,1.7) .. (2.25,2.05)
    node[above] {$\pi_1$};
  \draw[->] (0,1.87)--(0,2.4) node[right] {$\pi_2$};
  \draw[->] (-.42,1.45) .. controls (-1.0,1.48) and (-1.55,1.7) .. (-2.25,2.05)
    node[above] {$\pi_3$};
  \draw[->] (-.42,-1.45) .. controls (-1.0,-1.48) and (-1.55,-1.7) .. (-2.25,-2.05)
    node[below] {$\pi_4$};
  \draw[->] (0,-1.87)--(0,-2.4) node[right] {$\pi_5$};
  \draw[->] (.42,-1.45) .. controls (1.0,-1.48) and (1.55,-1.7) .. (2.25,-2.05)
    node[below] {$\pi_6$};
  \draw[->] (0,1.03)--(0,.42) node[midway,right] {$\pi_7$};
  \draw[->] (0,-1.03)--(0,-.42) node[midway,right] {$\pi_8$};
  \node[right] at (.05,1.45) {$i$};
  \node[right] at (.05,0) {$0$};
  \node[right] at (.05,-1.45) {$-i$};
\end{tikzpicture}\\[-1mm]
$(a)\quad t\to+\infty$
\end{minipage}\hfill
\begin{minipage}[t]{.50\textwidth}
\centering
\begin{tikzpicture}[scale=.82,>=stealth,line width=.6pt,
  circlearrow/.style={postaction={decorate},decoration={markings,
    mark=at position .18 with {\arrow{stealth}}}}]
  \foreach \x in {-1.65,0,1.65} {
    \draw[circlearrow] (\x,.42) arc[start angle=90,end angle=-270,radius=.42];
    \fill (\x,0) circle (1.15pt);
  }
  \draw[->] (1.92,.32) .. controls (2.1,.72) and (2.4,1.0) .. (2.85,1.48)
    node[above] {$\pi_1$};
  \draw[->] (0,.42)--(0,1.55) node[left] {$\pi_2$};
  \draw[->] (-1.92,.32) .. controls (-2.1,.72) and (-2.4,1.0) .. (-2.85,1.48)
    node[above] {$\pi_3$};
  \draw[->] (-1.92,-.32) .. controls (-2.1,-.72) and (-2.4,-1.0) .. (-2.85,-1.48)
    node[below] {$\pi_4$};
  \draw[->] (0,-.42)--(0,-1.55) node[left] {$\pi_5$};
  \draw[->] (1.92,-.32) .. controls (2.1,-.72) and (2.4,-1.0) .. (2.85,-1.48)
    node[below] {$\pi_6$};
  \draw[->] (.42,0)--(1.23,0) node[midway,above] {$\pi_7$};
  \draw[->] (-.42,0)--(-1.23,0) node[midway,above] {$\pi_8$};
  \draw[dashed] (1.23,0)--(1.65,0);
  \draw[dashed] (1.92,.32) .. controls (1.86,.19) and (1.65,.18) .. (1.65,0)
    .. controls (1.65,-.18) and (1.86,-.19) .. (1.92,-.32);
  \draw[dashed] (-1.23,0)--(-1.65,0);
  \draw[dashed] (-1.92,.32) .. controls (-1.86,.19) and (-1.65,.18) .. (-1.65,0)
    .. controls (-1.65,-.18) and (-1.86,-.19) .. (-1.92,-.32);
  \node[below] at (0,-.05) {$0$};
  \node[below] at (1.65,-.48) {$\sqrt2$};
  \node[below] at (-1.65,-.48) {$-\sqrt2$};
\end{tikzpicture}\\[-1mm]
$(b)\quad t\to-\infty$
\end{minipage}
\caption{The jump contours for $R$; cf.\
\cite[Figures~11 and 23]{IP}. The dashed curves in the discs carry
exponentially small jumps.}
\label{fig:general-error-contours}
\end{figure}

Let $P_\infty$ and $P_a$ denote the global and local parametrices,
respectively. For $t>0$, let $S$ be the transformed matrix in
\eqref{eq:positive-gauge}. For $t<0$, put $S=\hat S$,
$P_\infty=\hat P^{(\infty)}$, $P_0=\hat P^{(0)}$, and
$P_{\pm\sqrt2}=P^{(\pm\sqrt2)}$, where $\hat S$ is given by
\eqref{eq:negative-transformations}.
We define
\begin{equation}\label{eq:R-definition-general}
 R(\lambda)=
 \begin{cases}
  S(\lambda)P_a(\lambda)^{-1},&\lambda\in U_\delta(a),\\
  S(\lambda)P_\infty(\lambda)^{-1},&
       \lambda\notin\displaystyle\bigcup_a U_\delta(a).
 \end{cases}
\end{equation}
The local disks are centered at $a=0,\pm i$ for $t>0$ and at
$a=0,\pm\sqrt2$ for $t<0$. Their boundary circles are oriented
clockwise. Let $\Sigma_R$ be the contour in
Figure~\ref{fig:general-error-contours}. Then $R$ satisfies the following RH
problem.
\begin{rhproblem}\label{rh:rho-error}
\begin{enumerate}
\item $R(\lambda)$ is analytic in $\mathbb C\setminus\Sigma_R$ and
bounded at the finite contour vertices.
\item The jumps are
\begin{equation}
 R_+(\lambda)=R_-(\lambda)
 \begin{cases}
 P_a(\lambda)P_\infty(\lambda)^{-1},
 &\lambda\in\partial U_\delta(a),\\[1mm]
 P_{\infty,-}(\lambda)J_S(\lambda)P_{\infty,+}(\lambda)^{-1},
 &\lambda\in\Sigma_R\setminus\displaystyle\bigcup_a\overline{U_\delta(a)},\\[1mm]
 P_{a,-}(\lambda)J_S(\lambda)P_{a,+}(\lambda)^{-1},
 &\lambda\in\Sigma_R\cap U_\delta(a),\quad a\ne0.
 \end{cases}
\end{equation}
We denote the jump matrix by $J_R$.
\item As $\lambda\to\infty$, $R(\lambda)=I_{2n}+O(\lambda^{-1})$.
\end{enumerate}
\end{rhproblem}

The matching conditions and the exponentially small remaining jumps give
\begin{equation}\label{eq:main-error-small-norm}
 \|J_R-I_{2n}\|_{L^1(\Sigma_R)\cap L^2(\Sigma_R)\cap L^\infty(\Sigma_R)}
 =O(|t|^{-3/4}),\qquad t\to\pm\infty,
\end{equation}
uniformly for $\rho$ in a sufficiently small complex neighborhood of
$[0,1/n]$.  Standard small-norm theory and Cauchy's estimate give
\begin{equation}\label{eq:error-matrix-uniform-estimate}
 R(\lambda)=I_{2n}+O(|t|^{-3/4}),\qquad
 \partial_\rho^kR(\lambda)=O(|t|^{-3/4}),\quad k\ge1,
 \qquad t\to\pm\infty,
\end{equation}
for every fixed $k$, uniformly for $\rho$ in a smaller complex
neighborhood of $[0,1/n]$
and for $\lambda$ in compact sets at a fixed positive distance from the
jump contour.  Thus RH Problem~\ref{rh:rho-error} is a small-norm RH problem
and is uniquely solvable for sufficiently large $|t|$. Tracing back the
transformations gives unique solvability of the RH problem $\Psi$ for the
special Stokes family \eqref{eq:special-Stokes}.  

At infinity,
\begin{equation}
 R(\lambda)=I_{2n}+\frac{R_1}{\lambda}+O(\lambda^{-2}),
 \qquad \lambda\to\infty.
\end{equation}
To extract $R_1$, put $\Delta=J_R-I_{2n}$. The Cauchy formula and
$\|R_--I_{2n}\|_{L^2}=O(|t|^{-3/4})$ give
\[
 R_1=-\frac{1}{2\pi i}\int_{\Sigma_R}\Delta(\lambda)\,d\lambda
       +O(|t|^{-3/2}).
\]
Since the circles are clockwise, each first matching term contributes
its residue with a plus sign. At $i$ the pole comes from
$\varphi_1^{-1}$, with residue $1/(i\sqrt2)$, and reflection gives
the contribution at $-i$. Hence, as $t\to+\infty$,
\begin{equation}\label{eq:rho-positive-R1-full}
 R_1=t^{-3/4}(A_i-JA_iJ)+O(t^{-3/2}),
\end{equation}
where
\begin{equation}\label{eq:positive-Ai-coefficient}
 \begin{aligned}
 A_i={}&\frac1{i\sqrt2}
 e^{\frac{i\pi}{2}(D_{4}-D_{3})}2^{D_{4}-D_{3}/2}
 \sum_{j=1}^{n-1}\bigl(-a_j e_{j+1}e_{n+j}^{\mathsf T}
       +b_j e_{n+j}e_{j+1}^{\mathsf T}\bigr)\\
 &\times 2^{D_{3}/2-D_{4}}e^{\frac{i\pi}{2}(D_{3}-D_{4})}.
 \end{aligned}
\end{equation}
For every fixed $k\ge0$, the $k$th $\rho$-derivative of the remainder in
\eqref{eq:rho-positive-R1-full} is $O(t^{-3/2})$, uniformly for $\rho$
in a sufficiently small complex neighborhood of $[0,1/n]$.
For $t\to-\infty$ only the origin contributes at order
$(-t)^{-3/4}$: the first Whittaker coefficient in
\eqref{eq:appendix-whittaker-infinity} is multiplied by
$1/\varphi_6'(0)=2^{-1/4}$. Thus
\begin{equation}\label{eq:rho-negative-R1-full}
 R_1=\frac{(-t)^{-3/4}}{2^{1/4}}\sum_{j=1}^{n-1}H_c(0)
 \bigl(-\alpha_j E_{j,n+j+1}+\beta_j E_{n+j+1,j}\bigr)H_c(0)^{-1}
 +O((-t)^{-3/2}),
\end{equation}
where $H_c(0)$ is given in \eqref{eq:general-origin-prefactor}. For
 every fixed $k\ge0$, the $k$th $\rho$-derivative of the remainder in
\eqref{eq:rho-negative-R1-full} is $O((-t)^{-3/2})$, uniformly for
$\rho$ in a sufficiently small complex neighborhood of $[0,1/n]$.

The matrix $R(\lambda)$ is analytic at $\lambda=0$ and satisfies
\begin{equation}
 R(0)=I_{2n}+O(|t|^{-3/4}),\qquad
 \partial_\rho^kR(0)=O(|t|^{-3/4}),\quad k\ge1,
\end{equation}
uniformly on the same smaller neighborhood.


\section{Proofs of Theorems~\ref{thm:physical-asymptotics} and~\ref{thm:tail}}\label{sec:physical-asymptotics}

\subsection{Proof of Theorem~\ref{thm:physical-asymptotics}}
\label{sec:particle-asymptotics}
The unique solvability of RH Problem~\ref{rh:family} for sufficiently
large $|t|$, uniformly for $\rho\in[0,1/n]$, was established in
Section~\ref{sec:error-rh-problem}; see \eqref{eq:error-matrix-uniform-estimate}
and the argument following it.

To derive the leading terms in \eqref{eq:main-family-particle-plus} and
\eqref{eq:main-family-particle-minus}, we use
\eqref{eq:rho-positive-R1-full} and \eqref{eq:rho-negative-R1-full} and define
\begin{equation}
 \begin{aligned}
 H_0&=\diag\left(\frac{n+1}{2}-j\right)_{j=1}^n,\qquad
 Q_+=-i(A_i-JA_iJ)_{12},\\
 Q_-&=-\frac{i}{2^{1/4}}\left[\sum_{j=1}^{n-1}H_c(0)
 \bigl(-\alpha_j E_{j,n+j+1}+\beta_j E_{n+j+1,j}\bigr)
 H_c(0)^{-1}\right]_{12}.
 \end{aligned}
\end{equation}
Here $A_i$ and $J$ are defined in \eqref{eq:positive-Ai-coefficient} and
\eqref{eq:reflection-matrix-J}, respectively, while $\alpha_j,\beta_j$
and $H_c(0)$ are given in \eqref{eq:whittaker-parameters} and
\eqref{eq:general-origin-prefactor}. The $E_{jk}$ are matrix units, and
the subscript $12$ denotes the upper-right $n\times n$ block.
For $t>0$ and $t<0$, respectively, define
\begin{equation}
 D_+(t)=e^{(2/3)t^{3/2}H_0}t^{-D_{1}+\Lambda_\rho/2},\qquad
 D_-(t)=e^{-(2\sqrt2/3)|t|^{3/2}H_0}|t|^{D_{7}+\Lambda_\rho/2}.
\end{equation}
The RH reconstruction and \eqref{eq:rho-positive-R1-full}--
\eqref{eq:rho-negative-R1-full} give
\begin{equation}\label{eq:leading-matrix-tail}
 \begin{aligned}
 D_+^{-1}q(t)D_+&=t^{-1/4}\bigl(Q_++O(t^{-3/4})\bigr),
 &&t\to+\infty,\\
 D_-^{-1}q(t)D_-&=-\sqrt{|t|/2}I_n
 +|t|^{-1/4}\bigl(Q_-+O(|t|^{-3/4})\bigr),
 &&t\to-\infty.
 \end{aligned}
\end{equation}
The matrices $Q_\pm$ are tridiagonal with zero diagonal. The reflection
formula \eqref{eq:Psi-reflection} together with \eqref{eq:weber-coeff} gives
\begin{equation}\label{eq:Q-plus-adjacent-product}
 (Q_+)_{j,j+1}(Q_+)_{j+1,j}=-\frac{j\rho}{2},
 \qquad j=1,\ldots,n-1.
\end{equation}
For the second expansion in \eqref{eq:leading-matrix-tail},
$D_-^{-1}(D_-)_t=\sqrt{2|t|}\,H_0+O(|t|^{-1})$.
Differentiating the conjugated remainder as explained at the end of
Section~\ref{sec:steepest}, we obtain
$D_-^{-1}pD_-=\sqrt2\,|t|^{1/4}[H_0,Q_-]+O(|t|^{-1/2})$.
Taking the leading term of $[q,p]=\Lambda_\rho$ and summing
its first $j$ diagonal entries gives
\begin{equation}
 \sqrt2[Q_-,[H_0,Q_-]]=\Lambda_\rho,\qquad
 (Q_-)_{j,j+1}(Q_-)_{j+1,j}=-\frac{j\rho}{2\sqrt2},
 \quad j=1,\ldots,n-1.
\end{equation}
Let $\operatorname{He}_n$ be the monic Hermite polynomial orthogonal
with respect to $e^{-x^2/2}$, and let $u_1,\ldots,u_n$ be its zeros.
Expanding the characteristic polynomial of $Q_+$ along its last row
gives the Hermite recurrence and hence, for $\rho>0$,
\begin{equation}\label{eq:Hermite-determinant}
 \det(zI_n-Q_+)=\left(i\sqrt{\frac\rho2}\right)^n
 \operatorname{He}_n\!\left(\frac{z}{i\sqrt{\rho/2}}\right).
\end{equation}
The eigenvalues of $Q_+$ are $i\sqrt{\rho/2}\,u_j$, which, by
\eqref{eq:leading-matrix-tail} and the symmetry of the Hermite zeros,
give the leading term in \eqref{eq:main-family-particle-plus}. The same
calculation shows that the eigenvalues of $Q_-$ are
$i2^{-3/4}\sqrt\rho\,u_j$, giving the leading term in
\eqref{eq:main-family-particle-minus}.

To determine the later coefficients in
\eqref{eq:main-family-particle-plus} and
\eqref{eq:main-family-particle-minus}, we use the complete asymptotic
expansions of $x_j(t)$ for $\rho>0$ obtained by expanding the local
parametrices and the small-norm RH equation to arbitrary order; cf.
\cite[Theorem~7.10]{DKMVZ}. For $t\to+\infty$, write
\begin{equation}
 x_j(t)=-i\sqrt{\frac\rho2}\,u_jt^{-1/4}+c_{j,1}t^{-1}
 +c_{j,2}t^{-7/4}+c_{j,3}t^{-5/2}+O(t^{-13/4}).
\end{equation}
Put $u=(u_1,\ldots,u_n)^T$ and $c_1=(c_{1,1},\ldots,c_{n,1})^T$,
and write powers of $u$ componentwise, so that
$u^m=(u_1^m,\ldots,u_n^m)^T$. For $j\ne k$, the expansion gives
\[
 \begin{aligned}
 (x_j-x_k)^{-3}={}&
 \frac{t^{3/4}}{[-i\sqrt{\rho/2}\,(u_j-u_k)]^3}
 -\frac{12(c_{j,1}-c_{k,1})}{\rho^2(u_j-u_k)^4}
 +O(t^{-3/4}).
 \end{aligned}
\]
Substituting into \eqref{eq:particle}, the terms of order $t^{3/4}$
cancel by $\sum_{k\ne j}(u_j-u_k)^{-3}=u_j/8$. Since
$x_j''=O(t^{-9/4})$, comparison of the constant terms gives
\begin{equation}
 c_{j,1}+24\sum_{k\ne j}
 \frac{c_{j,1}-c_{k,1}}{(u_j-u_k)^4}=-\theta,
 \qquad j=1,\ldots,n.
\end{equation}
The coefficient matrix $M$ of this system is
\begin{equation}
 M_{jk}=\begin{cases}
 1+24\displaystyle\sum_{\ell\ne j}\dfrac{1}{(u_j-u_\ell)^4},&j=k,\\[2mm]
 -\dfrac{24}{(u_j-u_k)^4},&j\ne k.
 \end{cases}
\end{equation}
Thus $Mc_1=-\theta\mathbf1$, where $\mathbf1=(1,\ldots,1)^T$.
The matrix $M$ is positive definite: for $v\in\mathbb C^n$,
\[
 v^*Mv=\sum_{j=1}^n|v_j|^2
 +24\sum_{j<k}\frac{|v_j-v_k|^2}{(u_j-u_k)^4}.
\]
Since $M\mathbf1=\mathbf1$, the unique solution is
$c_1=-\theta\mathbf1$.

The Hermite equation also gives
\begin{equation}
 \sum_{k\ne j}\frac1{u_j-u_k}=\frac{u_j}{2},\qquad
 \sum_{k\ne j}\frac1{(u_j-u_k)^2}
 =\frac{4(n-1)-u_j^2}{12},\qquad
 \sum_{k\ne j}\frac1{(u_j-u_k)^3}=\frac{u_j}{8}.
\end{equation}
Since $c_1$ is constant, it cancels from $x_j-x_k$. Comparing the
terms of order $t^{-3/4}$ gives
\begin{equation}
 Mc_2=-\frac{i\rho^{3/2}}{\sqrt2}u^3,
 \qquad c_2=(c_{1,2},\ldots,c_{n,2})^T.
\end{equation}
The identities $Mu=4u$ and $M(u^3)=16u^3-12(2n-3)u$ give
\begin{equation}
 M\bigl(u^3+3(2n-3)u\bigr)=16u^3.
\end{equation}
Since $M$ is invertible, we obtain
\begin{equation}
 c_2=-\frac{i\rho^{3/2}}{16\sqrt2}
 \bigl(u^3+3(2n-3)u\bigr).
\end{equation}
Comparing the terms of order $t^{-3/2}$ gives
\begin{equation}
 Mc_3=-3\rho\theta u^2,
 \qquad c_3=(c_{1,3},\ldots,c_{n,3})^T.
\end{equation}
Since $M(u^2)=9u^2-8(n-1)\mathbf1$, we obtain
\begin{equation}
 c_3=-\frac{\rho\theta}{3}\bigl(u^2+8(n-1)\mathbf1\bigr).
\end{equation}
This completes \eqref{eq:main-family-particle-plus}.

For \eqref{eq:main-family-particle-minus} write $r=-t$,
$\varepsilon=r^{-3/4}$ and $x_j=-\sqrt{r/2}+r^{-1/4}y_j$.
Dividing \eqref{eq:particle} by $2r^{3/4}$ gives
\[
 y_j-\rho^2\sum_{k\ne j}(y_j-y_k)^{-3}
 +\tfrac{\varepsilon}{2}(\theta-3\sqrt2\,y_j^2)
 +\varepsilon^2 y_j^3=O(\varepsilon^3).
\]
Set $b=i2^{-3/4}\sqrt{\rho}$ and
$y=bu+\varepsilon v+\varepsilon^2 w+O(\varepsilon^3)$.
At the first two orders the same matrix $M$ occurs:
\[
 \begin{aligned}
 Mv&=-\tfrac{\theta}{2}\mathbf1-\tfrac{3\rho}{4}u^2,\qquad
 v=-\tfrac{\theta}{2}\mathbf1-\tfrac{\rho}{12}
     \bigl(u^2+8(n-1)\mathbf1\bigr),\\
 Mw&=b\sqrt2\left[-\tfrac{5\rho}{9}u^3+
          \left(\tfrac{(7-10n)\rho}{9}-\tfrac{3\theta}{2}\right)u\right].
 \end{aligned}
\]
For the quadratic term in the inverse cubes, use
$v_j-v_k=-\rho(u_j-u_k)(u_j+u_k)/12$ and the three Hermite sums above.
The identities for $Mu$ and $M(u^3)$ now give the stated coefficient
of $r^{-7/4}$.

Substituting \eqref{eq:main-family-particle-plus} and
\eqref{eq:main-family-particle-minus} into \eqref{eq:particle-H}
and using the identities
\begin{equation}\label{eq:hamiltonian-Hermite-sums}
 \begin{aligned}
 \sum_j u_j=\sum_j u_j^3&=0, &\quad
 \sum_j u_j^2&=n(n-1),\\
 \sum_j u_j^4&=n(n-1)(2n-3), &\quad
 \sum_{j<k}\frac1{(u_j-u_k)^2}&=\frac{n(n-1)}8,
 \end{aligned}
\end{equation}
we obtain \eqref{eq:main-family-H-plus} and
\eqref{eq:main-family-H-minus} for $\rho>0$.

\paragraph{Uniform estimates at $\rho=0$.}
Summing the particle expansions also gives, for $Q=\tr q$,
\[
 \begin{aligned}
 Q(t;\rho)&=-n\theta/t+O(t^{-5/2}),&&t\to+\infty,\\
 Q(t;\rho)&=-n\sqrt{|t|/2}
 -\bigl(n\theta/2+3n(n-1)\rho/4\bigr)|t|^{-1}
 +O(|t|^{-7/4}),&&t\to-\infty.
 \end{aligned}
\]
We need these bounds and the Hamiltonian errors, together with one
$\rho$-derivative, uniformly on the closed interval $[0,1/n]$.
Away from zero the Hermite recurrence gives simple, uniformly
separated leading eigenvalues on compact subsets of a small complex
neighborhood, using local branches of $\sqrt\rho$. The same
expansions therefore hold there, in particular on a fixed small
circle $|\rho|=\delta$. The individual labels can permute; the sums
and Hamiltonian are single-valued. By
\eqref{eq:error-matrix-uniform-estimate} the matrix expressions
for $Q$ and $H$ are holomorphic throughout the disk, and the terms
subtracted from them are polynomial in $\rho$. The maximum modulus
principle extends the error bounds from the circle to the disk.
Cauchy's estimate on smaller disks gives the same orders after
$\partial_\rho$. This proves uniformity up to and including $\rho=0$,
without differentiating coalescing eigenvalues.

\subsection{Boundary terms and the determinant at the origin}

\begin{proposition}[Asymptotics of $\tr(p\partial_\rho q)$]
\label{prop:boundary-difference}
Fix $n\ge3$ and $0\le\rho\le1/n$. As $t\to\pm\infty$, we have 
\begin{align}
 \tr(p\partial_\rho q)(t)
 &=-\frac{n(n-1)(2n-3)}4\rho\log t+b_+(\rho)
 +O\bigl(t^{-3/4}(1+\log t)\bigr),\quad t\to+\infty,\label{eq:bplus-general}\\
 \tr(p\partial_\rho q)(t)
 &=-n(n-1)^2\rho\log|t|+b_-(\rho)
 +O\bigl(|t|^{-3/4}(1+\log|t|)\bigr),\quad t\to-\infty,\label{eq:bminus-general}
\end{align}
uniformly for $\rho\in[0,1/n]$, where
\begin{equation}\label{eq:complex-boundary-constants}
 b_+(\rho)=\tr\bigl([H_0,Q_+]\partial_\rho Q_+\bigr),\qquad
 b_-(\rho)=\sqrt2\,\tr\bigl([H_0,Q_-]\partial_\rho Q_-\bigr).
\end{equation}
Their real parts satisfy
\begin{equation}\label{eq:bdifference-model}
 \Re\bigl(b_+(\rho)-b_-(\rho)\bigr)
 =-\rho\sum_{j=1}^{n-1}j^2\psi\!\left(\frac1n+j\rho\right)
 +\frac{n(n-1)(4n-5)}6\rho\log2,
\end{equation}
where $\psi=\Gamma'/\Gamma$ and the identity at $\rho=0$ is understood
by continuity.
\end{proposition}
\begin{proof}
For $t\to+\infty$, differentiating \eqref{eq:leading-matrix-tail}
and using $p=q_t$ gives
\begin{equation}
 \begin{aligned}
 D_+^{-1}pD_+&=t^{1/4}\bigl([H_0,Q_+]+O(t^{-3/4})\bigr),\\
 D_+^{-1}(\partial_\rho q)D_+
 &=t^{-1/4}\Bigl(\partial_\rho Q_+
 +\log t\,[\partial_\rho(-D_1+\Lambda_\rho/2),Q_+]
 +O\bigl(t^{-3/4}(1+\log t)\bigr)\Bigr).
 \end{aligned}
\end{equation}
By invariance of the trace under conjugation,
\begin{equation}
 \begin{aligned}
 \tr(p\partial_\rho q)={}&\tr\bigl([H_0,Q_+]\partial_\rho Q_+\bigr)\\
 &+\log t\,\tr\bigl([H_0,Q_+]
 [\partial_\rho(-D_1+\Lambda_\rho/2),Q_+]\bigr)
 +O\bigl(t^{-3/4}(1+\log t)\bigr).
 \end{aligned}
\end{equation}
The first term is $b_+(\rho)$. To calculate the logarithmic term, use
\eqref{eq:Q-plus-adjacent-product} and
\begin{equation}
 \partial_\rho\left[(-D_1+\Lambda_\rho/2)_{jj}
 -(-D_1+\Lambda_\rho/2)_{j+1,j+1}\right]
 =-\frac{3j}{2}+\frac n2\delta_{j,n-1}.
\end{equation}
Since $Q_+$ is tridiagonal and $(H_0)_{jj}-(H_0)_{j+1,j+1}=1$,
\begin{equation}
 \begin{aligned}
 &\tr\bigl([H_0,Q_+][\partial_\rho(-D_1+\Lambda_\rho/2),Q_+]\bigr)\\
 &\quad=-2\sum_{j=1}^{n-1}(Q_+)_{j,j+1}(Q_+)_{j+1,j}
 \partial_\rho\left[(-D_1+\Lambda_\rho/2)_{jj}
 -(-D_1+\Lambda_\rho/2)_{j+1,j+1}\right]\\
 &\quad=\rho\sum_{j=1}^{n-1}j\left(-\frac{3j}{2}
 +\frac n2\delta_{j,n-1}\right)
 =-\frac{n(n-1)(2n-3)}4\rho.
 \end{aligned}
\end{equation}
This proves \eqref{eq:bplus-general}. The negative-tail expansion
\eqref{eq:bminus-general} follows in the same way from the second
formula in \eqref{eq:leading-matrix-tail}.

To calculate the difference of the finite terms, the Weber and Whittaker
coefficients and the gamma reflection formula give, for $0<\rho\le1/n$,
\begin{equation}
 \partial_\rho\log\left|
 \frac{(Q_+)_{j+1,j}(Q_-)_{j,j+1}}
 {(Q_+)_{j,j+1}(Q_-)_{j+1,j}}\right|
 =(-4j+n\delta_{j,n-1})\log2
 +2j\psi\!\left(\frac1n+j\rho\right).
\end{equation}
Using the adjacent products of $Q_\pm$ and
\eqref{eq:complex-boundary-constants}, we obtain
\begin{equation}
 \begin{aligned}
 \Re\bigl(b_+(\rho)-b_-(\rho)\bigr)
 &=-\frac\rho2\sum_{j=1}^{n-1}j\left[
 (-4j+n\delta_{j,n-1})\log2
 +2j\psi\!\left(\frac1n+j\rho\right)\right].
 \end{aligned}
\end{equation}
Since $\sum_{j=1}^{n-1}j^2=n(n-1)(2n-1)/6$, this gives
\eqref{eq:bdifference-model}. The result at $\rho=0$ follows by continuity.
\end{proof}

At the origin, let $\Psi=G(z;t,\rho)z^{-\theta\diag(I_n,-I_n)}E$ in the
reference sector, and write
\begin{equation}\label{eq:origin-minor-definition}
 G(0;t,\rho)=(K_0\otimes I_n)\operatorname{diag}(r_1,r_2),
 \qquad \mathcal M(t;\rho)=2^{-n/2}\det r_1(t;\rho).
\end{equation}
The time equation gives $(r_1)_t=qr_1$.
\begin{proposition}[Asymptotics of $\mathcal M$]
\label{prop:minor-relative}
Fix $n\ge3$ and $0\le\rho\le1/n$. We have
\begin{equation}
\begin{aligned}
 \mathcal M(t;\rho)&=c_+(\rho)t^{-n\theta}
                         (1+O(t^{-3/4})),&&t\to+\infty,\\
 \mathcal M(t;\rho)&=c_-(\rho)
 |t|^{n\theta/2+3n(n-1)\rho/4}
 e^{(2n/(3\sqrt2))|t|^{3/2}}(1+O(|t|^{-3/4})),&&t\to-\infty,
\end{aligned}
\end{equation}
where
\begin{align}\label{eq:general-model-origin-amplitudes}
 c_+(\rho)&=e^{\frac{\pi i}{2}(n\theta+n(n-1)\rho)}
 2^{n(2\theta-1)}\Gamma(1/n)^n\pi^{-n/2},\notag\\
 c_-(\rho)&=e^{\frac{\pi i}{2}(n\theta+n(n-1)\rho)}
 2^{(3n\theta-n)/2+5n(n-1)\rho/4}
 \frac{\Gamma(1/n)^{n-1}}{\prod_{j=1}^{n-1}\Gamma(1/n+j\rho)}.
\end{align}
The relative error terms and their first $\rho$-derivatives are uniform for
$\rho\in[0,1/n]$.
\end{proposition}
\begin{proof}
For $t\to+\infty$, in the sector $0<\arg\lambda<\pi/6$,
we have $Z=\Phi$ and $S=RP^{(0)}$. Thus the transformations
\eqref{eq:positive-Phi-transform} and \eqref{eq:positive-gauge}, together
with the local parametrix \eqref{eq:general-Bessel}, give
\begin{equation}
 t^{-\frac12(I_2\otimes\Lambda_\rho)}\Psi(\sqrt t\lambda)
 =G_+^{-1}R(\lambda)P^{(\infty)}(\lambda)
 \Phi_B(t^{3/2}\varphi_3(\lambda))T_1G_+.
\end{equation}
Using the origin behavior and \eqref{eq:origin-frame-minor}, together with
the Bessel model \eqref{eq:app-bessel-model} and conformal map
\eqref{eq:positive-origin-conformal-map}, in
\eqref{eq:origin-minor-definition} gives
\begin{equation}
 \mathcal M(t;\rho)=t^{-n\theta}(i/2)^{-n\theta}
 \left(\frac{e^{i\pi\theta}2^{\theta-1}\Gamma(1/n)}{\sqrt\pi}\right)^n
 \det P^{(\infty)}_{11}(0)\,(1+O(t^{-3/4})).
\end{equation}
By
\eqref{eq:outer-plus},
\begin{equation}
 \det P^{(\infty)}_{11}(0)=e^{\pi i\rho n(n-1)/2}.
\end{equation}
This proves the first formula in \eqref{eq:general-model-origin-amplitudes}.

For $t\to-\infty$, take $\lambda$ near zero just above the
positive real axis. The multipliers in \eqref{eq:negative-Z-transform}
and \eqref{eq:negative-T-transform} are $M_2=S_1$ and $M_3=\Sigma_1$.
In undoing the transformations, \eqref{eq:origin-frame-minor} selects
the columns
\[
 \Sigma_1^{-1}S_1^{-1}\binom{I_n}{0}=-\binom{0}{I_n}A_0^{-1}.
\]
In the model of \eqref{eq:rho-origin-parametrix-source}, put
$\zeta=(-t)^{3/4}\varphi_6(\lambda)$. After permutation by $P_5$,
the lower-right block of the coefficient of $\zeta^{-\theta}$ in
the Whittaker model is $\diag(1,w_1,\ldots,w_{n-1})$, where
\[
 w_j=2^{-j\rho}\frac{\Gamma(1/n)}{\Gamma(1/n+j\rho)}.
\]
Indeed this is the $22$ entry of \eqref{eq:appendix-whittaker-connection}
with \eqref{eq:whittaker-parameters}; the initial $1$ comes from the
last, diagonal pair. This block and its inverse are uniformly bounded
on a complex neighborhood of $[0,1/n]$. The $T_j-I_{2n}$ corrections
change it by an exponentially small amount. In taking the determinant,
first factor the diagonal channel gauges on the left and right:
the exponential channel factors cancel in the determinant, while
$\tr D_7=\tr\Lambda_\rho=0$. The error from $R(0)-I_{2n}$ is then
relative, of order $|t|^{-3/4}$, since the leading block after
factoring is invertible. The same argument applies on the positive
tail. Cauchy's estimate for the relative errors gives the asserted
$\rho$-derivative bounds. Now \eqref{eq:negative-rescaled-unknown},
\eqref{eq:negative-transformations} and $\varphi_6'(0)=2^{1/4}$ give
\begin{equation}
 \begin{aligned}
 \mathcal M(t;\rho)={}&c_-(\rho)
 e^{(n\sqrt2/3)|t|^{3/2}}
 |t|^{-n\theta/4+\tr(3D_6/2-3\Lambda_\rho/4-D_7)}
 (1+O(|t|^{-3/4})),\\
 c_-(\rho)={}&(-1)^n2^{-n(\theta/4+1/2)-\rho n(n-1)/2}
 \det\!\left(2^{(14D_6-\Lambda_\rho)/4}e^{-i\pi D_6}\right)
 \det A_0^{-1}
 \frac{\Gamma(1/n)^{n-1}}
 {\displaystyle\prod_{j=1}^{n-1}\Gamma(1/n+j\rho)}.
 \end{aligned}
\end{equation}
By \eqref{eq:Lambda10-general} and \eqref{eq:Lambda9-general},
\begin{equation}
 \tr\Lambda_\rho=\tr D_7=0,\qquad
 \tr D_6=\frac{n\theta}{2}+\frac{n(n-1)\rho}{2},\qquad
 \det A_0^{-1}=(-1)^n e^{2\pi i\tr D_6}.
\end{equation}
This gives the stated power of $|t|$ and the second formula in
\eqref{eq:general-model-origin-amplitudes}.

\end{proof}

\subsection{The tau divisor and solvability of the RH problem}
\begin{proposition}[Solvability of the RH problem]\label{prop:tau-divisor}
Fix $n\ge3$ and $0\le\rho\le1/n$. For $t_*\in\mathbb C$, if $H$
extends holomorphically to $t_*$ from the solvable locus, then the RH
problem is solvable at $t_*$.
\end{proposition}
\begin{proof}
We first transform RH Problem~\ref{rh:family} to a problem on a circle
as in the circle regularization of \cite[Section~2.3]{IKO}.
To remove the remaining jumps on the rays, fix a closed disk
in the $t$-plane containing $t_*$ and a point on a solvable tail
in its interior. For
sufficiently large $R_0>0$, let $\Phi^{\rm ext}$ be
the solution, in the standard $L^2$ class, of the RH problem analytic
off the portions of the rays $\Gamma_j$ with $|z|>R_0$, with
\begin{equation}\label{eq:circle-exterior-rh}
 \begin{aligned}
 \Phi^{\rm ext}_+(z)&=\Phi^{\rm ext}_-(z)
 z^{I_2\otimes\Lambda_\rho}e^\Theta S_j e^{-\Theta}
 z^{-I_2\otimes\Lambda_\rho},
 &&z\in\Gamma_j,\quad |z|>R_0,\\
 \Phi^{\rm ext}(z)&=I_{2n}+O(z^{-1}),&&z\to\infty.
 \end{aligned}
\end{equation}
These jumps are exponentially close to $I_{2n}$ as $|z|\to\infty$,
uniformly for $t$ in the compact set. Thus the small-norm RH theory
gives a solution holomorphic in $t$ in a neighborhood of this disk.
Its determinant is one: at each artificial endpoint the jump is
$I_{2n}+N(z)$ with $N$ analytic in a single off-diagonal block.
A local factor $I_{2n}+N(z)\log(z-z_0)/(2\pi i)$, with the logarithm
chosen to jump by $2\pi i$, removes the jump and has determinant one.
The remaining isolated singularity is removable by the Cauchy
representation with $L^2$ density, and Liouville's theorem applies
to the determinant. Put
\[
 \Sigma=\diag(I_n,-I_n),\qquad
 F=\Phi^{\rm ext}z^{I_2\otimes\Lambda_\rho}e^\Theta,\qquad
 B_j=z^{-\theta\Sigma}E_j.
\]
Here $E_j$ is the value of the connection matrix $E(z;\rho)$ in the
corresponding sector.
For a fixed $R>R_0$, orient $|z|=R$ counterclockwise. Set
\begin{equation}\label{eq:trace-circle-reduction}
 \Gamma(z)=\begin{cases}
 \Psi(z)F(z)^{-1},&|z|>R,\\
 \Psi(z)B_j(z)^{-1},&|z|<R,
 \end{cases}
 \qquad M_R=FB_j^{-1}.
\end{equation}
The jump conditions and the cyclic condition give the equivalent circle
RH problem in the form of \cite[Section~1]{BertolaFredholm}:
\begin{equation}\label{eq:bertola-circle-rh}
 \Gamma_+=\Gamma_-M_R,\quad |z|=R,\qquad
 \Gamma(z)=I_{2n}+O(z^{-1}),\quad z\to\infty.
\end{equation}
The jump $M_R$ is analytic and invertible in an annulus about the
circle, and $\det M_R=(\det E_j)^{-1}$ is a nonzero constant in $z$.
The solvability on the large-$|t|$ tails implies that this circle RH
problem is generically solvable.

Write
\[
 \Gamma_-(z)=I_{2n}+\frac{\Gamma_1}{z}+O(z^{-2}),\qquad
 \Phi^{\rm ext}(z)=I_{2n}+\frac{\Phi^{\rm ext}_1}{z}+O(z^{-2}).
\]
By \eqref{eq:infinity}, $m_1=\Gamma_1+\Phi^{\rm ext}_1$. The
Malgrange form of \eqref{eq:bertola-circle-rh} is
\begin{equation}\label{eq:trace-malgrange-form}
 \omega_M(t)=\oint_{|z|=R}
 \tr\!\left(\Gamma_-^{-1}(\Gamma_-)_z(M_R)_tM_R^{-1}\right)
 \frac{dz}{2\pi i}.
\end{equation}
Since the jumps of $F$ are independent of $t$,
$(M_R)_tM_R^{-1}=F_tF^{-1}$ is analytic outside the circle. Its
expansion and the time equation in \eqref{eq:Lax} give
\begin{equation}\label{eq:trace-malgrange-jmu}
 \omega_M(t)=-\frac{i}{2}\tr(\Sigma\Gamma_1)
 =\partial_t\log\tau_{\rm JMU}
 +\frac{i}{2}\tr(\Sigma\Phi^{\rm ext}_1).
\end{equation}
Here we used \eqref{eq:JMU-definition} and \eqref{eq:m1-reflection}.
The last term is holomorphic in $t$. By the Malgrange divisor
theorem \cite[Section~1]{BertolaFredholm}, the one-form
$\omega_M(t)\,dt$ has a simple pole with positive integer residue
at a nonsolvable point. Hence $2H\,dt$ has the same principal part.
Equivalently, a local JMU tau function extends across such a point
with a zero of that order. This is incompatible with a holomorphic
extension of $H$ at $t_*$.
\end{proof}

\subsection{Proof of Theorem~\ref{thm:tail}: \texorpdfstring{\eqref{eq:tail-conditional}}{left-tail asymptotics}}\label{sec:action}
We evaluate the regularized Hamiltonian integral by varying $\rho$ from
$0$ to $1/n$. Its value at $\rho=0$ follows from the scalar
Hastings--McLeod solution. At $\rho=1/n$, the integral representation in
Theorem~\ref{thm:structure}, proved in Section~\ref{sec:dressing},
relates the result to the left tail of $F_{2n}$.
\begin{lemma}[Admissible paths]\label{lem:trace-meromorphic}
For $n\ge3$ and $\rho$ in a sufficiently small complex neighborhood
of $[0,1/n]$, the RH coefficients and the origin block $r_1$ are
meromorphic in $t$, with a discrete exceptional set for each fixed
$\rho$. For each $\rho_0$ there is a path joining the two common
solvable tails which avoids the exceptional set for all $\rho$ near
$\rho_0$. On the solvable locus $\det r_1\ne0$ and
$Q=\partial_t\log\det r_1$; hence, for any two regular points $t_0,t_1$,
the real part of $\int_{t_0}^{t_1}Q(t;\rho)\,dt$ is independent of
the admissible path joining them.
Moreover, for $0\le\rho\le1/n$ and every closed contour $\gamma$
avoiding the exceptional set,
\begin{equation}\label{eq:real-action-periods}
 \operatorname{Re}\oint_\gamma
 \left(H+\frac12Q-\frac n8t^2\right)dt=0.
\end{equation}
\end{lemma}
\begin{proof}
By reducing the RH problem to a jump on a fixed circle enclosing the
origin, the analytic theory of RH problems \cite{Zhou} and the
large-$|t|$ solvability in \eqref{eq:error-matrix-uniform-estimate}
give meromorphic RH coefficients with a discrete exceptional set.
The origin block $r_1$ is meromorphic as well.

The circle RH problem depends continuously on $(t,\rho)$. Fix a path
avoiding the exceptional set at $\rho_0$. Every point on it has an open
solvability neighborhood, so compactness of the path gives a common
admissible path for all $\rho$ sufficiently close to $\rho_0$.

The behavior at the origin in RH Problem~\ref{rh:family} and the
spectral equation in \eqref{eq:Lax} give
\begin{equation}\label{eq:trace-origin-residue}
 \operatorname*{Res}_{z=0}(\Psi_z\Psi^{-1})
 =-\theta G(0)\diag(I_n,-I_n)G(0)^{-1}=-\theta J.
\end{equation}
Thus $G(0)$ has the block form \eqref{eq:origin-minor-definition}.
Using this form and the time equation in \eqref{eq:Lax}, we obtain
\begin{equation}\label{eq:trace-origin-time}
 (r_1)_t=qr_1,\qquad
 Q=\tr q=\partial_t\log\det r_1.
\end{equation}
Here $\det r_1\ne0$ on the solvable locus, since $G(0)$ is invertible.
The argument principle gives, for every closed admissible contour
$\gamma$,
\begin{equation}\label{eq:trace-closed-period}
 \oint_\gamma Q\,dt=2\pi i m_Q,\qquad m_Q\in\mathbb Z.
\end{equation}
This proves the path independence of the real part of the trace
integral. For $0\le\rho\le1/n$, \eqref{eq:JMU-definition} and the
holomorphicity of $\tau_{\rm JMU}$ similarly give
\begin{equation}\label{eq:hamiltonian-closed-period}
 \oint_\gamma 2H\,dt=2\pi i m_H,\qquad m_H\in\mathbb Z.
\end{equation}
Equations \eqref{eq:trace-closed-period} and
\eqref{eq:hamiltonian-closed-period} imply \eqref{eq:real-action-periods}.
\end{proof}

Fix $n\ge3$, $\theta=1/n-1/2$ and $0\le\rho\le1/n$. We use the
asymptotics in Section~\ref{sec:physical-asymptotics} to regularize the
Hamiltonian integral. For sufficiently large $R,S>0$, the integrals
from $-S$ to $R$ are taken along an admissible path. By Lemma~\ref{lem:trace-meromorphic}, their real parts are independent
of the path, and the path can be chosen locally independently of $\rho$.

Set
\begin{equation}\label{eq:general-counterterm}
\begin{split}
 P_n(\rho;R,S)={}&-\frac n{24}R^3+\frac{n(n-1)\rho}{3}R^{3/2}
                    +A_n(\rho)\log R\\
 &+\frac{2n}{3\sqrt2}\left(\theta+(n-1)\rho-\frac12\right)S^{3/2}
 +B_n(\rho)\log S,
\end{split}
\end{equation}
where
\begin{equation}
\begin{aligned}
 A_n(\rho)&=\frac n2(\theta^2-\theta)
 -\frac{n(n-1)(2n-3)}8\rho^2,\\
 B_n(\rho)&=\frac n{16}+\frac{n\theta^2}{4}-\frac{n\theta}{4}
 +\frac{3n(n-1)\rho\theta}{4}-\frac{3n(n-1)\rho}{8}
 +\frac{n(n-1)^2\rho^2}{2}.
\end{aligned}
\end{equation}
At $\rho=1/n$, the coefficients of $S^{3/2}$ and $\log S$ vanish. Define
\begin{equation}\label{eq:general-Cdef}
 C_n(\rho)=\lim_{R,S\to\infty}\left\{
 \Re\int_{-S}^{R}\left(H(t;\rho)+\frac12 Q(t;\rho)
 -\frac n8t^2\right)dt-P_n(\rho;R,S)\right\}.
\end{equation}
We also define the regularized trace by
\begin{equation}
 \begin{aligned}
 Q_{R,S}(\rho)={}&\Re\int_{-S}^{R}Q(t;\rho)\,dt
 +\frac{2n}{3\sqrt2}S^{3/2}
 +\left(\frac{n\theta}{2}+\frac{3n(n-1)\rho}{4}\right)\log S
 +n\theta\log R,\\
 Q_0(\rho)={}&\lim_{R,S\to\infty}Q_{R,S}(\rho).
 \end{aligned}
\end{equation}
By Lemma~\ref{lem:trace-meromorphic}, the trace integral is the
logarithm of the ratio of the origin minors. The asymptotics in
Proposition~\ref{prop:minor-relative} give
\begin{equation}
 Q_0(\rho)=\log\left|\frac{c_+(\rho)}{c_-(\rho)}\right|.
\end{equation}
Hence
\begin{equation}\label{eq:general-Q0}
 Q_0(\rho)=\sum_{j=0}^{n-1}\log\Gamma\!\left(\frac1n+j\rho\right)
 -\frac n2\log(2\pi)
 +\left(\frac{n\theta}{2}-\frac{5n(n-1)}4\rho\right)\log2.
\end{equation}
Differentiating \eqref{eq:general-Q0} gives
\begin{equation}\label{eq:Q0prime-model}
 Q_0'(\rho)=\sum_{j=1}^{n-1}j\psi\!\left(\frac1n+j\rho\right)
             -\frac{5n(n-1)}4\log2,
 \qquad \psi=\Gamma'/\Gamma.
\end{equation}
\begin{proposition}\label{prop:connection-differential}
The limits defining $C_n$ and $Q_0$ exist uniformly for
$\rho\in[0,1/n]$, together with their first $\rho$-derivatives. If
$C_{R,S}$ denotes the expression in braces in
\eqref{eq:general-Cdef}, then
\begin{equation}\label{eq:regularized-action-C1}
 \sup_{0\le\rho\le1/n}
 \left|\partial_\rho^k\bigl(C_{R,S}(\rho)-C_n(\rho)\bigr)\right|
 \le C\bigl(R^{-3/2}+S^{-3/4}\bigr),\qquad k=0,1.
\end{equation}
Moreover,
\begin{equation}\label{eq:general-Cprime}
 C_n'(\rho)=\Re\bigl(b_+(\rho)-b_-(\rho)\bigr)
 +\frac{n(n-1)}6\bigl((2n-1)\rho+3\theta\bigr)
 +\left(1-\frac1n\right)Q_0'(\rho).
\end{equation}
\end{proposition}
\begin{proof}
The uniform estimates for $Q,H$ at the end of
Section~\ref{sec:particle-asymptotics} show that, after subtracting
the tail terms corresponding to \eqref{eq:general-counterterm}, the
remainders in the integrand and its first $\rho$-derivative are $O(t^{-5/2})$ and $O(|t|^{-7/4})$ on
the positive and negative tails, respectively. Their integrals give
\eqref{eq:regularized-action-C1}. By Lemma~\ref{lem:trace-meromorphic},
the finite part of the integration path can be chosen locally
independently of $\rho$, so $C_n$ is $C^1$ on $[0,1/n]$.

For the trace, $Q=\partial_t\log\mathcal M$ gives
\begin{equation}
 \Re\int_{-S}^{R}Q(t;\rho)\,dt
 =\log|\mathcal M(R;\rho)|-\log|\mathcal M(-S;\rho)|.
\end{equation}
The minor asymptotics in Proposition~\ref{prop:minor-relative} therefore
give the uniform $C^1$ convergence of $Q_{R,S}$ to $Q_0$.

Integrate \eqref{eq:early-action-variation} on an admissible path from
$-S$ to $R$ and add one half of the $\rho$-derivative of the integral
of $Q$. The coefficient of the latter is
$1/2-\theta=1-1/n$.
Since $H_t=-\tr(q^2)/2$ and $q_t=p$, we have
\begin{equation}
 \frac{2tH-\tr(pq)}3=\frac{2tH+H_{tt}}3.
\end{equation}
Let $h_+(\rho)$ and $h_-(\rho)$ denote the coefficients of $t^{-1}$
and $|t|^{-1}$ in \eqref{eq:main-family-H-plus} and
\eqref{eq:main-family-H-minus}, respectively. The uniform trace and
Hamiltonian estimates and Cauchy's estimate in
the time sectors give
\begin{equation}
 \begin{aligned}
 \frac{2RH(R)+H_{tt}(R)}3
 &=\frac{n(n-1)\rho}{3}R^{3/2}
                 +\frac23h_+(\rho)+o(1),\\
 \frac{-2SH(-S)+H_{tt}(-S)}3
 &=-\frac n{12}S^3-\frac{2n}{3\sqrt2}\bigl(\theta+(n-1)\rho\bigr)S^{3/2}
 -\frac23h_-(\rho)+\frac n{12}+o(1),
 \end{aligned}
\end{equation}
where the error terms and their $\rho$-derivatives are $o(1)$ uniformly
for $0\le\rho\le1/n$. Substitution into the differential identity
cancels the powers and logarithms in \eqref{eq:general-counterterm}.
The finite contribution from the boundary term
$(2tH-\tr(pq))/3$ is
\begin{equation}
 \frac23\bigl(h_+'(\rho)+h_-'(\rho)\bigr)
 =\frac{n(n-1)}6\bigl((2n-1)\rho+3\theta\bigr).
\end{equation}
The boundary estimates in Proposition~\ref{prop:boundary-difference}, the
displayed boundary expansions, and the uniform $C^1$ convergence above
allow $R,S\to\infty$ in the differential identity. The resulting
expression is \eqref{eq:general-Cprime}.
\end{proof}

\begin{proposition}[The case $\rho=0$]\label{prop:zero-reference}
Let $n\ge3$, and let $u_{\mathrm{HM}}$ be the scalar generalized
Hastings--McLeod solution with parameter $\theta=1/n-1/2$, satisfying
\begin{equation}
 u_{\mathrm{HM}}''=2u_{\mathrm{HM}}^3+tu_{\mathrm{HM}}-\theta,
\end{equation}
where the solution is selected by the $2\times2$ RH problem in
\cite[Section~2.1]{CKV}. At $\rho=0$, the RH problem is solvable for every real $t$, and
\begin{equation}
 \tr q=-nu_{\mathrm{HM}},\qquad
 H=n\left(\frac{(u_{\mathrm{HM}}')^2}{2}-\frac{u_{\mathrm{HM}}^4}{2}
 -\frac{tu_{\mathrm{HM}}^2}{2}+\theta u_{\mathrm{HM}}\right).
\end{equation}
The value of the regularized integral is
\begin{equation}\label{eq:general-Czero-model}
 C_n(0)=n\zeta'(-1)-n\log G(1/n)-\frac{n-1}{2}\log(2\pi)
 +\left(\frac12-\frac n6-\frac1{4n}\right)\log2,
\end{equation}
where $G$ is the Barnes $G$-function.
\end{proposition}
\begin{proof}
At $\rho=0$, $A=kI_n$, $C=-k^{-1}I_n$, $D=I_n$ and
$B=\sum_{j=1}^{n-1}E_{j,j+1}$. Thus the Stokes matrices
\eqref{eq:special-Stokes} become
\begin{equation}
 \begin{aligned}
 S_1&=U(kI_n),& S_2&=N(B),& S_3&=U(-k^{-1}I_n),\\
 S_4&=N(kI_n),& S_5&=U(B),& S_6&=N(-k^{-1}I_n).
 \end{aligned}
\end{equation}
After pairing the coordinates $(j,n+j)$, the jumps are upper triangular
in $2\times2$ channel blocks, with identical diagonal blocks. The nonzero
off-diagonal channel blocks occur in $S_2$ and $S_5$. Let $U_2(a)$ and
$L_2(a)$ be the upper and lower unitriangular $2\times2$ matrices with
off-diagonal entry $a$.
Let $Y_\theta(\lambda;t)$ denote the solution of the $2\times2$ RH
problem in \cite[Section~2.1]{CKV}. The change of variables and conjugation
\begin{equation}
 \psi_\theta(z;t)=\sigma_3Y_\theta(-z/2;t)\sigma_3
\end{equation}
give the jumps and normalization of each diagonal block, with
$q=-u_{\mathrm{HM}}$. This $2\times2$ RH problem is solvable for
all real $t$ in the range $-1/2<\theta<0$ by
\cite[Corollary~2.6]{CKV}. Setting $Y_0=\psi_\theta$, its jumps are
\begin{equation}
 (Y_0)_+=(Y_0)_-
 \begin{cases}
 U_2(k),&z\in\Gamma_1,\\
 I_2,&z\in\Gamma_2\cup\Gamma_5,\\
 U_2(-k^{-1}),&z\in\Gamma_3,\\
 L_2(k),&z\in\Gamma_4,\\
 L_2(-k^{-1}),&z\in\Gamma_6.
 \end{cases}
\end{equation}
We construct the solution at $\rho=0$ in the form
\begin{equation}\label{eq:rho-zero-rh-solution}
 \Psi(z;t,0)=\sum_{j=0}^{n-1}Y_j(z;t)\otimes B^j.
\end{equation}
On $\Gamma_2$ and $\Gamma_5$, the remaining $2\times2$ blocks satisfy
\begin{equation}\label{eq:rho-zero-block-jumps}
 \begin{aligned}
 (Y_j)_+-(Y_j)_-&=(Y_{j-1})_-E_{21},&&z\in\Gamma_2,\\
 (Y_j)_+-(Y_j)_-&=(Y_{j-1})_-E_{12},&&z\in\Gamma_5,
 \qquad 1\le j<n,
 \end{aligned}
\end{equation}
where $E_{12},E_{21}$ are $2\times2$ matrix units. On the other four
rays, each $Y_j$ has the same right jump as $Y_0$; after removing the
scalar exponential, $Y_j=O(z^{-1})$ at infinity for $j\ge1$. To justify this construction also at the origin, use
the circle reduction \eqref{eq:trace-circle-reduction}. At $\rho=0$
the Stokes matrices, the spectral projectors in the proof of
Proposition~\ref{prop:cyclic} and the connection matrices belong to
$\mathcal A=M_2(\mathbb C)\otimes\mathbb C[B]$. Inverses stay in
this algebra by Cayley--Hamilton, and the Neumann series for
$\Phi^{\rm ext}$ does as well. Thus $M_R$ belongs to $\mathcal A$.
Modulo the ideal $\mathcal I=M_2(\mathbb C)\otimes B\mathbb C[B]$,
the circle problem is the scalar problem already solved by $Y_0$
after the same reduction. Divide on the right by that circle solution
tensored with $I_n$. The resulting jump is $I_{2n}+\Delta$ with
$\Delta\in\mathcal I$. The Cauchy operator
$f\mapsto C_-(f\Delta)$ raises the power of $B$ by at least one and
its $n$th power vanishes. The finite Neumann series therefore solves
this circle problem for every real $t$. Reversing the reduction gives
\eqref{eq:rho-zero-rh-solution} with the prescribed behavior at zero.
The reconstructed $q,p$ are polynomials in $B$ with
diagonal entries $-u_{\mathrm{HM}},-u_{\mathrm{HM}}'$, respectively, so the trace
identities follow.

Write $h_\theta$ for the scalar Hamiltonian in the assertion. Put
$\alpha=(\theta-1/2)/2$, $t=-2^{1/3}s$, and let
$H_{\rm HM}(s)=H(s;2\alpha,0)$ be the Hamiltonian in \cite{DXZ}.
The change of variables in \cite[(1.25)--(1.26)]{DXZ} gives
\begin{equation}
 H_{\rm HM}(s)\,ds=
 \left(h_\theta(t)-\frac12u_{\mathrm{HM}}(t)-\frac{t^2}{8}\right)dt.
\end{equation}
Let $I_2$ and $I_3$ be the regularized integrals in
\cite[(1.33) and (4.2)]{DXZ}. We give the constant calculation since
the isolated $+\alpha$ in \cite[(1.34)]{DXZ} affects the answer.
Write $\Delta I_j=I_j(s;\alpha,0)-I_j(s;0,0)$. Applying the Barnes
identity \cite[(4.18)]{DXZ} with $x=2\alpha$ directly to
\cite[(4.15)]{DXZ} gives, as $s\to-\infty$,
\[
 \begin{aligned}
 \Delta I_3={}&-(2\alpha^2+\alpha)\log|s|-2\alpha^2\\
 &+2\alpha\log\Gamma(1+2\alpha)-\log G(1+2\alpha)+o(1).
 \end{aligned}
\]
Indeed the polynomial and elementary logarithmic terms combine as
\[
 -\alpha(\log(2\pi)-1)+\alpha\log(2\pi)-\alpha(2\alpha+1)
 =-2\alpha^2,
\]
instead of $-2\alpha(\alpha+1)$ as printed in \cite[(4.19)]{DXZ}.
In the notation of that paper, the change from $0$ to $\alpha$ in
$uw+2sH+2\alpha^2+\alpha$ is $6\alpha^2+o(1)$ by
\cite[(3.60)--(3.62)]{DXZ}. Thus \cite[(4.7) and (4.12)]{DXZ} yield
\[
 \Delta I_2=-2\alpha^2\log|s|+\log G(1+2\alpha)
              -\alpha\log(2\pi)+o(1).
\]
Using \cite[(1.34)]{DXZ} only at $\alpha=0$ now gives
\begin{equation}
 I_2(s;\alpha,0)
 =-\frac{s^3}{12}-\left(2\alpha^2-\frac18\right)\log|s|
 -\zeta'(-1)-\frac{\log2}{24}
 +\log G(1+2\alpha)-\alpha\log(2\pi)+o(1),
\end{equation}
as $s\to-\infty$.
The change of variables and the subtraction terms then give
\begin{equation}
 \begin{aligned}
 \operatorname{FP}\!\int_{-\infty}^{\infty}
 \left(h_\theta-\frac{u_{\mathrm{HM}}}{2}-\frac{t^2}{8}\right)dt
 ={}&\zeta'(-1)-\log G(\theta+1/2)\\
 &+\left(\frac\theta2-\frac14\right)\log(2\pi)
 +\left(\frac1{48}-\frac{\theta^2}{4}+\frac\theta4\right)\log2,
 \end{aligned}
\end{equation}
where the finite part is defined by \eqref{eq:general-Cdef} with
$\rho=0$, after dividing the subtraction \eqref{eq:general-counterterm}
by $n$. For $\theta=1/n-1/2$, the parameter in \cite{DXZ} is
$\alpha=1/(2n)-1/2>-1/2$, so the scalar formulas apply for every
fixed $n\ge3$. Multiplication by $n$ gives
\eqref{eq:general-Czero-model}.
\end{proof}

\begin{proposition}[Evaluation of $C_n(1/n)$]\label{prop:conditional-constant}
For $n\ge3$, we have
\begin{equation}\label{eq:general-Cphysical}
 C_n(1/n)=n\zeta'(-1)-\sum_{j=1}^{n-1}\log G(j/n)
 -\frac{n-1}{4}\log(2\pi)
 +\left(\frac94-\frac{13}{12}(n+n^{-1})\right)\log2.
\end{equation}
\end{proposition}
\begin{proof}
Substituting \eqref{eq:Q0prime-model} and
\eqref{eq:bdifference-model} in \eqref{eq:general-Cprime} yields
\begin{equation}
\begin{aligned}
 C_n'(\rho)={}&\sum_{j=1}^{n-1}j\left(1-\frac1n-j\rho\right)
 \psi\!\left(\frac1n+j\rho\right)
 +\frac{n(n-1)}6\bigl(3\theta+(2n-1)\rho\bigr)\\
 &+\left(\frac{n(n-1)(4n-5)}6\rho-\frac{5(n-1)^2}{4}\right)\log2.
\end{aligned}
\end{equation}
For the $j$th term, put $x=1/n+j\rho$. The Barnes function gives
\begin{equation}
 \int_{1/n}^{(j+1)/n}(1-x)\psi(x)\,dx
 =\left[\frac{x-1}{2}\log(2\pi)-\frac{x(x-1)}2-\log G(x)
 \right]_{1/n}^{(j+1)/n}.
\end{equation}
Integrating from $\rho=0$ to $\rho=1/n$ and substituting
\eqref{eq:general-Czero-model}, with $G(1)=1$, gives
\eqref{eq:general-Cphysical}.

To express the constant in terms of gamma functions, we use
\begin{equation}\label{eq:Barnes-sum}
 \sum_{j=1}^{n-1}\log G(j/n)=
 \left(n-\frac1n\right)\zeta'(-1)
 +\sum_{j=1}^{n-1}\frac jn\log\Gamma(j/n)
 -\frac{n-1}{2}\log(2\pi)+\frac{6n+1}{12n}\log n.
\end{equation}
Indeed, the Barnes--Hurwitz relation and the multiplication formula give
\begin{equation}
 \log G(x)=\zeta'(-1)-\zeta'(-1,x)+(x-1)\log\Gamma(x),
 \qquad
 \sum_{j=1}^{n-1}\zeta'(-1,j/n)
 =\left(\frac1n-1\right)\zeta'(-1)-\frac{\log n}{12n}.
\end{equation}
Substituting these identities and using
\begin{equation}
 \sum_{j=1}^{n-1}\log\Gamma(j/n)
 =\frac{n-1}{2}\log(2\pi)-\frac12\log n
\end{equation}
gives
\eqref{eq:Barnes-sum}.
\end{proof}

\subsubsection{Proof of \eqref{eq:tail-conditional}}
\begin{proof}
At $\rho=1/n$, the particle and Hamiltonian asymptotics in
Theorem~\ref{thm:physical-asymptotics}, together with
$\tr q=\sum_{j=1}^n x_j$ and $\sum_j u_j=\sum_j u_j^3=0$, give
\begin{equation}\label{eq:K-tail}
 H(t)+\frac12\tr q(t)-\frac n8t^2
 =-\frac n8t^2+\frac{n-1}{2}\sqrt t
       +\frac{n+n^{-1}-3}{8t}+O(t^{-5/2}),
 \qquad t\to+\infty.
\end{equation}
By the integral representation \eqref{eq:conditional-physical}, the
integrand in \eqref{eq:K-tail} is real and integrable at $-\infty$, and
its integral from $-\infty$ to $t$ is $\log F_{2n}(-2^{-1/3}t)$.
At $\rho=1/n$, the negative-tail subtraction in
\eqref{eq:general-counterterm} vanishes. Thus the definition
\eqref{eq:general-Cdef} identifies $C_n(1/n)$ with the integration
constant. Integrating \eqref{eq:K-tail} gives
\begin{equation}
 \begin{aligned}
 \log F_{2n}(-2^{-1/3}t)={}&-\frac n{24}t^3
 +\frac{n-1}{3}t^{3/2}
 +\frac{n+n^{-1}-3}{8}\log t\\
 &+C_n(1/n)+O(t^{-3/2}),\qquad t\to+\infty.
 \end{aligned}
\end{equation}
For $x<0$, set $t=2^{1/3}|x|$. The change of variables gives the
constant
\begin{equation}
 \chi_{2n}=C_n(1/n)+\frac{n+n^{-1}-3}{24}\log2.
\end{equation}
Substituting \eqref{eq:general-Cphysical} and \eqref{eq:Barnes-sum}
gives \eqref{eq:chi-conjecture} and completes the proof of
\eqref{eq:tail-conditional}.

\end{proof}

\subsection{Proof of Theorem~\ref{thm:tail}: \texorpdfstring{\eqref{eq:main-right-tail}}{right-tail asymptotics}}
\begin{proof}
By the scalar representation in Proposition~\ref{thm:scalar-physical}
and the Tracy--Widom formula \eqref{intro:F2}, we have
\begin{equation}\label{eq:right-tail-F2-B}
 F_{2n}(n^{-2/3}t)=F_2(t)^{1/n}B(t),\qquad
 B(t):=b_0(t)-\sum_{j=1}^{n-2}a_j(t)r_j(t).
\end{equation}
To expand $B$ as $t\to+\infty$, we determine the asymptotics of the
auxiliary coefficients $a_k$ from their differential equations
\eqref{eq:aux-a}--\eqref{eq:aux-b}. Here $u$ is the classical
Hastings--McLeod solution defined in \eqref{intro:HM}. By
Lemma~\ref{lem:right-tail-airy},
$u=\Ai(t)+O(t^c\Ai(t)^3)$ and
$b_j=\delta_{j0}+O(t^c\Ai(t)^2)$, where $c>0$ is a constant that may
change from line to line. Substitution gives
\begin{equation}\label{eq:forced-recurrence}
 \begin{aligned}
 n\frac{d a_k}{dt}={}&(n-k-1)a_{k-1}
 +(k+1)t a_{k+1}-(k+1)(k+2)a_{k+2}\\
 &+(n-1)\delta_{k0}\Ai(t)+O(t^c\Ai(t)^3),
 \qquad 0\le k\le n-2,
 \end{aligned}
\end{equation}
where out-of-range coefficients are zero. Write
\begin{equation}\label{eq:right-tail-scaled-definitions}
 \frac{\Ai'(t)}{\Ai(t)}=t^{1/2}v(t),\qquad
 a_k=\Ai(t)t^{-(k+1)/2}\xi_k(t)
\end{equation}
and expand $v$ and $\xi_k$ in powers of $t^{-3/2}$. Primes on functions
of $t$ denote derivatives with respect to $t$. The Airy equation gives
\begin{equation}\label{eq:RT-V}
 1-v^2=\frac{t^{-3/2}v}{2}+t^{-1/2}v'.
\end{equation}
Hence, using the Airy asymptotics,
\begin{equation}
 v(t)=-1-\frac{1}{4}t^{-3/2}+\frac{5}{32}t^{-3}
 +O(t^{-9/2}),\qquad t\to+\infty.
\end{equation}
Substituting the expressions for $a_k$ into
\eqref{eq:forced-recurrence} gives
\begin{align}
 n\left(v\xi_k-\frac{k+1}{2}t^{-3/2}\xi_k
              +t^{-1/2}\xi_k'\right)
 &=(n-k-1)\xi_{k-1}+(k+1)\xi_{k+1}\notag\\
 &\quad{}-(k+1)(k+2)t^{-3/2}\xi_{k+2}+(n-1)\delta_{k0}
 +O(t^c\Ai(t)^2),
 \label{eq:RT-F}
\end{align}
where $0\le k\le n-2$ and $\xi_k=0$ outside $0\le k\le n-2$. The error is exponentially
small and does not contribute to the coefficients of the expansion in
powers of $t^{-3/2}$. To calculate these coefficients, substitute the
formal series
\begin{equation}\label{eq:right-tail-formal-series}
 v(t)=\sum_{j\ge0}v_jt^{-3j/2},\qquad
 \xi_k(t)=\sum_{j\ge0}c_{k,j}t^{-3j/2},\quad 0\le k\le n-2,
\end{equation}
where $v_0=-1$. Set $c_{k,j}=0$ if $k\notin\{0,\ldots,n-2\}$ or
$j<0$.
For each $j\ge0$, comparing the coefficients of $t^{-3j/2}$ in
\eqref{eq:RT-F} gives the matrix equation
\begin{equation}\label{eq:right-tail-coefficient-recurrence}
 \begin{aligned}
 &\bigl[(nI_{n-1}+\mathsf A)
 (c_{0,j},\ldots,c_{n-2,j})^T\bigr]_k\\
 &\quad=n\sum_{r=1}^{j}v_r c_{k,j-r}
 -\frac{n}{2}(k+3j-2)c_{k,j-1}
 +(k+1)(k+2)c_{k+2,j-1}
 -(n-1)\delta_{k0}\delta_{j0},
 \end{aligned}
\end{equation}
for $0\le k\le n-2$, where the sum is zero for $j=0$ and
\begin{equation}
 \mathsf A_{k,k-1}=n-k-1\ (1\le k\le n-2),\qquad
 \mathsf A_{k,k+1}=k+1\ (0\le k\le n-3),
\end{equation}
and all other entries are zero. In particular, the leading coefficients
satisfy
\begin{equation}
 (nI_{n-1}+\mathsf A)(c_{0,0},\ldots,c_{n-2,0})^T
 =-(n-1)(1,0,\ldots,0)^T.
\end{equation}
The matrix $\mathsf A$ represents $(1-y^2)\partial_y+(n-2)y$ on
polynomials of degree at most $n-2$. Its eigenvalues are $n-2-2j$,
$j=0,\ldots,n-2$. Thus $nI_{n-1}+\mathsf A$ is invertible, and the
equations uniquely determine the formal series.

To compute $B'$ exactly, use the formal column of
Section~\ref{sec:scalar-pii-aux} with $s=t$ and set
$g=e^\vartheta\widehat\chi_2$. By \eqref{eq:sec52-pii-lax} and
\eqref{eq:sec52-ratio},
$g_x/g=u^2-(xu+u')\mathfrak r=-\Omega/x^2+O(x^{-3})$, so
$g=1+\Omega/x+O(x^{-2})$. The formal version of
\eqref{eq:aux-wave-f} therefore gives
\[
 \widehat f/\gamma=(b-a\mathfrak r)g
 =B+x^{-1}\left(\Omega B-\sum_{j=0}^{n-2}a_j r_{j+1}\right)
 +O(x^{-2}).
\]
Taking the constant term in \eqref{eq:scaled-BV} and using
$n\gamma'/\gamma=-\Omega$ gives
\begin{equation}\label{eq:right-tail-B-exact-derivative}
 nB'(t)=\sum_{j=0}^{n-2}a_j(t)r_{j+1}(t).
\end{equation}
By Lemma~\ref{lem:right-tail-airy}, for each fixed $j$ we have
\begin{equation}\label{eq:right-tail-r-Airy}
 r_{j+1}(t)=(-\partial_t)^j\Ai(t)+O\!\left(t^c\Ai(t)^3\right).
\end{equation}
Using also the bounds on $a_j$ in Proposition~\ref{prop:forced-branch},
we obtain
\begin{equation}\label{eq:RT-telescoping}
 n\frac{dB}{dt}=\sum_{j=0}^{n-2}a_j(-\partial_t)^j\Ai(t)
 +O(t^c\Ai(t)^4).
\end{equation}
Write
\begin{equation}\label{eq:right-tail-T-definition}
 (-\partial_t)^\ell\Ai(t)=\Ai(t)t^{\ell/2}T_\ell,\qquad T_0=1.
\end{equation}
Then
\begin{equation}\label{eq:right-tail-T-derivative-recurrence}
 T_{\ell+1}=-vT_\ell-\frac\ell2t^{-3/2}T_\ell
              -t^{-1/2}T_\ell'.
\end{equation}

Using \eqref{eq:right-tail-scaled-definitions} and
\eqref{eq:right-tail-T-definition} in \eqref{eq:RT-telescoping}, we obtain
\begin{equation}\label{eq:right-tail-Bprime-scaled}
 B'(t)=\frac{t^{-1/2}\Ai(t)^2}{n}\sum_{j=0}^{n-2}\xi_jT_j
 +O(t^c\Ai(t)^4).
\end{equation}
On the other hand, \eqref{intro:F2}, \eqref{intro:HM},
\eqref{eq:sec52-gamma} and Lemma~\ref{lem:right-tail-airy} give
\begin{equation}\label{eq:right-tail-F2-inverse-derivative}
 \begin{aligned}
 \frac{d}{dt}F_2(t)^{-1/n}
 &=\frac{\Omega(t)}{n}F_2(t)^{-1/n}\\
 &=\frac{t\Ai(t)^2-\Ai'(t)^2}{n}
 +O(t^c\Ai(t)^4).
 \end{aligned}
\end{equation}
Subtracting \eqref{eq:right-tail-F2-inverse-derivative} from
\eqref{eq:right-tail-Bprime-scaled} and using
\eqref{eq:right-tail-scaled-definitions}, we obtain
\begin{equation}\label{eq:RT-Qdef}
 \frac{d}{dt}\left(B(t)-F_2(t)^{-1/n}\right)
 =t^{-1/2}\Ai(t)^2Q_n(t)+O(t^c\Ai(t)^4),
\end{equation}
where
\begin{equation}\label{eq:RT-Q}
 Q_n(t)=\frac1n\left[
 t^{3/2}(v^2-1)+\sum_{j=0}^{n-2}\xi_jT_j\right].
\end{equation}

To justify the formal expansions of $\xi_k$ in
\eqref{eq:right-tail-formal-series}, define, for each fixed $N$,
\begin{equation}\label{eq:right-tail-truncated-vector}
 (S_N(t))_k=\Ai(t)t^{-(n-1)/2}
 \sum_{j=0}^{N}c_{k,j}t^{-3j/2},\qquad 0\le k\le n-2.
\end{equation}
Lemma~\ref{lem:right-tail-volterra} gives
\begin{equation}\label{eq:airylin-allorders}
 \left\|\left(t^{-(n-2-k)/2}a_k(t)\right)_{k=0}^{n-2}-S_N(t)\right\|
 =O\!\left(\Ai(t)t^{-(n-1)/2-3(N+1)/2}\right).
\end{equation}
The same estimate holds for the first variation
\eqref{eq:scalar-linearized-volterra} of the auxiliary system at zero
Airy amplitude. By
\eqref{eq:right-tail-scaled-definitions}, this gives
\begin{equation}
 \xi_k(t)=\sum_{j=0}^{N}c_{k,j}t^{-3j/2}
 +O(t^{-3(N+1)/2}),\qquad 0\le k\le n-2,
\end{equation}
and hence the corresponding expansion of $a_k$. The remainder can be
differentiated once, with the estimate in
Lemma~\ref{lem:right-tail-volterra}. We take $N=n$ below.

We now calculate the cancellations in $Q_n$ by comparing coefficients
of powers of $t^{-3/2}$. The exponentially small error in
\eqref{eq:RT-F} does not affect these coefficients. The Airy equation
$\Ai''(t)=t\Ai(t)$ and \eqref{eq:right-tail-T-definition} give
\begin{equation}\label{eq:right-tail-T-Airy-recurrence}
 T_0=1,\quad T_1=-v,\quad T_2=1,\qquad
 T_{j+2}=T_j-jt^{-3/2}T_{j-1},\quad j\ge1.
\end{equation}
Writing $\xi(y,t)=\sum_{k=0}^{n-2}\xi_k(t)y^k$,
we now interpret the differential equations for $\xi$ and the
quantities derived from it as identities of formal asymptotic series
in $t^{-3/2}$. Thus \eqref{eq:RT-F} gives
\begin{equation}\label{eq:alln-F-equation}
 n\left[v\xi-\frac{t^{-3/2}}2(\xi+y\xi_y)+t^{-1/2}\xi_t\right]
 =(1-y^2)\xi_y+(n-2)y\xi-t^{-3/2}\xi_{yy}+n-1.
\end{equation}
Put
\begin{equation}\label{eq:alln-H-def}
 \mathcal P=(1-y^2)\xi-t^{-3/2}\xi_y-y-v.
\end{equation}
Using \eqref{eq:RT-V}, \eqref{eq:alln-F-equation} and
\eqref{eq:alln-H-def}, we obtain
\begin{equation}\label{eq:alln-H-equation}
 n\left[(v-y+t^{-3/2}/2)\mathcal P-\frac{t^{-3/2}y}{2}\mathcal P_y
             +t^{-1/2}\mathcal P_t\right]
 =(1-y^2)\mathcal P_y-t^{-3/2}\mathcal P_{yy}.
\end{equation}

To calculate $Q_n$, set $\mu_0=0$ and, for $k\ge1$,
\begin{equation}\label{eq:right-tail-coefficient-sums}
 \mu_k(t)=kt^{-3/2}\sum_{j=0}^{n-2}\xi_j(t)T_{k+j-1}(t)
 -T_{k+1}(t)-v(t)T_k(t).
\end{equation}
In particular, \eqref{eq:RT-Q} gives
\begin{equation}\label{eq:alln-moment-key}
 \mu_1=nt^{-3/2}Q_n.
\end{equation}
Since $\mathcal P$ has degree at most $n$ in $y$, the recurrence
\eqref{eq:right-tail-T-Airy-recurrence} also gives
\begin{equation}
 \mu_k(t)=\sum_{j=0}^{n}[y^j]\mathcal P(y,t)\,T_{k+j}(t),
 \qquad k\ge0,
\end{equation}
where $[y^j]\mathcal P(y,t)$ denotes the coefficient of $y^j$ in
$\mathcal P(y,t)$.
Write $\mathcal P\sim\sum_{\ell\ge0}t^{-3\ell/2}\mathcal P_\ell(y)$.
The leading terms of \eqref{eq:alln-F-equation} and
\eqref{eq:alln-H-equation} give
\begin{equation}
 \mathcal P_0(y)=d_0(y-1)^n,\qquad d_0=(-1)^n2^{1-n}.
\end{equation}
For every $\ell$, $\mathcal P_\ell$ vanishes at $y=1$ to order at least
$\max(n-2\ell,0)$. If $0\le\ell\le\lfloor n/2\rfloor$, its
coefficient of $(y-1)^{n-2\ell}$ is
\begin{equation}\label{eq:alln-local-coefficients}
 d_\ell=\frac{d_0 n!}{4^\ell\ell!(n-2\ell)!}.
\end{equation}
Indeed, move the terms of order $\ell$ in
\eqref{eq:alln-H-equation} to the left. On $(y-1)^k$ their operator
has leading coefficient $2(k-n)$ at degree $k$. By induction the
right-hand side has no terms below degree $n-2\ell$: the only term
that can lower the preceding order of vanishing by two is
$-\mathcal P_{\ell-1}''$. Comparing at $k=n-2\ell$ for $\ell\ge1$
gives $4\ell d_\ell=(n-2\ell+2)(n-2\ell+1)d_{\ell-1}$.

Taking coefficients of $y^j$ in \eqref{eq:alln-H-equation},
multiplying by $T_{k+j}$ and summing over $j$, we use the recurrences
\eqref{eq:right-tail-T-derivative-recurrence} and
\eqref{eq:right-tail-T-Airy-recurrence} to obtain, for $k\ge1$,
\begin{equation}\label{eq:alln-moment-hierarchy}
 k\mu_{k+1}=k\mu_{k-1}-t^{-3/2}k(k-1)\mu_{k-2}
 -n\left[\left(2v+\frac{k+1}{2}t^{-3/2}\right)\mu_k
                    +t^{-1/2}\mu_k'\right].
\end{equation}
The term involving $\mu_{k-2}$ is omitted when $k=1$. Write
\begin{equation}\label{eq:right-tail-mu-coefficients}
 \mu_k(t)\sim\sum_{\nu\ge0}\mu_{k,\nu}t^{-3\nu/2}.
\end{equation}
We first show that $\mu_{k,\nu}=0$ for $\nu<n$. By
\eqref{eq:right-tail-T-derivative-recurrence}, the coefficient of
$t^{-3\nu/2}$ in $T_j$ is a polynomial in $j$ of degree at most $2\nu$,
with leading coefficient $(-1)^\nu/(4^\nu\nu!)$. For example,
\begin{equation}
 T_j(t)=1-\frac{j(j-2)}4t^{-3/2}+O(t^{-3}).
\end{equation}
Since $\mathcal P_\ell$ has a zero of order at least $n-2\ell$ at
$y=1$, its coefficients satisfy
\begin{equation}
 \sum_{j=0}^{n}[y^j]\mathcal P_\ell(y)\,j^d=0,
 \qquad 0\le d<n-2\ell.
\end{equation}
Using this identity in the coefficient sum for $\mu_k$ shows that
\begin{equation}\label{eq:right-tail-mu-degree}
 \deg_k\mu_{k,\nu}\le\max(2\nu-n,0),
 \qquad \mu_{k,\nu}=0\quad\text{if }2\nu<n.
\end{equation}

Suppose the coefficients of orders below $\nu$ vanish. Comparing the
coefficients of $t^{-3\nu/2}$ in \eqref{eq:alln-moment-hierarchy} and
using $v(t)=-1+O(t^{-3/2})$ gives
\begin{equation}\label{eq:right-tail-mu-coefficient-recurrence}
 k(\mu_{k+1,\nu}-\mu_{k-1,\nu})=2n\mu_{k,\nu},
 \qquad \mu_{0,\nu}=0.
\end{equation}
If a nonzero polynomial in $k$ satisfies this equation, comparison of
its leading coefficients shows that its degree is $n$. For $\nu<n$,
\eqref{eq:right-tail-mu-degree} gives degree less than $n$. Induction
therefore yields
\begin{equation}\label{eq:right-tail-mu-vanishing}
 \mu_{k,\nu}=0,\qquad 0\le\nu<n.
\end{equation}

At order $\nu=n$, \eqref{eq:right-tail-mu-coefficient-recurrence} still
holds. Using \eqref{eq:alln-local-coefficients} and the leading
coefficients of $T_j$, the binomial theorem gives
\begin{equation}
 [k^n]\mu_{k,n}=\frac{d_0n!}{4^n}
 \sum_{\ell=0}^{\lfloor n/2\rfloor}
 \frac{(-1)^{n-\ell}}{\ell!(n-\ell)!}
 \binom{2n-2\ell}{n-2\ell}=2^{1-2n}.
\end{equation}
For the last equality, the sum multiplied by $(-1)^n n!$ is
$[z^n]\bigl((1+z)^2-1\bigr)^n=2^n$.
Multiplying \eqref{eq:right-tail-mu-coefficient-recurrence} by $z^k$
and summing over $k\ge1$ gives
\begin{equation}
 \sum_{k=0}^\infty\mu_{k,n}z^k
 =\mu_{1,n}\frac{z(1+z)^{n-1}}{(1-z)^{n+1}}.
\end{equation}
The coefficient of $k^n$ is $2^{n-1}\mu_{1,n}/n!$, so
\begin{equation}
 \mu_{1,n}=n!2^{2-3n}.
\end{equation}
Together with \eqref{eq:alln-moment-key} and
\eqref{eq:right-tail-mu-vanishing}, this gives
\begin{equation}
 Q_n(t)=(n-1)!2^{2-3n}t^{-3(n-1)/2}
 +O(t^{-3n/2}).
\end{equation}
Using $\Ai(t)^2=(4\pi)^{-1}t^{-1/2}e^{-4t^{3/2}/3}
(1+O(t^{-3/2}))$ in \eqref{eq:RT-Qdef}, we obtain
\begin{equation}
 \frac{d}{dt}\left(B(t)-F_2(t)^{-1/n}\right)
 =\frac{(n-1)!}{\pi 2^{3n}}t^{-(3n-1)/2}
 e^{-4t^{3/2}/3}\left(1+O(t^{-3/2})\right).
\end{equation}
Since $B(t)\to1$ and $F_2(t)\to1$, integration from $t$ to
$+\infty$ gives
\begin{equation}\label{eq:right-tail-B-expansion}
 \begin{aligned}
 B(t)={}&F_2(t)^{-1/n}
 -\frac{(n-1)!}{2\pi8^n}
 t^{-3n/2}e^{-4t^{3/2}/3}
 \left(1+O(t^{-3/2})\right).
 \end{aligned}
\end{equation}
Substitution into \eqref{eq:right-tail-F2-B}, together with
$F_2(t)^{1/n}=1+O(t^c\Ai(t)^2)$ from \eqref{intro:F2} and
Lemma~\ref{lem:right-tail-airy}, gives the right-tail expansion of
$F_{2n}(n^{-2/3}t)$.
Replacing $t$ by $n^{2/3}t$ then proves \eqref{eq:main-right-tail}.
\end{proof}

\section{Proof of Theorem~\ref{thm:structure}}\label{sec:dressing}
We construct a solution of the Bloemendal--Vir\'ag equation from scalar
Painlev\'e II and an auxiliary system. To compare this construction
with the $2n\times2n$ RH problem we associate a pair of polynomials
to each. The RH asymptotics as $s\to+\infty$ identify
$(P_{\rm RH},V_{\rm RH})$ coefficient by coefficient with a member of
the scalar family $(P_\kappa,V_\kappa)$. The asymptotics as
$s\to-\infty$ then select the Hastings--McLeod solution up to sign. We verify the Bloemendal--Vir\'ag boundary
conditions and use positivity to continue the trace and Hamiltonian.
Proposition~\ref{prop:tau-divisor} then gives RH solvability, and the
spatial limit gives the integral representation.

\subsection{RH asymptotics for the polynomial $P$}\label{sec:physical-P-tails}
In what follows write $(P_{\rm RH},V_{\rm RH})$ for the pair defined
from $q,q_t$ by \eqref{eq:cyclic-P}--\eqref{eq:cyclic-V}.
The zeros $\lambda_j(s)$ of $P_{\rm RH}(x,s)$ are the
eigenvalues of $A(s)=-(2n)^{1/3}q(t)$, so they may be labeled as
$\lambda_j(s)=-(2n)^{1/3}x_j(t)$. At $\rho=1/n$,
Theorem~\ref{thm:physical-asymptotics} gives their behavior on both tails. Let
$u_1,\ldots,u_n$ be the Hermite zeros in
Theorem~\ref{thm:physical-asymptotics}, and put
$\mathbf u=(u_1,\ldots,u_n)^T$. Up to permutation on each tail,
\begin{align}
 \lambda_j(s)&=\sqrt{s}-\frac{i u_j}{\sqrt2}s^{-1/4}+O(s^{-1}),&
 \lambda_j'(s)&=\frac1{2\sqrt{s}}+O(s^{-5/4}),
 &&s\to+\infty,\label{eq:identification-positive-tail}\\
 \lambda_j(s)&=-i2^{-1/4}u_j|s|^{-1/4}+O(|s|^{-1}),&
 \lambda_j'(s)&=O(|s|^{-5/4}),
 &&s\to-\infty.\label{eq:identification-negative-tail}
\end{align}
Consequently, locally uniformly in $y$,
\begin{align}
 |s|^{n/4}P_{\rm RH}(|s|^{-1/4}y,s)&\longrightarrow
 \prod_{j=1}^n(y+i2^{-1/4}u_j),\quad s\to-\infty,\label{eq:P-negative-s}\\
 s^{n/4}P_{\rm RH}(\sqrt s+s^{-1/4}y,s)&\longrightarrow
 \prod_{j=1}^n\left(y+\frac{i u_j}{\sqrt2}\right),\quad s\to+\infty.\label{eq:P-positive-s}
\end{align}
Since the Hermite zeros $u_j$ are distinct, the asymptotics above imply
that the $\lambda_j(s)$ are distinct for all sufficiently large $|s|$.
We use the following continuation result.

\begin{lemma}[Meromorphic continuation at the physical coupling]
\label{lem:physical-meromorphic}
Fix $n\ge3$ and $\rho=1/n$. Suppose RH Problem~\ref{rh:family}
is solvable at one value of $t$ and the rows
$\ell,\ell A,\ldots,\ell A^{n-1}$ of Section~\ref{sec:cyclic-coordinates}
are linearly independent at one regular value. Then the matrices
$q,p$, and the corresponding cyclic polynomials $P,V$, have a
single-valued meromorphic continuation in $t$ with at most a discrete
exceptional set. In particular, two solvable tails with the same Stokes
and connection data belong to the same continuation. \end{lemma}

We now verify the cyclicity condition of Section~\ref{sec:cyclic-coordinates},
where $\ell=e_n^T$ was defined. Choose an eigenvector matrix $U$ of $A$
so that $U^{-1}AU=\diag(\lambda_1,\ldots,\lambda_n)$.
By the scaling \eqref{eq:scales} and $q_t=p$, the commutator in
\eqref{eq:cyclic-scaled-matrix} is $[A,A_s]=-2[q,p]$ independently
of cyclicity. At $\rho=1/n$, \eqref{eq:matrix} therefore gives
$[A,A_s]=-2(I_n/n-e_n\ell)$. In the chosen basis the commutator
has zero diagonal, since $U^{-1}AU$ is diagonal. Hence
\[
 (U^{-1}e_n)_j(\ell U)_j=\frac1n,\qquad 1\le j\le n.
\]
In particular every $(\ell U)_j$ is nonzero. After right multiplication
by $U$, the matrix with rows $\ell,\ell A,\ldots,\ell A^{n-1}$ has
entries $\lambda_j^{k-1}(\ell U)_j$ in row $k$ and column $j$.
This is a Vandermonde matrix with nonzero column factors, so the rows
are linearly independent. Together with RH solvability on both tails,
this verifies the hypotheses of Lemma~\ref{lem:physical-meromorphic}.

\subsection{Scalar Painlev\'e II and an auxiliary system}\label{sec:scalar-pii-aux}
Here the starting data are a scalar Painlev\'e II solution and an
auxiliary linear system; the matrix $q$ of Section~\ref{sec:scalar}
is not an input. Throughout this subsection $u$ may be any solution of
$u''=su+2u^3$ on a domain where it has no poles. The Hastings--McLeod
boundary condition is imposed only in Section~\ref{sec:HM-auxiliary-selection}. Put
\begin{equation}\label{eq:sec52-gamma}
 \Omega=u^4+su^2-(u')^2,\qquad \frac{\gamma'}{\gamma}=-\frac{\Omega}{n},
 \qquad \vartheta=\frac{x^3}{6}-\frac{sx}{2}.
\end{equation}
On a simply connected regular domain, choose a base point $s_0$. Then
\[
 \gamma(s)=C\exp\!\left(-\frac1n\int_{s_0}^{s}\Omega(v)\,dv\right),
 \qquad C\ne0 .
\]
The constant $C$ is arbitrary throughout this subsection.

Let $\chi=(\chi_1,\chi_2)^T$ satisfy the $2\times2$ Lax pair for
\emph{scalar} Painlev\'e II:
\begin{equation}\label{eq:sec52-pii-lax}
 \begin{aligned}
 \chi_x&=A_0\chi,\qquad \chi_s=B_0\chi,\\
 A_0&=\begin{pmatrix}(x^2-s)/2-u^2&xu-u'\\
 xu+u'&-(x^2-s)/2+u^2\end{pmatrix},\qquad
 B_0=\begin{pmatrix}-x/2&-u\\-u&x/2\end{pmatrix}.
 \end{aligned}
\end{equation}
The adjective \emph{scalar} refers to the nonlinear unknown $u(s)$:
compatibility, $(A_0)_s-(B_0)_x+[A_0,B_0]=0$, is the scalar
Painlev\'e II equation. Both $A_0$ and $B_0$ are matrices.

By the \emph{formal right-normalized column} we mean the formal solution
at the right spatial end $x\to+\infty$, with $s$ fixed, of the form
\[
 \widehat\chi(x,s)=e^{-\vartheta(x,s)}
   \left(e_2+\sum_{j\ge1}d_j(s)x^{-j}\right),\qquad e_2=(0,1)^T .
\]
The exponential selects the decaying branch and the leading vector fixes
its multiplicative constant. The coefficients are found by substitution
in \eqref{eq:sec52-pii-lax}, without assuming convergence of the series.
We call an actual column \emph{right-normalized} if it has this
asymptotic expansion along the positive real $x$-axis. Write the formal
ratio as $\mathfrak r=-\widehat\chi_1/\widehat\chi_2
=\sum_{j\ge1}r_j(s)x^{-j}$. The time equation gives
$\mathfrak r_s=u-x\mathfrak r-u\mathfrak r^2$, hence
\begin{equation}\label{eq:sec52-ratio}
 r_1=u,\qquad r_2=-u',\qquad
 r_{j+1}=-r_j'-u\!\sum_{\substack{k+\ell=j\\k,\ell\ge1}}r_kr_\ell
 \quad(j\ge1).
\end{equation}

For $n\ge2$ we seek two polynomials $a(x,s),b(x,s)$ in $x$ with
unknown coefficient functions of $s$. They form the row $(a,b)$
which acts on $\chi$ in Proposition~\ref{prop:scalar-forward}. Write
\begin{equation}\label{eq:sec52-ab}
 \begin{gathered}
 a(x,s)=\sum_{k=0}^{n-2}a_k(s)x^k,\qquad
 b(x,s)=b_0(s)+\sum_{j=1}^{n-3}b_j(s)x^j,\\
 b_j(s)=\sum_{k=j+1}^{n-2}a_k(s)r_{k-j}(s),\qquad 1\le j\le n-3 .
 \end{gathered}
\end{equation}
The last identity sets the coefficient of $x^j$ in $b-a\mathfrak r$
to zero for each $j\ge1$; it leaves the constant coefficient free.
Thus the $n$ independent unknown functions are
$a_0,\ldots,a_{n-2},b_0$. For example, at $n=3$ we have
$a=a_0+a_1x$ and $b=b_0$. For a given $u$, require these $n$ functions
to solve the following linear system in $s$, setting coefficients
outside their indicated ranges to zero:
\begin{align}
 n a_k'={}&(n-k-1)a_{k-1}+(k+1)(s+2u^2)a_{k+1}
 -(k+1)(k+2)a_{k+2}\notag\\
 &+(n-2k-1)ub_k-2(k+1)u'b_{k+1},\quad 0\le k\le n-2,\label{eq:aux-a}\\
 n b_0'={}&-2b_2-(s+2u^2)b_1+(n-1)ua_0+2u'a_1.\label{eq:aux-b}
\end{align}

\begin{proposition}[A solution of the Bloemendal--Vir\'ag equation]\label{prop:scalar-forward}
Let $n\ge2$ and let $u$ solve $u''=su+2u^3$. Take $a,b$ as in
\eqref{eq:sec52-ab} with their independent coefficients satisfying
\eqref{eq:aux-a}--\eqref{eq:aux-b}. Let $\Omega$ be given by
\eqref{eq:sec52-gamma} and let $\gamma$ be any nonvanishing solution of
$\gamma'=-(\Omega/n)\gamma$, with arbitrary multiplicative constant.
For any solution column $\chi$ of \eqref{eq:sec52-pii-lax}, the function
\begin{equation}\label{eq:aux-wave-f}
 f(x,s)=\gamma(s)e^{\vartheta}\bigl(a(x,s)\chi_1(x,s)
                                      +b(x,s)\chi_2(x,s)\bigr)
\end{equation}
satisfies the Bloemendal--Vir\'ag equation \eqref{eq:scaled-BV}.
If $\chi$ is the actual right-normalized column, its spatial limit is
\begin{equation}\label{eq:uphi-limit}
 f_0(s)=\lim_{x\to+\infty}f(x,s)
 =\gamma(s)\left(b_0-\sum_{k=1}^{n-2}a_kr_k\right).
\end{equation}
For $n=1$ the same differential equation follows by taking $(a,b)=(0,1)$.
\end{proposition}
Multiplying $\gamma$ by a constant multiplies $f$ and $f_0$ by the
same constant, as allowed by the homogeneous equation \eqref{eq:scaled-BV}.
For the positive Hastings--McLeod solution, Section~\ref{sec:HM-auxiliary-selection}
imposes $\gamma(+\infty)=1$ and selects the physical auxiliary solution
by the asymptotics of Proposition~\ref{prop:forced-branch}.
\begin{proof}
Put $h=(x^2-s)/2$. The identities
$A_0^2=(h^2+\Omega)I_2$ and $\gamma'/\gamma=-\Omega/n$ give
\begin{equation}
 (n\partial_s+\partial_x^2+(s-x^2)\partial_x)f
 =\gamma e^\vartheta(E_1,E_2)\chi,
\end{equation}
where
\begin{equation}
 \begin{aligned}
 E_1={}&na_s+a_{xx}+(x^2-s-2u^2)a_x
       +2(xu+u')b_x-(n-2)xa-(n-1)ub,\\
 E_2={}&nb_s+b_{xx}+2(xu-u')a_x
       -(x^2-s-2u^2)b_x-(n-1)ua.
 \end{aligned}
\end{equation}
Comparing coefficients and using \eqref{eq:aux-a}--\eqref{eq:aux-b}
gives $E_1=0$ and $[x^0]E_2=0$.

By \eqref{eq:sec52-ab}, $b-a\mathfrak r=O(1)$ as a formal Laurent series.
For $\widehat\chi$, we have $e^\vartheta\widehat\chi_2=1+O(x^{-1})$.
Thus the corresponding formal expression
$\widehat f=\gamma(e^\vartheta\widehat\chi_2)(b-a\mathfrak r)$
is $O(1)$, and $\widehat f_x=O(x^{-2})$. The
differential operator above therefore gives $O(1)$. Since $E_1=0$ and
$E_2$ is a polynomial, $E_2$ is constant.
Its constant coefficient vanishes, so $E_1=E_2=0$ for every column
$\chi$.

For an actual column with the right-normalized expansion, the constant
term of $b-a\mathfrak r$ is $b_0-\sum_{k=1}^{n-2}a_kr_k$.
Taking $x\to+\infty$ therefore gives \eqref{eq:uphi-limit}.
\end{proof}

We now construct from $u,a,b$ a second $2\times2$ Lax pair, in the
form \eqref{eq:polynomial-pair} for the Bloemendal--Vir\'ag equation.
The \emph{polynomial Lax pair} refers to the two coefficient matrices:
their entries are polynomials in $x$ with $s$-dependent coefficients.
We write these matrices as $(L_{\rm sc},B_{\rm sc})$ and distinguish
their two defining polynomials $(P_{\rm sc},V_{\rm sc})$ from
$(P_{\rm RH},V_{\rm RH})$ obtained from $q,q_t$ in Section~\ref{sec:scalar}. Put
$w=(a,b)$ and consider the Wronskian
\begin{equation}
 \begin{aligned}
 W_h&=\det\!\binom{w}{w_x+wA_0}\\
 &=ab_x-ba_x+(xu-u')a^2-(x^2-s-2u^2)ab-(xu+u')b^2.
 \end{aligned}
\end{equation}
\begin{proposition}[The polynomial Lax pair constructed from scalar Painlev\'e II]
\label{prop:dressing-polynomial}
Let $n\ge2$ and take $u,a,b$ as in Proposition~\ref{prop:scalar-forward}. The
polynomial $W_h$ has degree at most $n$, and its coefficient of $x^n$ is
\begin{equation}
 w_n=a_{n-2}\left(\sum_{k=1}^{n-2}a_kr_k-b_0\right).
\end{equation}
On a local chart where $w_n\ne0$ and $a,b$ are coprime as polynomials in
$x$, there is a polynomial matrix $G(x,s)$ with first row $w$ and
$\det G=w_n$. The change of unknown $Y=\gamma e^\vartheta G\chi$ takes
the Lax pair \eqref{eq:sec52-pii-lax} for scalar Painlev\'e II to
$Y_x=L_{\rm sc}Y$, $Y_s=B_{\rm sc}Y$. The matrices $L_{\rm sc},B_{\rm sc}$
have the form displayed in \eqref{eq:polynomial-pair}, with coefficients
$P_{\rm sc},V_{\rm sc},R_{\rm sc},\mathcal J_{\rm sc},T_{\rm sc},c_{\rm sc}$.
In particular,
\[
 (L_{\rm sc})_{12}=P_{\rm sc}=\frac{W_h}{w_n},\qquad
 (L_{\rm sc})_{11}-(L_{\rm sc})_{22}=V_{\rm sc},\qquad
 \deg_x V_{\rm sc}<n.
\]
\end{proposition}
Here $P_{\rm sc},V_{\rm sc}$ are constructed without using $q$.
For $n\ge3$ and $\rho=1/n$, Proposition~\ref{prop:RH-HM-selection}
identifies the pair for the selected Hastings--McLeod auxiliary solution
with $(P_{\rm RH},V_{\rm RH})$ on a sufficiently large positive-$s$ tail.

\begin{proof}
The spatial equation for the formal ratio $\mathfrak r$ gives
\begin{equation}
 \mathfrak r_x=-(xu-u')+(x^2-s-2u^2)\mathfrak r
                      +(xu+u')\mathfrak r^2.
\end{equation}
Substitution into the Wronskian, with $b-a\mathfrak r=O(1)$, yields
\begin{equation}
 \begin{split}
 W_h={}&a(b-a\mathfrak r)_x-(b-a\mathfrak r)a_x\\
 &-2\left(\frac{x^2-s}{2}-u^2+(xu+u')\mathfrak r\right)
        a(b-a\mathfrak r)-(xu+u')(b-a\mathfrak r)^2 .
 \end{split}
\end{equation}
Since $a=O(x^{n-2})$ and $\mathfrak r=O(x^{-1})$, the right side is
$O(x^n)$. Its coefficient of $x^n$ is the displayed $w_n$, since the
constant term of $b-a\mathfrak r$ is $b_0-\sum_{k=1}^{n-2}a_kr_k$.

Choose B\'ezout polynomials $\alpha,\delta$ with
$\alpha a+\delta b=1$. On a local chart where the degrees are fixed and
the resultant is nonzero they can be chosen differentiably in $s$.
An initial choice of gauge matrix is
\begin{equation}
 G=\begin{pmatrix}a&b\\-w_n\delta&w_n\alpha\end{pmatrix},
 \qquad \det G=w_n.
\end{equation}
Both $G$ and $G^{-1}$ are polynomial in $x$, since $w_n=w_n(s)\ne0$.
Writing $z$ for the second row of $G$, differentiation of
$Y=\gamma e^\vartheta G\chi$ gives
\[
 \begin{aligned}
 L_{\rm sc}&=(G_x+GA_0)G^{-1}+\vartheta_x I_2,\\
 B_{\rm sc}&=(G_s+GB_0)G^{-1}
                       +(\gamma'/\gamma+\vartheta_s)I_2 .
 \end{aligned}
\]
Thus the two matrices are polynomial in $x$ and their flows are
compatible. Since $A_0$ and $B_0$ are traceless, $\tr L_{\rm sc}=x^2-s$,
while $\tr B_{\rm sc}=-x+c_{\rm sc}$ with
\begin{equation}
 c_{\rm sc}=-\frac{2\Omega}{n}+\frac{w_n'}{w_n}.
\end{equation}
The first row of the spatial gauge equation gives
$w_x+wA_0=((L_{\rm sc})_{11}-\vartheta_x)w+(L_{\rm sc})_{12}z$.
Taking the determinant with first row $w$ gives
$W_h=w_n(L_{\rm sc})_{12}$ and hence $(L_{\rm sc})_{12}=P_{\rm sc}$.
Replacing $z$ by $z+\eta w$, for a polynomial $\eta$, leaves this entry
unchanged and subtracts $\eta P_{\rm sc}$ from $(L_{\rm sc})_{11}$.
Taking the remainder of $2((L_{\rm sc})_{11}-\vartheta_x)$ upon
division by the monic $P_{\rm sc}$ therefore determines a unique
$V_{\rm sc}$ and fixes the second row so that
\begin{equation}
 (L_{\rm sc})_{11}=\frac{x^2-s+V_{\rm sc}}{2},\qquad
 \deg_x V_{\rm sc}<n.
\end{equation}
Use this choice of $G$ and write $R_{\rm sc}=(L_{\rm sc})_{21}$.
The first component $f$ of every transformed solution satisfies
\eqref{eq:scaled-BV} by Proposition~\ref{prop:scalar-forward}.
Substituting $f_x=(L_{\rm sc})_{11}f+P_{\rm sc}g$ into that equation
and comparing the coefficients of $g$ and $f$ gives, respectively,
\begin{equation}
 n(B_{\rm sc})_{12}=-(P_{\rm sc})_x,\qquad
 n(B_{\rm sc})_{11}=\det L_{\rm sc}-\partial_x(L_{\rm sc})_{11}.
\end{equation}
The comparison is valid at each point of the chart because the columns
of a transformed fundamental matrix are linearly independent.
The upper-right entry of the compatibility equation then gives
\[
 n(P_{\rm sc})_s=V_{\rm sc}(P_{\rm sc})_x-(P_{\rm sc})_{xx}
             -n\big((B_{\rm sc})_{22}-(B_{\rm sc})_{11}\big)P_{\rm sc}.
\]
Since $P_{\rm sc}$ is monic in $x$, polynomial division yields
$n((B_{\rm sc})_{22}-(B_{\rm sc})_{11})
=T_{\rm sc}:=[V_{\rm sc}(P_{\rm sc})_x/P_{\rm sc}]_+$.
On an interval where the roots $\lambda_j(s)$ of $P_{\rm sc}$ are
simple, this same equation gives a way of recovering $V_{\rm sc}$
directly from the time-dependent Wronskian polynomial:
\[
 V_{\rm sc}(\lambda_j,s)
 =\frac{\partial_x^2 P_{\rm sc}(\lambda_j,s)}
        {\partial_x P_{\rm sc}(\lambda_j,s)}-n\lambda_j'(s).
\]
Indeed $(P_{\rm sc})_s(\lambda_j,s)=-\lambda_j'(s)(P_{\rm sc})_x(\lambda_j,s)$.
The $n$ values determine $V_{\rm sc}$ by interpolation because
$\deg_x V_{\rm sc}<n$. This alternative uses simple roots; the gauge
construction above does not.
Using the trace of $B_{\rm sc}$ in the determinant identity above
now gives
\begin{equation}\label{eq:sc-determinant}
 4P_{\rm sc}R_{\rm sc}
 =(x^2-s)^2-V_{\rm sc}^2+2(n-2)x-2(V_{\rm sc})_x
                                      +2T_{\rm sc}-2nc_{\rm sc}.
\end{equation}
Finally define $\mathcal J_{\rm sc}=2(R_{\rm sc})_x-2n(B_{\rm sc})_{21}$.
The upper-left entry of the compatibility equation gives
\begin{equation}
 P_{\rm sc}\mathcal J_{\rm sc}
   =n(V_{\rm sc})_s+(T_{\rm sc})_x+2(P_{\rm sc}R_{\rm sc})_x .
\end{equation}
These last two identities give $R_{\rm sc}$ and $\mathcal J_{\rm sc}$
by exact polynomial division. Differentiating the identity for
$4P_{\rm sc}R_{\rm sc}$ in $x$ and inserting the result into the last
equation gives \eqref{eq:V-flow} with the scalar-derived coefficients.
This verifies the form \eqref{eq:polynomial-pair} and its polynomial
equations, including at the zeros of $P_{\rm sc}$.
\end{proof}

Let $\lambda$ be a zero of $P_{\rm sc}(\cdot,s)$ on a chart where
$w_n\ne0$ and $a,b$ are coprime. The first row of the normalized gauge
equation is $w_x+wA_0=\tfrac12V_{\rm sc}w+P_{\rm sc}G_{2,*}$,
where $G_{2,*}$ is the second row of $G$. Evaluating at $x=\lambda$
gives
\begin{equation}\label{eq:HM-node-row}
 (w_x+wA_0)(\lambda,s)=\tfrac12V_{\rm sc}(\lambda,s)\,w(\lambda,s).
\end{equation}
This identity holds for every scalar Painlev\'e II solution $u$ and
auxiliary row $w$ for which the polynomial gauge is defined.

\subsection{Selection of the scalar solution from the RH asymptotics}

\begin{lemma}[Values at the RH zeros]\label{lem:scalar-node-identities}
Let $P_{\rm RH},V_{\rm RH}$ be the polynomials defined by
\eqref{eq:cyclic-P}--\eqref{eq:cyclic-V} for the physical RH solution.
Take a scalar Painlev\'e II solution $u$ and an auxiliary row $w=(a,b)$
satisfying \eqref{eq:sec52-ab}--\eqref{eq:aux-b}; let $A_0$ be the
matrix in \eqref{eq:sec52-pii-lax} for this $u$. Suppose that at a
sequence of regular points $s=-r$, $r\to+\infty$, the polynomials of
Proposition~\ref{prop:dressing-polynomial} satisfy
\[
 P_{\rm sc}(\cdot,s)=P_{\rm RH}(\cdot,s),\qquad
 V_{\rm sc}(\cdot,s)=V_{\rm RH}(\cdot,s)
 \quad\text{in }\mathbb C[x].
\]
Denote the zeros of $P_{\rm RH}(\cdot,s)$ by
$\lambda_j(s)$, with derivatives taken along the RH solution. Then,
at the indicated points,
\begin{equation}\label{eq:HM-node-V}
 V_{\rm RH}(\lambda_j,-r)
 =\frac{\partial_x^2P_{\rm RH}(\lambda_j,-r)}
        {\partial_x P_{\rm RH}(\lambda_j,-r)}-n\lambda_j'
 =O(r^{1/4}).
\end{equation}
For some $j$ and a unit row vector $v$,
$\|vA_0(\lambda_j,-r)\|=O(r^{1/4})$.
\end{lemma}
\begin{proof}
The differentiated RH particle asymptotics give
$r^{1/4}\lambda_j\to-i2^{-1/4}u_j$ and
$\lambda_j'=O(r^{-5/4})$. Evaluating the RH equation
\eqref{eq:P-flow} at a simple zero gives \eqref{eq:HM-node-V}. Since
$P_{\rm sc}=P_{\rm RH}$ at the indicated points, the same nodes are
zeros of $P_{\rm sc}$, and \eqref{eq:HM-node-row} applies there.
The second assumed equality gives
$V_{\rm sc}(\lambda_j,-r)=V_{\rm RH}(\lambda_j,-r)$, so that
\eqref{eq:HM-node-V} bounds the coefficient in the scalar row identity.

Choose $j$ so that $\|w(\lambda_j)\|$ is maximal. It is nonzero since
the components of $w$ have degree at most $n-2$. Interpolation at the
rescaled nodes, whose limits are distinct, gives
$\|w_x(\lambda_j)\|\le Cr^{1/4}\|w(\lambda_j)\|$. The two node
identities prove the result with $v=w(\lambda_j)/\|w(\lambda_j)\|$.
\end{proof}

\begin{corollary}[A limit for $u(-r)^2/r$]\label{cor:scalar-square-tail}
Assume the equality of polynomial pairs at the sequence of regular
points $s=-r$ in Lemma~\ref{lem:scalar-node-identities}. The scalar
Painlev\'e II solution $u$ need not be real. If along this sequence
$u(-r)=O(r^{1/2})$ and $u'(-r)=o(r)$, then
\begin{equation}
 u(-r)^2/r\longrightarrow1/2.
\end{equation}
\end{corollary}
\begin{proof}
The preceding proof gives a unit row vector
$v$ and a zero $\lambda_j=O(r^{-1/4})$ such that
$\|vA_0(\lambda_j,-r)\|=O(r^{1/4})$. By the assumed bounds,
$\|A_0(\lambda_j,-r)\|=O(r)$, so its determinant is $O(r^{5/4})$.
The determinant of $A_0$ satisfies
\begin{equation}
 \frac{\det A_0(\lambda_j,-r)}{r^2}
 =-\left(\frac12-\frac{u(-r)^2}{r}\right)^2+o(1).
\end{equation}
The assertion follows.
\end{proof}

\subsection{Solution of the auxiliary system}\label{sec:HM-auxiliary-selection}
We now specialize the construction of Section~\ref{sec:scalar-pii-aux}
to the positive Hastings--McLeod solution and select its auxiliary
coefficients independently of the RH data.

We now fix the multiplicative constant in $\gamma$ by
$\gamma(+\infty)=1$. Since $\Omega'=u^2$ and $\Omega(+\infty)=0$,
the Tracy--Widom formula \eqref{intro:F2} gives
$\gamma(s)=\exp\bigl(n^{-1}\int_s^\infty\Omega(v)\,dv\bigr)
=F_2(s)^{1/n}$. Take the actual right-normalized column $\chi$ in
\eqref{eq:aux-wave-f}. For each fixed $s$, \eqref{eq:uphi-limit} then gives
\begin{equation}\label{eq:HM-candidate}
 f_0(s):=\lim_{x\to+\infty} f(x,s)
 =F_2(s)^{1/n}\left(b_0(s)-\sum_{k=1}^{n-2}a_k(s)r_k(s)\right).
\end{equation}
This limit still depends on the auxiliary coefficients $a_k,b_0$.
The next proposition selects them by conditions at $s\to+\infty$.
\begin{proposition}[Existence and asymptotics of $a_k,b_0$]\label{prop:forced-branch}
Fix $n\ge2$ and let $u$ be the positive Hastings--McLeod solution of
$u''=su+2u^3$, normalized by $u(s)/\Ai(s)\to1$ as $s\to+\infty$.
For this $u$, the auxiliary system \eqref{eq:aux-a}--\eqref{eq:aux-b}
has a unique solution $(a_0,\ldots,a_{n-2},b_0)$ on a sufficiently large
positive ray satisfying
\begin{equation}\label{eq:forced-class}
 a_k=O\!\left(u s^{-(k+1)/2}\right),\quad 0\le k\le n-2,\qquad
 b_0=1+O(u^2/s).
\end{equation}
It continues uniquely as a real-analytic solution on the whole real
axis. As $s\to+\infty$,
\begin{equation}\label{eq:forced-coefficients}
 a_k=c_k u s^{-(k+1)/2}\bigl(1+O(s^{-3/2})\bigr),
\end{equation}
where
\begin{equation}\label{eq:forced-leading-c}
 c_k=(-1)^{k+1}(n-1)2^{1-n}\binom{n-2}{k}
 \int_0^1(1+v)^{n-2-k}(1-v)^k\,dv.
\end{equation}
In particular $c_{n-2}=(-1)^{n-1}2^{1-n}$. For these coefficients
the function $f_0(s)$ in \eqref{eq:HM-candidate} tends to $1$ as $s\to+\infty$.
\end{proposition}
\begin{proof}
Set $m=n-2$, $d_k(s)=s^{(m-k)/2}$, $x_k=a_k/d_k$ for $0\le k\le m$,
and $y=b_0-1$. Write $x=(x_0,\ldots,x_m)^T$ and interpret out-of-range
components of any such vector as zero. For $1\le j<m$, introduce the row
$\mathcal B_j(s)$ by
\[
 \mathcal B_j(s)v=\sum_{i=j+1}^{m} d_i(s)r_{i-j}(s)v_i,
 \qquad \mathcal B_j=0\quad\text{for }j=0\text{ or }j\ge m .
\]
Thus \eqref{eq:sec52-ab} reads $b_j=\delta_{j0}(1+y)+\mathcal B_jx$ for $j\ge0$.
The recursion for $r_j$ and the Airy asymptotics give
$r_j=O(u s^{(j-1)/2})$ for fixed $j\ge1$, so
\begin{equation}
 \|\mathcal B_j(s)\|=O\!\left(u s^{(m-j-1)/2}\right)
 \qquad(1\le j<m).
\end{equation}

In these variables \eqref{eq:aux-a}--\eqref{eq:aux-b} are exactly
\begin{equation}\label{eq:forced-scaled-system}
 \begin{aligned}
 x'&=D(s)x+E(s)x+g(s)(1+y)e_0, & y'&=h(s)x,\\
 D(s)&=\sqrt{s}\,M+s^{-1}L, & g(s)&=\frac{n-1}{n}\,\frac{u(s)}{d_0(s)},
 \end{aligned}
\end{equation}
where $e_0=(1,0,\ldots,0)^T$. For a column $v=(v_0,\ldots,v_m)^T$ the
two constant matrices $M,L$, the matrix $E(s)$ and the row $h(s)$ are given
by the following formulas ($0\le k\le m$):
\[
 \begin{aligned}
 n(Mv)_k&=(m+1-k)v_{k-1}+(k+1)v_{k+1},\\
 (Lv)_k&=-\tfrac{m-k}{2}v_k-\tfrac{(k+1)(k+2)}n v_{k+2},\\
 n(Ev)_k&=\frac{2(k+1)u^2}{\sqrt{s}}v_{k+1}
       +\frac{(n-2k-1)u\,\mathcal B_kv-2(k+1)u'\,\mathcal B_{k+1}v}{d_k},\\
 n h v&=-2\mathcal B_2v-(s+2u^2)\mathcal B_1v
                  +(n-1)u d_0v_0+2u'd_1v_1 .
 \end{aligned}
\]
The term $g(s)e_0$ in \eqref{eq:forced-scaled-system} is the forcing
produced by the constant $1$ in $b_0=1+y$. This is why we sometimes
call the auxiliary solution selected by \eqref{eq:forced-class} \emph{forced}.
The matrix $D(s)$ does not depend on $u$; the term
$-(m-k)v_k/2$ in $L$ comes from differentiating $d_k^{-1}$.
The row bound above and $u'=O(\sqrt{s}\,u)$ give
$\|E(s)\|=O(u^2s^{-1/2})$ and $\|h(s)\|=O(u s^{m/2})$.

Let $\Phi(s,t)$ be the backward propagator for $D$ alone:
$\partial_s\Phi(s,t)=D(s)\Phi(s,t)$ and $\Phi(t,t)=I$.
The eigenvalues of $M$ are $(m-2j)/n$, $0\le j\le m$.
In an eigenbasis of $M$, backward propagation for $\sqrt{s}\,M$
has norm at most $\exp[\tfrac{2m}{3n}(t^{3/2}-s^{3/2})]$.
Variation of constants and Gronwall's inequality for the term $s^{-1}L$
therefore give, for $t\ge s\ge S$,
\begin{equation}\label{eq:forced-propagator-bound}
 \|\Phi(s,t)\|\le C(t/s)^C
 \exp\!\left[\frac{2m}{3n}(t^{3/2}-s^{3/2})\right].
\end{equation}
Put $\varphi(s)=2s^{3/2}/3$ and $\sigma=m/n<1$. The Airy decay gives
\begin{equation}
 \int_s^\infty (v/s)^C e^{\sigma(\varphi(v)-\varphi(s))}
 u(v)v^{-m/2}\,dv
 =O\!\left(u(s)s^{-(m+1)/2}\right).
\end{equation}
For a solution in the class \eqref{eq:forced-class},
$x(T)=O(u(T)T^{-(m+1)/2})$ and $y(T)\to0$.
Since $\sigma<1$, \eqref{eq:forced-propagator-bound} gives
$\Phi(s,T)x(T)\to0$ for fixed $s$. Variation of constants on $[s,T]$
followed by $T\to\infty$ gives the backward Volterra system
\begin{subequations}
\begin{equation}\label{eq:forced-volterra}
 \begin{aligned}
 x(s)&=-\int_s^\infty\!\Phi(s,t)
     \bigl[E(t)x(t)+g(t)(1+y(t))e_0\bigr]\,dt,\\
 y(s)&=-\int_s^\infty\! h(t)x(t)\,dt .
 \end{aligned}
\end{equation}
Conversely, a solution of \eqref{eq:forced-volterra} in the class
\begin{equation}\label{eq:forced-weighted-class}
 \|x\|_*:=\sup_{s\ge S}\frac{s^{(m+1)/2}\|x(s)\|}{u(s)}<\infty,
 \qquad
 \sup_{s\ge S}\frac{s|y(s)|}{u(s)^2}<\infty
\end{equation}
\end{subequations}
satisfies \eqref{eq:forced-scaled-system} by differentiation.
The second integral gives $|y(s)|\le C\|x\|_*u(s)^2/s$.
Substituting it into the first integral, the terms $Ex$ and $gy e_0$
together have operator norm at most
$C\sup_{s\ge S}u(s)^2/s$ in $\|\cdot\|_*$, by the same Airy estimate.
This tends to zero as $S\to\infty$, while the integral of $g e_0$ has
finite weighted norm. Contraction gives existence and uniqueness.
Since each $b_j$ is linear in the
$a_k$, the equations for $(a_0,\ldots,a_m,b_0)$ form a linear system
with real-analytic coefficients on $\mathbb R$. Its solution therefore
extends uniquely along the real axis.

For the leading coefficients, insert
$x^{[0]}(s)=u(s)s^{-(m+1)/2}c$ into \eqref{eq:forced-scaled-system}
and use $u'/u=-\sqrt{s}+O(s^{-1})$. Cancellation of the terms of order
$u s^{-m/2}$ requires, with $A=nM$, that
$(nI+A)c=-(n-1)e_0$. The inverse integral
$(nI+A)^{-1}=\int_0^\infty e^{-nt}e^{-tA}\,dt$ and the
symmetric-power formula for $e^{-tA}e_0$, followed by $v=e^{-2t}$,
give \eqref{eq:forced-leading-c}. The remaining residual in the $x$-equation
is $O(u s^{-(m+1)/2-1})$, using the bound on $y$ above.
Integration against $\Phi$ in \eqref{eq:forced-volterra} gives
$x-x^{[0]}=O(u s^{-(m+1)/2-3/2})$. Finally,
$r_k=O(u s^{(k-1)/2})$ gives $\sum_{k\ge1}a_kr_k=O(u^2/s)$, and
$\gamma\to1$. This proves the stated limit.
\end{proof}

\subsection{The scalar polynomial and its asymptotics}
Here $P_{\rm sc}(x,s)=W_h(x,s)/w_n(s)$ is the monic polynomial of degree $n$
constructed in Proposition~\ref{prop:dressing-polynomial}, using the
Hastings--McLeod solution $u$ and the normalized auxiliary solution of
Proposition~\ref{prop:forced-branch}. The RH polynomial
$P_{\rm RH}(x,s)=\det(xI_n-A(s))$ was defined in \eqref{eq:cyclic-P}.
Here we compare their root asymptotics; equality of the polynomials is
established only after the Airy amplitude has been selected.

We locate the zeros $\lambda_j(s)$ of $P_{\rm sc}$ on two scales as
$s\to+\infty$. First, the leading auxiliary coefficients
\eqref{eq:forced-coefficients}--\eqref{eq:forced-leading-c} give the polynomial
limit \eqref{eq:forced-P-cluster} in $z=x/\sqrt{s}$. It follows that
$\max_j|\lambda_j(s)/\sqrt{s}-1|\to0$. Proposition~\ref{prop:forced-Hermite}
then gives the stronger estimate $\lambda_j(s)-\sqrt{s}=O(s^{-1/4})$:
in the variable $y=s^{1/4}(x-\sqrt{s})$ the limiting polynomial has
distinct Hermite zeros, which determine the individual displacements in
\eqref{eq:forced-root-tail}.

Let $m=n-2$ and $C(z)=\sum_{k=0}^{m}c_kz^k$. Summing
\eqref{eq:forced-leading-c} gives
\begin{equation}
 \begin{aligned}
 C(z)&=-(n-1)2^{1-n}\int_0^1
        \bigl((1-z)+(1+z)v\bigr)^m\,dv\\
 &=\frac{c_m(z-1)^{n-1}-1}{z+1},
 \qquad c_m=(-1)^{n-1}2^{1-n}.
 \end{aligned}
\end{equation}
For the unique auxiliary solution satisfying \eqref{eq:forced-class},
\eqref{eq:forced-coefficients} and \eqref{eq:sec52-ab} give, locally uniformly in $z$,
\begin{equation}
 a(\sqrt{s}\,z)=u s^{-1/2}\bigl(C(z)+O(s^{-3/2})\bigr),\qquad
 b(\sqrt{s}\,z)=1+O(u^2/s).
\end{equation}
Since $C$ has degree $m$ and $c_m\ne0$, all zeros of $a$ lie in a
fixed compact set of the $z$-plane for large $s$. On that set $b$ is
nonzero, so the polynomials $a,b$ are coprime; when $m=0$, $a$ is a nonzero constant.
Also, the Wronskian coefficient in
Proposition~\ref{prop:dressing-polynomial} satisfies
\begin{equation}
 w_n=-c_m u\,s^{-(n-1)/2}\bigl(1+O(s^{-3/2})\bigr)\ne0.
\end{equation}
Thus the normalized scalar polynomial $P_{\rm sc}=W_h/w_n$ is defined. Using the
Wronskian formula and $u'/u=-\sqrt{s}+O(s^{-1})$, we obtain
\begin{equation}
 W_h(\sqrt{s}\,z,s)
 =-u\sqrt{s}\left((z^2-1)C(z)+(z-1)+O(s^{-3/2})\right).
\end{equation}
Consequently,
\begin{equation}\label{eq:forced-P-cluster}
 s^{-n/2}P_{\rm sc}(\sqrt{s}\,z,s)\longrightarrow
 \frac{(z^2-1)C(z)+(z-1)}{c_m}=(z-1)^n.
\end{equation}
For every fixed $\varepsilon>0$, the convergence is uniform on
$|z-1|=\varepsilon$. Rouch\'e's theorem therefore places all $n$ rescaled
zeros inside that circle for large $s$. This gives the same relative
location as the RH limit \eqref{eq:P-positive-s}; their distances from
$\sqrt{s}$ in the original variable are estimated next.

\begin{proposition}[Asymptotics of the zeros of $P_{\rm sc}$]\label{prop:forced-Hermite}
For every fixed $n\ge2$, let $P_{\rm sc}$ be constructed from the positive
Hastings--McLeod solution and the auxiliary solution of
Proposition~\ref{prop:forced-branch}. Then, locally uniformly in $y$,
\begin{equation}\label{eq:forced-Hermite-limit}
 s^{n/4}P_{\rm sc}(\sqrt s+s^{-1/4}y,s)\longrightarrow
 i^n2^{-n}H_n(y/i),\qquad s\to+\infty.
\end{equation}
Its roots are simple for sufficiently large $s$ and, up to permutation,
\begin{equation}\label{eq:forced-root-tail}
 \lambda_j(s)=\sqrt s-\frac{i u_j}{\sqrt2}s^{-1/4}+O(s^{-1}),
 \qquad j=1,\ldots,n.
\end{equation}
Here $u_1,\ldots,u_n$ are the zeros of $\operatorname{He}_n$.
\end{proposition}
\begin{proof}
To identify the leading auxiliary coefficients, vary the amplitude $\kappa$
of the decaying Painlev\'e II tail. On a sufficiently large positive ray let
$u_\kappa(s)/\Ai(s)\to\kappa$ as $s\to+\infty$; $u_0=0$ and $u_1=u$.
The first variation $v=\partial_\kappa u_\kappa|_{\kappa=0}$ satisfies
$v''=sv$, since the derivative of $2u_\kappa^3$ vanishes at zero.
The Airy integral equation with this tail normalization gives $v=\Ai$:
its free term is $\kappa\Ai$ and its integral term is cubic in $u_\kappa$.

For each $u_\kappa$ use the normalized auxiliary solution of
\eqref{eq:forced-volterra}, and write it as $(x_\kappa,y_\kappa)$ in
the variables of \eqref{eq:forced-scaled-system}. For $n\ge3$ its
holomorphic dependence on $\kappa$ on the positive ray is justified by the
Volterra estimates in the proof of Lemma~\ref{lem:scalar-volterra-uniform}.
For $n=2$ this dependence is explicit: if
$J_\kappa(s)=\tfrac12\int_s^\infty u_\kappa(t)\,dt$, then
$(a_0,b_0)=(-\sinh J_\kappa,\cosh J_\kappa)$ solves
\eqref{eq:aux-a}--\eqref{eq:aux-b} with the required normalization.
At $\kappa=0$ the auxiliary vector $x_\kappa$ and the scalar
$y_\kappa=b_{\kappa,0}-1$ both vanish. Since $E=g=0$ there, the
products $Ex_\kappa$ and $gy_\kappa$ have zero first variation.
The propagator $\Phi$ is independent of $\kappa$; differentiating
\eqref{eq:forced-volterra} therefore leaves only the first variation of
$g e_0$. With $x^{(1)}=\partial_\kappa x_\kappa|_{\kappa=0}$ this gives
\begin{equation}\label{eq:scalar-linearized-volterra}
 x^{(1)}(s)=-\frac{n-1}{n}\int_s^\infty
             \Phi(s,t)\frac{\Ai(t)}{d_0(t)}e_0\,dt,
 \qquad a_k^{(1)}(s)=d_k(s)x_k^{(1)}(s).
\end{equation}
For this linearized system, \eqref{eq:airylin-allorders} bounds the
remainder after truncation at any fixed algebraic order; differentiation
of its differential equation gives the corresponding derivative estimates.
To use this first variation at the Hastings--McLeod value $\kappa=1$,
we need an error estimate as $s\to+\infty$. The Airy integral equation
for $u$ and \eqref{eq:forced-volterra} give, for some fixed $C$,
\begin{equation}\label{eq:HM-first-variation-error}
 u-\Ai=O(s^C\Ai^3),\qquad
 a_k-a_k^{(1)}=O(s^C\Ai^3),\qquad
 b_j-\delta_{j0}=O(s^C\Ai^2),
\end{equation}
with the corresponding differentiated estimates. Indeed, the difference
of the first integrals has integrand $\Phi(s,t)$ times the sum of
$E x$, $g y e_0$ and $(n-1)(u-\Ai)e_0/(n d_0)$, up to the common
minus sign. Each term is bounded by $\Ai(t)^3$ times a fixed power
of $t$; the second integral gives the quadratic bound for $b_0-1$.
Equation \eqref{eq:sec52-ab} gives the bounds for the other $b_j$.
Let $W_h^{(1)}$ and $w_n^{(1)}$ denote the first variations at
$\kappa=0$ of the Wronskian and its leading coefficient, respectively.
By \eqref{eq:forced-coefficients}, \eqref{eq:forced-leading-c} and
\eqref{eq:HM-first-variation-error}, $|w_n^{(1)}|$ is bounded below by a
positive multiple of $s^{-(n-1)/2}\Ai(s)$ for large $s$. Substitution
of \eqref{eq:HM-first-variation-error} into the Wronskian formula thus gives
$P_{\rm sc}-W_h^{(1)}/w_n^{(1)}=O(s^C\Ai(s)^2)$ on compact sets of
$x/\sqrt{s}$, after increasing $C$ if necessary. This error is smaller
than every algebraic power of $s^{-1}$.

Put $\widetilde a_k=a_k^{(1)}/\Ai$,
$\mathcal A=\sum_{k=0}^{m}\widetilde a_kx^k$ and
$h=\Ai'/\Ai$. The linearized auxiliary equations give
\begin{equation}
 n(\mathcal A_s+h\mathcal A)
 =-\mathcal A_{xx}+(s-x^2)\mathcal A_x+mx\mathcal A+n-1,
 \qquad h'+h^2=s.
\end{equation}
Set
$\mathcal H=\mathcal A_x+(x^2-s)\mathcal A+x+h$. Direct differentiation,
using the preceding two equations, gives
\begin{equation}
 n(\mathcal H_s+h\mathcal H)
 =-\mathcal H_{xx}+(s-x^2)\mathcal H_x+nx\mathcal H.
\end{equation}
The Wronskian formula gives $W_h^{(1)}=-\Ai\,\mathcal H$ and
$w_n^{(1)}=-\Ai\,\widetilde a_m$. Their quotient
$\mathcal H/\widetilde a_m$ thus agrees with $P_{\rm sc}$ to every
algebraic order. Writing this quotient as $x^n-e_1x^{n-1}+\cdots$,
monicity gives
\begin{equation}
 e_1=-n\left(h+\frac{\widetilde a_m'}{\widetilde a_m}\right)
 =n\sqrt{s}+\sum_{\ell\ge1}e_{1,\ell}s^{1/2-3\ell/2}
\end{equation}
for this quotient. Thus, to all algebraic orders,
\begin{equation}\label{eq:forced-P-linearized}
 n\partial_s P_{\rm sc}=-\partial_x^2 P_{\rm sc}+(s-x^2)\partial_x P_{\rm sc}+(nx+e_1)P_{\rm sc}.
\end{equation}
Write $z=x/\sqrt s$ and
\begin{equation}
 P_{\rm sc}=s^{n/2}\left(\sum_{r=0}^{M}s^{-3r/2}p_r(z)
                 +O(s^{-3(M+1)/2})\right),\qquad
 p_0(z)=(z-1)^n.
\end{equation}
The remainder and its required derivatives are uniform on compact
$z$-sets. Monicity gives $\deg p_r<n$ for $r\ge1$.
Equating powers in \eqref{eq:forced-P-linearized} yields
\begin{equation}
 \begin{split}
 \bigl((1-z^2)\partial_z+n(z+1)\bigr)p_r={}&p_{r-1}''
 +n\left(\frac{n-3(r-1)}2p_{r-1}-\frac z2p_{r-1}'\right)\\
 &-\sum_{\ell=1}^{r}e_{1,\ell}p_{r-\ell}.
 \end{split}
\end{equation}
To determine the inner limit, suppose $p_{r-1}$ is divisible by
$(z-1)^{n-2r+2}$. In the recurrence, its second derivative has order
$n-2r$ at $z=1$, while the other terms have higher order. The operator
on the left sends $(z-1)^{n-2r}$ to $4r(z-1)^{n-2r}$ plus terms of
higher order. Thus induction gives divisibility of $p_r$ by
$(z-1)^{n-2r}$ for $0\le r\le\lfloor n/2\rfloor$. If $d_r$ is the
coefficient of that power, comparison gives
\begin{equation}
 d_0=1,\qquad
 4r\,d_r=(n-2r+2)(n-2r+1)d_{r-1},\qquad
 d_r=\frac{n!}{4^r r!(n-2r)!}.
\end{equation}
Taking $M=\lceil n/2\rceil$ and substituting $z=1+ys^{-3/4}$ gives
\begin{equation}
 s^{n/4}P_{\rm sc}(\sqrt s+s^{-1/4}y,s)
 =i^n2^{-n}H_n(y/i)+O(s^{-3/4})
\end{equation}
uniformly for $y$ in compact sets. Since the zeros of $H_n$ are simple,
Rouch\'e's theorem gives \eqref{eq:forced-root-tail}.
\end{proof}

\subsection{The resonance condition and the particle equations}
Let $n\ge3$. We return to RH Problem~\ref{rh:family} with the Stokes
matrices \eqref{eq:special-Stokes} at the physical value $\rho=1/n$.
We first work for sufficiently large positive $s$, where the problem
is solvable and the cyclicity condition holds
(Section~\ref{sec:physical-P-tails}). Its solution determines $q,p$
and hence $(P_{\rm RH},V_{\rm RH})$ by
\eqref{eq:cyclic-P}--\eqref{eq:cyclic-V}.

The term \emph{resonance} refers to the exponents at $z=\infty$ in
\eqref{eq:infinity}. For $j<n$, the difference
$(\Lambda_\rho)_{jj}-(\Lambda_\rho)_{nn}=n\rho$ is exactly one at
$\rho=1/n$. In the recursion for the first coefficient $m_1$, the
$(n,j)$ entry of \eqref{eq:infinity-recursion} reads
\[
 (1+\Lambda_{nn}-\Lambda_{jj})a_{nj}=-iN_{nj},
 \qquad a=(m_1)_{11},\quad \Lambda=\Lambda_{1/n},
\]
where $a$ is the block in \eqref{eq:m1-reflection} and $N$ is given by
\eqref{eq:N}. For $n\rho\ne1$ the corresponding equation would give
$a_{nj}=-iN_{nj}/(1-n\rho)$. At $\rho=1/n$ the multiplier of
$a_{nj}$ vanishes, so the equation instead requires
$N_{nj}=0$ (Proposition~\ref{prop:resonance}). The entry $a_{nj}$
is still fixed by the normalized RH solution, but this particular
equation no longer determines it.

In the cyclic coordinates, these $n-1$ compatibility conditions say
that the remainder of $W$ upon division by $P$ is independent of $x$;
see \eqref{eq:cyclic-W}--\eqref{eq:cyclic-ordered-N}. For the RH pair
this remainder is $-4c_nH$ by \eqref{eq:residue-polynomial}.
We shall also impose the same \emph{resonance condition} on pairs
$(P,V)$ without assuming an RH origin. In that case we require only
that the remainder be a function of $s$.

To express this constraint, let $P$ be monic of degree $n$ with simple
zeros $\lambda_1,\ldots,\lambda_n$, and let $\deg_x V<n$. Define $T$
and $W$ by \eqref{eq:cyclic-T} and \eqref{eq:cyclic-W}. The remainder
has degree less than $n$, so it is constant in $x$ if and only if
$W(\lambda_j,s)$ is the same for every $j$. Put
$U=V-(s-x^2)$ and $U_j=U(\lambda_j,s)$. We call the zeros
$\lambda_j$ the \emph{nodes}: since $\deg_x U<n$, the $n$ values
$U_j$ determine $U$ by interpolation. In particular,
\begin{equation}
 \left[\frac{UP_x}{P}\right]_+
 =\sum_{\ell=1}^n\frac{U(x)-U_\ell}{x-\lambda_\ell}.
\end{equation}
Substitution into \eqref{eq:cyclic-W} gives
$W(\lambda_j,s)=-s^2-2\sum_\ell\lambda_\ell-F_j$, where the term
$U_x(\lambda_j,s)$ from $\ell=j$ cancels the derivative in $W$.
Thus the resonance condition is
\begin{equation}\label{eq:resonance-node}
 F_j:=U_j^2+2(s-\lambda_j^2)U_j
 -2\sum_{\ell\ne j}\frac{U_j-U_\ell}{\lambda_j-\lambda_\ell}
 =\text{constant in }j.
\end{equation}
Equivalently, $F_j-F_n=0$ for $1\le j<n$; the common value need
not vanish.

For the Hermite zeros $u_j$, let $S$ be the symmetric matrix
\begin{equation}
 S_{jj}=2\sum_{\ell\ne j}(u_j-u_\ell)^{-2},\qquad
 S_{j\ell}=-2(u_j-u_\ell)^{-2}\quad(j\ne\ell).
\end{equation}
The matrix $S$ is nonnegative, and its action on polynomial values at
the Hermite zeros shows that its spectrum is $0,1,\ldots,n-1$.
With $w_j=H_n'(u_j/\sqrt2)^{-1}$, interpolation
shows that $w$ is orthogonal to the values of polynomials of degree at
most $n-2$. Since $S$ is symmetric, $Sw=(n-1)w$.

\begin{proposition}[Differential equations for $\lambda_j$ and $U_j$]\label{prop:exact-node-system}
Let $n\ge3$. Suppose that $P,V$ have differentiable coefficients in
$s$, that $P$ is monic of degree $n$ with simple zeros $\lambda_j(s)$,
and that $\deg_x V<n$. Assume the evolution equations
\eqref{eq:P-flow}--\eqref{eq:V-flow} with $T$ given by
\eqref{eq:cyclic-T} and $\mathcal J$ polynomial in $x$. Write
\begin{equation}
 S_j=\sum_{\ell\ne j}\frac1{\lambda_j-\lambda_\ell},\qquad
 U_j=V(\lambda_j,s)-(s-\lambda_j^2).
\end{equation}
Then the moving zeros and the values of $U$ at these zeros satisfy
the following closed system of ordinary differential equations:
\begin{equation}\label{eq:exact-nodes}
 \begin{aligned}
 n\lambda_j'&=\lambda_j^2-s+2S_j-U_j,\\
 nU_j'&=-2\lambda_jU_j+
 2\sum_{\ell\ne j}\frac{U_j-U_\ell}{(\lambda_j-\lambda_\ell)^2}.
 \end{aligned}
\end{equation}
We call \eqref{eq:exact-nodes} the \emph{node equations}. Here
$U_j'=U_s(\lambda_j,s)+\lambda_j'U_x(\lambda_j,s)$ is the total
derivative along the moving node. For $s>0$, with
\begin{equation}\label{eq:node-scaling}
 \tau=\tfrac23s^{3/2},\quad \varepsilon=s^{-3/4},\quad
 z_j=s^{1/4}(\lambda_j-\sqrt s),\quad v_j=s^{-1/4}U_j,
\end{equation}
and a dot denoting $d/d\tau$, the equations become exactly
\begin{equation}\label{eq:scaled-exact-nodes}
 \begin{aligned}
 n\dot z_j={}&2z_j+2\sum_{\ell\ne j}\frac1{z_j-z_\ell}-v_j
 +\varepsilon(z_j^2-n/2)+\frac n4\varepsilon^2z_j,\\
 n\dot v_j={}&-2v_j+2\sum_{\ell\ne j}\frac{v_j-v_\ell}{(z_j-z_\ell)^2}
 -2\varepsilon z_jv_j-\frac n4\varepsilon^2v_j.
 \end{aligned}
\end{equation}
The additional algebraic condition \eqref{eq:resonance-node}
is equivalent to requiring that the following expression, equal to
$F_j/(2\sqrt{s})$,
\begin{equation}\label{eq:scaled-resonance-exact}
 \frac12v_j^2-(2z_j+\varepsilon z_j^2)v_j
 -\sum_{\ell\ne j}\frac{v_j-v_\ell}{z_j-z_\ell}
\end{equation}
is independent of $j$.
\end{proposition}
\begin{proof}
At $x=\lambda_j$, we have $P_s=-\lambda_j'P_x$ and
$P_{xx}/P_x=2S_j$. Substitution in \eqref{eq:P-flow} gives the first
equation in \eqref{eq:exact-nodes}. Since $V=s-x^2+U$ and $\deg U<n$,
\begin{equation}
 T=-nx-\sum_{\ell=1}^n\lambda_\ell
   +\sum_{\ell=1}^n\frac{U(x)-U_\ell}{x-\lambda_\ell}.
\end{equation}
Evaluate \eqref{eq:V-flow} at $x=\lambda_j$, use the first equation
and differentiate this expression for $T$. In particular,
\begin{equation}
 T_x(\lambda_j)=-n+S_jU_x(\lambda_j)+\frac12U_{xx}(\lambda_j)
 -\sum_{\ell\ne j}\frac{U_j-U_\ell}{(\lambda_j-\lambda_\ell)^2}.
\end{equation}
Since $V(\lambda_j)+n\lambda_j'=2S_j$, this gives the second
equation in \eqref{eq:exact-nodes}. Substituting the scaled variables gives
\eqref{eq:scaled-exact-nodes} and \eqref{eq:scaled-resonance-exact}.
\end{proof}

\begin{proposition}[Local solutions of the resonance condition]
\label{prop:tail-resonant-chart}
Let $n\ge3$, and let $P$ be a monic polynomial of degree $n$ whose
simple zeros satisfy
\begin{equation}\label{eq:hermite-chart-roots}
 \lambda_j=\sqrt{s}-\frac{i u_j}{\sqrt2}s^{-1/4}+O(s^{-1}),\qquad s\to+\infty,
\end{equation}
where $u_j$ are the zeros of $\operatorname{He}_n$. For sufficiently large $s$, the
solutions of the resonance condition near $V=s-x^2$ form a smooth
one-dimensional complex family when $P$ is fixed. In the node
coordinates $U_j=V(\lambda_j)-(s-\lambda_j^2)$, its tangent direction
is
\begin{equation}
 \left(H_n'(u_1/\sqrt2)^{-1},\ldots,H_n'(u_n/\sqrt2)^{-1}\right)
 +O(s^{-3/4}).
\end{equation}
More precisely, in the variables \eqref{eq:node-scaling}, write
\[
 v=\eta w+b,\qquad \eta=\frac{w^Tv}{w^Tw},\qquad w^Tb=0.
\]
For fixed $z$ and $\varepsilon$ near their limiting values, the
$n-1$ constraints determine $b$ uniquely as an analytic function
of the single free coordinate $\eta$ near zero. The differentiated
estimates \eqref{eq:identification-positive-tail} place the physical
pair $(P_{\rm RH},V_{\rm RH})$ in this neighborhood for all
sufficiently large $s$.
\end{proposition}
\begin{proof}
The differentiated RH asymptotics give
\begin{equation}
 \lambda_j=\sqrt{s}-\frac{i u_j}{\sqrt2}s^{-1/4}+O(s^{-1}),\qquad
 \lambda_j'=\frac1{2\sqrt s}+O(s^{-5/4}),
\end{equation}
and the Hermite zeros obey
$\sum_{k\ne j}(u_j-u_k)^{-1}=u_j/2$. Since these zeros are distinct,
\begin{equation}
 S_j:=\sum_{k\ne j}\frac1{\lambda_j-\lambda_k}
 =\frac{i u_j}{\sqrt2}s^{1/4}+O(s^{-1/2}),\qquad
 \lambda_j^2-s=-i\sqrt2\,u_js^{1/4}+O(s^{-1/2}).
\end{equation}
The exact node equation $n\lambda_j'=\lambda_j^2-s+2S_j-U_j$
therefore gives
\begin{equation}\label{eq:RH-resonant-chart-entry}
 U_j=O(s^{-1/2}),\qquad
 z_j=s^{1/4}(\lambda_j-\sqrt s)=-\frac{i u_j}{\sqrt2}+O(s^{-3/4}),\qquad
 v_j=s^{-1/4}U_j=O(s^{-3/4}).
\end{equation}

To prove the assertion for general $P$, use the decomposition
$v=\eta w+b$ above and denote the expression in
\eqref{eq:scaled-resonance-exact} by $G_j$. The
resonance condition is $G_j(z,v,\varepsilon)=c$ for a common $c$. At
$(z,v,\varepsilon)=(-i\mathbf u/\sqrt2,0,0)$, the derivative with respect to $(b,c)$ is
\begin{equation}
 (b,c)\longmapsto iKb-c\mathbf 1,
 \qquad K_{jj}=\frac{u_j}{\sqrt2},\quad
 K_{jk}=\frac{\sqrt2}{u_j-u_k}\quad(j\ne k).
\end{equation}
Put $\zeta_j=u_j/\sqrt2$ and $W=\operatorname{diag}(H_n'(\zeta_j))$. The
polynomial differentiation matrix at the nodes $\zeta_j$ has entries
\begin{equation}
 \mathsf D_{jj}=\zeta_j,\qquad
 \mathsf D_{jk}=\frac{H_n'(\zeta_j)}{H_n'(\zeta_k)(\zeta_j-\zeta_k)},\quad j\ne k.
\end{equation}
The diagonal entries follow from the Hermite differential equation.
Thus $K=W^{-1}\mathsf D W$, and
\begin{equation}
 \ker K=\operatorname{span}\{w\},\qquad
 \operatorname{im}K\cap\operatorname{span}\{\mathbf1\}=\{0\}.
\end{equation}
Indeed $\mathsf D$ lowers polynomial degree, whereas $W\mathbf1$ represents
$H_n'$, of degree $n-1$. Thus the displayed derivative is invertible
from $w^\perp\times\mathbb C$ to $\mathbb C^n$. The analytic
implicit-function theorem gives one fixed neighborhood of
$(-i\mathbf u/\sqrt2,0,0)$ in the scaled variables and a unique analytic map
$b=b(z,\eta,\varepsilon)$ there. Because $v=0,c=0$ solves the
resonance condition for every nearby $(z,\varepsilon)$, this map
satisfies $b(z,0,\varepsilon)=0$. Thus $b$ is divisible by $\eta$,
and $\partial_\eta b=0$ at the limiting point since $Kw=0$.
Consequently, with $w^T\mathcal W=w^Tw$,
\begin{equation}\label{eq:resonance-parametrization}
 v=\eta\,\mathcal W(z,\eta,\varepsilon),\qquad
 \mathcal W=w+O(\|z+i\mathbf u/\sqrt2\|+|\eta|+|\varepsilon|).
\end{equation}
Since $(U_j)_{j=1}^n=s^{1/4}v$, the tangent direction for the node values is
$w+O(s^{-3/4})$. Evaluation at the simple nodes is an invertible linear
map on polynomials of degree less than $n$, so this also gives the
one-dimensional family of coefficients of $V$. By
\eqref{eq:RH-resonant-chart-entry}, the RH solution lies in the chart
for all sufficiently large $s$.
\end{proof}

\subsection{The Airy family and the inverse on the RH tail}
We next compare the scalar construction with the one-dimensional
family in Proposition~\ref{prop:tail-resonant-chart}. For
$\kappa\in\mathbb C$ let $u_\kappa$ solve
\[
 u_\kappa''=su_\kappa+2u_\kappa^3,\qquad
 \lim_{s\to+\infty}\frac{u_\kappa(s)}{\Ai(s)}=\kappa.
\]
We need this solution initially only for large positive $s$.
Thus $\kappa$ is the Airy amplitude of the scalar Painlev\'e~II
solution, while the coupling $\rho=1/n$ stays fixed. In particular,
$u_1(s)$ is the positive Hastings--McLeod solution,
$u_{-1}(s)=-u_1(s)$, and $u_0(s)\equiv0$. Here the subscript on $u_\kappa(s)$ indicates
the amplitude, in contrast to the constants $u_j$ denoting Hermite
zeros. Write $(P_\kappa,V_\kappa)$ for the polynomials of
Proposition~\ref{prop:dressing-polynomial} constructed from $u_\kappa$
and the normalized auxiliary solution below. At $\kappa=0$ we take
the analytic limit of the normalized polynomials.

\begin{lemma}[Estimates uniform in the Airy amplitude $\kappa$]\label{lem:scalar-volterra-uniform}
Fix $n\ge3$ and $M>0$. In this lemma $q(s)=\Ai(s)$ denotes the scalar
Airy function. There exists $S=S(n,M)>0$ such that for every
$|\kappa|\le M$ the auxiliary system
\eqref{eq:sec52-ab}--\eqref{eq:aux-b} with $u=u_\kappa$ has a unique
solution $(a_\kappa,b_\kappa)$ on $s\ge S$ whose coefficients
$a_{\kappa,k}=[x^k]a_\kappa$ and $b_{\kappa,j}=[x^j]b_\kappa$ satisfy
\[
 a_{\kappa,k}=O\!\left(q(s)s^{-(k+1)/2}\right)
 \quad(0\le k\le n-2),\qquad
 b_{\kappa,0}-1=O\!\left(q(s)^2/s\right).
\]
The remaining coefficients of $b_\kappa$ are given by
\eqref{eq:sec52-ab}. These bounds are precisely
\eqref{eq:forced-weighted-class} with the fixed weight $\Ai(s)$
in place of $u(s)$. This choice permits the same estimates even at
$\kappa=0$, where the auxiliary row is $(0,1)$. The solution depends holomorphically on $\kappa$, and the
bounds are uniform for $|\kappa|\le M$. Write
\begin{equation}
 a_\kappa=\kappa a^{(1)}+\widetilde a_\kappa,\quad
 b_\kappa=1+\kappa^2 b^{(2)}+\widetilde b_\kappa,
\end{equation}
where $a^{(1)}=\partial_\kappa a_\kappa|_{0}$ and
$b^{(2)}=\tfrac12\partial_\kappa^2 b_\kappa|_{0}$. For some constant
$C$, uniformly for $s\ge S$ and $|\kappa|\le M$,
\begin{equation}
 \begin{aligned}
 |u_\kappa-\kappa q|+s^{-1/2}|u_\kappa'-\kappa q'|
 &\le C|\kappa|^3s^Cq^3,\\
 \max_{k}|\widetilde a_{\kappa,k}|&\le C|\kappa|^3s^Cq^3,\\
 \max_{j}|\widetilde b_{\kappa,j}|&\le C|\kappa|^4s^Cq^4.
 \end{aligned}
\end{equation}
The same bounds hold after any fixed number of $s$-derivatives, at the
expense of increasing $C$. The coefficient $U_\kappa=V_\kappa-(s-x^2)$
is holomorphic in $\kappa$, including at $\kappa=0$, and
\begin{equation}
 U_\kappa=\kappa^2U^{(2)}+O\!\left(|\kappa|^4s^Cq^4\right)
\end{equation}
coefficientwise on the same domain.
\end{lemma}
\begin{proof}
Put $m=n-2$, $\sigma=m/n<1$ and
$\varphi(s)=\frac23s^{3/2}$. For each $p>\sigma$ and $A,B\in\mathbb R$,
the Airy bounds and $\varphi'(s)=\sqrt{s}$ give
\begin{equation}\label{eq:volterra-airy-kernel}
 \int_s^\infty (v/s)^A e^{\sigma(\varphi(v)-\varphi(s))}
 v^Bq(v)^p\,dv\le C s^{B-1/2}q(s)^p,\qquad s\ge S.
\end{equation}
Indeed, $\varphi(v)-\varphi(s)\ge\sqrt{s}(v-s)$, and the exponential
absorbs the polynomial factor for sufficiently large $S$. Let
$\mathcal A$ be the integral operator from infinity with the Green
kernel of $\partial_s^2-s$ constructed from $\operatorname{Ai}$ and
$\operatorname{Bi}$. The Airy bounds give
\begin{equation}
 |\mathcal A(q^3)(s)|+s^{-1/2}|(\mathcal A(q^3))'(s)|
 \le Cs^C q(s)^3.
\end{equation}
Hence $u_\kappa=\kappa q+2\mathcal A(u_\kappa^3)$ is a contraction on
$|u|+s^{-1/2}|u'|\le C Mq$ for large $S$, uniformly for $|\kappa|\le M$.
Its fixed point is holomorphic in $\kappa$ and satisfies the stated
cubic estimate.

For the auxiliary system use the rescaling
$x_k=s^{-(m-k)/2}a_k$, $y=b_0-1$ in
\eqref{eq:forced-scaled-system}, now with $u=u_\kappa$. The matrix
$D(s)$ is independent of $\kappa$, so the propagator is the same
$\Phi$ as in \eqref{eq:forced-propagator-bound} and satisfies
\begin{equation}
 \|\Phi(s,v)\|\le C(v/s)^C
 \exp\!\bigl\{\sigma(\varphi(v)-\varphi(s))\bigr\},\quad v\ge s.
\end{equation}
Eliminate $y$ by substituting the second integral of
\eqref{eq:forced-volterra} into the first. We estimate the
resulting equation for $x$ in the norm
\begin{equation}
 \|x\|_* =\sup_{s\ge S}
 \frac{s^{(n-1)/2}\|x(s)\|}{q(s)}.
\end{equation}
The equation for $y$ and the Airy decay give
\begin{equation}
 |y(s)|\le CM\|x\|_*\int_s^\infty v^{-1/2}q(v)^2\,dv
          \le CM\|x\|_*s^{-1}q(s)^2.
\end{equation}
By \eqref{eq:volterra-airy-kernel}, the forcing term has weighted norm
at most $CM$, while the terms $u_\kappa^2s^{-1/2}x$ and
$u_\kappa s^{-m/2}y$ each have norm at most
$CM^2S^{-1}q(S)^2\|x\|_*$. Thus, for sufficiently large $S$, the equation for $x$ is
a contraction. Its solution and the integral equation for $y$ give
$\sup_{s\ge S}s|y(s)|/q(s)^2<\infty$. The fixed point is holomorphic
in $\kappa$. Since $u$ and $a$ are odd
and $b$ is even under $\kappa\mapsto-\kappa$, subtraction of the first
Taylor coefficients from the integral equations, followed by the same
kernel estimate, yields the cubic and quartic bounds. The recursion for
$r_j$ gives $r_j=O(|\kappa|s^Cq)$, with the same exponential order
after differentiation, and hence gives the asserted estimates for all
coefficients of $b$. Differentiating the differential equations proves
the bounds for any prescribed finite number of $s$-derivatives.

The leading Wronskian coefficient is
$w_n=-a_{n-2}(b_0-\sum_{k=1}^{n-2}a_kr_k)$. By
\eqref{eq:forced-leading-c} and the above estimates,
\begin{equation}
 \frac{w_n}{\kappa}=-c_{n-2}q\,s^{-(n-1)/2}
 \left(1+O(s^{-3/2})+O(M^2s^Cq^2)\right).
\end{equation}
The bracket is uniformly nonzero for large $S$. The normalized
Wronskian is therefore analytic at $\kappa=0$. In fact, the parity of
$u_\kappa,a_\kappa,b_\kappa$ gives
\begin{equation}
 W_{h,\kappa}=\kappa\,\widetilde W_\kappa,\qquad
 w_{n,\kappa}=\kappa\,\widetilde w_{n,\kappa},
\end{equation}
where $\widetilde W_\kappa$ and $\widetilde w_{n,\kappa}$ are even and
holomorphic in $\kappa$, and $\widetilde w_{n,0}\ne0$ for $s\ge S$.
Thus $P_\kappa=\widetilde W_\kappa/\widetilde w_{n,\kappa}$, including
at $\kappa=0$, and
$P_\kappa-P_0=O(|\kappa|^2s^Cq^2)$ coefficientwise. The linearized
Wronskian recurrence in the proof of Proposition~\ref{prop:forced-Hermite}
gives the Hermite inner limit also for $P_0$. On the scale
$x=\sqrt{s}+s^{-1/4}y$, the preceding coefficient bound gives
\begin{equation}
 s^{n/4}\!\left(P_\kappa(x,s)-P_0(x,s)\right)
 =O(M^2s^Cq(s)^2)
\end{equation}
uniformly for $y$ in compact sets. Rouch\'e's theorem therefore gives
simple roots with separations bounded
below by $cs^{-1/4}$, uniformly for $|\kappa|\le M$. In particular,
the inverse interpolation matrix grows at most polynomially in $s$,
and $b_\kappa(\lambda_j)=1+O(M^2s^Cq^2)$ there.
For $\kappa\ne0$, the polynomials $a_\kappa,b_\kappa$ are coprime:
a common zero would be a double zero of their Wronskian, contradicting
the simplicity of the zeros of $P_\kappa$. Thus the polynomial gauge
and \eqref{eq:HM-node-row} apply.

At these roots, use \eqref{eq:HM-node-row} with $V_{\rm sc}=V_\kappa$.
The second component of the row identity gives
\begin{equation}
 U_\kappa(\lambda_j)=2\left[u_\kappa^2+
 \frac{(b_\kappa)_x+a_\kappa(xu_\kappa-u_\kappa')}{b_\kappa}
 \right]_{x=\lambda_j}.
\end{equation}
The right-hand side extends holomorphically to $\kappa=0$, where it
vanishes.
Substitution of the Volterra estimates gives a term quadratic in
$\kappa$ and a remainder $O(|\kappa|^4s^Cq^4)$ at each node. Moving
the nodes from their $\kappa=0$ values changes the quadratic term by
the same order. Polynomial interpolation gives the asserted
coefficientwise estimate for $U_\kappa$. In particular,
\begin{equation}
 U_\kappa(x)=\sum_{j=1}^n U_\kappa(\lambda_j)
 \prod_{\ell\ne j}\frac{x-\lambda_\ell}{\lambda_j-\lambda_\ell}
\end{equation}
extends analytically to $\kappa=0$, where every node value is zero.
\end{proof}

\begin{proposition}[Asymptotics of $\eta_\kappa$]
\label{prop:scalar-stable-amplitude}
Fix $n\ge3$ and $\kappa\in\mathbb C$. Take the scalar pair
$(P_\kappa,V_\kappa)$ associated with the solution in
Lemma~\ref{lem:scalar-volterra-uniform}, including the analytic
limit at $\kappa=0$. For sufficiently large $s$, label the zeros
$\lambda_j$ of $P_\kappa$ as in \eqref{eq:hermite-chart-roots} and put
\[
 v_{\kappa,j}=s^{-1/4}\bigl[V_\kappa(\lambda_j,s)-(s-\lambda_j^2)\bigr],
 \qquad w_j=\frac{1}{H_n'(u_j/\sqrt2)}.
\]
By Proposition~\ref{prop:tail-resonant-chart}, once the nodes are fixed,
one scalar determines all these values locally through
\eqref{eq:resonance-parametrization}. For this pair the scalar is
\begin{equation}\label{eq:eta-kappa}
 \eta_\kappa(s)=\frac{w^Tv_\kappa}{w^Tw}
 =\frac{\sum_jw_jv_{\kappa,j}}{\sum_jw_j^2}.
\end{equation}
Then, for every fixed nonzero $\kappa$,
\begin{equation}\label{eq:scalar-stable-amplitude}
 \eta_\kappa(s)=\frac{2^{1-n}n!i^{n-1}}{\pi}\,\kappa^2
 s^{-3n/4}e^{-4s^{3/2}/3}\bigl(1+O(s^{-3/4})\bigr).
\end{equation}
The limiting pair has $V_0=s-x^2$ and $\eta_0=0$.
\end{proposition}
\begin{proof}
First we verify that the parametrization applies. For $\kappa\ne0$,
\eqref{eq:sc-determinant} gives
$W=4P_\kappa R_{\rm sc}+2nc_{\rm sc}-s^2$ for the pair
$(P_\kappa,V_\kappa)$. Hence the remainder is independent of $x$.
This property passes to $\kappa=0$ by continuity of polynomial division
by a monic polynomial. The root estimates in the proof of
Lemma~\ref{lem:scalar-volterra-uniform} give
\eqref{eq:hermite-chart-roots}, and the bounds on $U_\kappa$ give
$v_\kappa\to0$ exponentially. Thus the pair lies in the neighborhood
of Proposition~\ref{prop:tail-resonant-chart}.

Let $q=\Ai$. By Lemma~\ref{lem:scalar-volterra-uniform}, the
normalized coefficients are even analytic functions of $\kappa$ and
\begin{equation}
 U_\kappa=\kappa^2U^{(2)}
 +O\!\left(|\kappa|^4s^C e^{-8s^{3/2}/3}\right)
\end{equation}
coefficientwise on compact $\kappa$-sets. Write
$u_\kappa=\kappa q+O(\kappa^3)$,
$a_\kappa=\kappa a^{(1)}+O(\kappa^3)$ and
$b_\kappa=1+\kappa^2b^{(2)}+O(\kappa^4)$.

At a simple zero of $P_\kappa$, the calculation of
\eqref{eq:HM-node-row} also applies to complex $u$. This identity and
the second component of the scalar Lax matrix give
\begin{equation}
 U_j=2\left[u_\kappa^2+
 \frac{b_x+a(xu_\kappa-u_\kappa')}{b}\right]_{x=\lambda_j}.
\end{equation}
Since $b(\lambda_j)=1+O_\kappa(\Ai(s)^2/s)$ uniformly in $j$, the
division is valid for sufficiently large $s$. The node formula also
defines $U_\kappa$ at $\kappa=0$: the roots remain simple, and
interpolation gives its coefficients as holomorphic functions of
$\kappa$. At $\kappa=0$ we have $u=a=0$ and $b=1$; hence $U_0=0$.
At order $\kappa^2$, the
right side is a polynomial of degree at most $n-1$. Interpolation at the
$n$ roots gives
\begin{equation}
 U^{(2)}(x)=2q^2+2(b^{(2)})_x
             +2a^{(1)}(xq-q'),\qquad
 [x^{n-1}]U^{(2)}=2a_{n-2}^{(1)}q.
\end{equation}
The leading coefficient \eqref{eq:forced-leading-c} yields
$a_{n-2}^{(1)}=c_{n-2}q\,s^{-(n-1)/2}(1+O(s^{-3/2}))$,
$c_{n-2}=(-1)^{n-1}2^{1-n}$. For fixed $\kappa$, the higher
$\kappa$ terms are exponentially smaller by the same Volterra
estimates, so this is the first exponential coefficient of
$[x^{n-1}]U_\kappa$.

At the Hermite-split roots,
\begin{equation}
 P_\kappa'(\lambda_j)=(-i)^{n-1}2^{-n}
 s^{-(n-1)/4}H_n'(u_j/\sqrt2)\bigl(1+O(s^{-3/4})\bigr).
\end{equation}
The first identity below follows by Lagrange interpolation since
$\deg_x U_\kappa<n$. The second follows from
\eqref{eq:resonance-parametrization}, because
$z+i\mathbf u/\sqrt2=O(s^{-3/4})$, $\varepsilon=s^{-3/4}$ and
$\eta_\kappa$ is exponentially small:
\begin{equation}
 [x^{n-1}]U_\kappa=\sum_{j=1}^n
 \frac{U_\kappa(\lambda_j)}{P_\kappa'(\lambda_j)},\qquad
 U_\kappa(\lambda_j)=s^{1/4}\eta_\kappa
 \bigl(w_j+O(s^{-3/4})\bigr).
\end{equation}
Thus
\begin{equation}
 [x^{n-1}]U_\kappa=
 \eta_\kappa\frac{(-i)^{1-n}}{2n!}s^{n/4}
 \bigl(1+O(s^{-3/4})\bigr),
\end{equation}
where $\sum_jH_n'(u_j/\sqrt2)^{-2}=1/(2^{n+1}n!)$ by the
Gauss--Hermite quadrature formula applied to the constant function.
The Airy asymptotics give
\begin{equation}
 \Ai(s)^2\sim\frac{1}{4\pi}s^{-1/2}e^{-4s^{3/2}/3}.
\end{equation}
Combining these formulas proves
\eqref{eq:scalar-stable-amplitude}. The $\kappa=0$ limit has $U=0$
by the same node identity.
\end{proof}

\begin{proposition}[The polynomial pair on the positive-$s$ tail]
\label{thm:positive-tail-inverse}
Let $n\ge3$. Consider a pair of polynomials $P(x,s),V(x,s)$ with
differentiable coefficients for all sufficiently large positive $s$,
where $P$ is monic of degree $n$ and $\deg_x V<n$. We impose the
polynomial equations at the physical coupling $\rho=1/n$, namely:
\begin{itemize}
\item the evolution equations \eqref{eq:P-flow}--\eqref{eq:V-flow},
with $T$ given by \eqref{eq:cyclic-T} and $\mathcal J$ polynomial in $x$;
\item the resonance condition that $W$ in \eqref{eq:cyclic-W} have
remainder independent of $x$ upon division by $P$, equivalently
\eqref{eq:resonance-node} for simple zeros.
\end{itemize}
We do not assume that the pair comes from an RH problem or prescribe
the value of the remainder. Suppose that the zeros of $P$ are simple
and can be labeled so that, as $s\to+\infty$,
\begin{equation}\label{eq:inverse-cluster}
 \lambda_j=\sqrt{s}-\frac{i u_j}{\sqrt2}s^{-1/4}+O(s^{-1}),\qquad
 \lambda_j'=\frac1{2\sqrt{s}}+O(s^{-5/4}).
\end{equation}
Then $(P,V)=(P_\kappa,V_\kappa)$ for all sufficiently large $s$
and some $\kappa\in\mathbb C$, with the analytic limit understood
at $\kappa=0$. More precisely, let $\eta_{P,V}=w^Tv/(w^Tw)$ be
the coordinate \eqref{eq:eta-kappa} computed with the node values
\eqref{eq:node-scaling} of the given pair, and let $\eta_1$ be the
coordinate for the positive Hastings--McLeod solution. Then
$\kappa^2$ is uniquely determined by
\begin{equation}\label{eq:RH-scalar-amplitude}
 \kappa^2=\lim_{s\to+\infty}\frac{\eta_{P,V}(s)}{\eta_1(s)}.
\end{equation}
\end{proposition}
\begin{proof}
Write $\eta=\eta_{P,V}$. The asymptotics \eqref{eq:inverse-cluster}
and the first equation of \eqref{eq:exact-nodes}
give $z_j\to-i u_j/\sqrt2$ and $U_j=O(s^{-1/2})$, so $v_j=O(s^{-3/4})$.
The implicit-function argument in Proposition~\ref{prop:tail-resonant-chart}
applied to \eqref{eq:scaled-resonance-exact} gives
$v=\eta\mathcal W(z,\eta,\varepsilon)$ with
$\mathcal W(-i\mathbf u/\sqrt2,0,0)=w$ and $w^T\mathcal W=w^Tw$.
The exact $v$ equation therefore has the form
\begin{equation}
 \dot\eta=(-2+a(z,\eta,\varepsilon))\eta,\qquad
 a=O(\|z+i\mathbf u/\sqrt2\|+|\eta|+\varepsilon).
\end{equation}
Indeed, let $L(z)$ be the matrix with diagonal entries
$\sum_{\ell\ne j}(z_j-z_\ell)^{-2}$ and off-diagonal entries
$-(z_j-z_\ell)^{-2}$. Applying $w^T/(w^Tw)$ to the second equation in
\eqref{eq:scaled-exact-nodes} gives
\begin{equation}
 a=2+\frac{w^T\bigl[-2I_n+2L(z)-2\varepsilon\diag(z_1,\ldots,z_n)
                   -\frac n4\varepsilon^2 I_n\bigr]
                   \mathcal W(z,\eta,\varepsilon)}{n\,w^Tw}.
\end{equation}
Here $L(-i\mathbf u/\sqrt2)=-S$ and $Sw=(n-1)w$, so
$a(-i\mathbf u/\sqrt2,0,0)=0$.
The analyticity of the chart gives a local Lipschitz bound for $a$.
The linearization of the $z$ equation at $(-i\mathbf u/\sqrt2,0,0)$ is
$2(I+S)/n$, with positive eigenvalues $2k/n$, $1\le k\le n$.

Let $z^0$ be the $\kappa=0$ limiting scalar solution. It has
$\eta^0=0$ and $z^0\to-i\mathbf u/\sqrt2$. For any solution approaching the same
cluster, either $\eta\equiv0$ or, for every fixed $\alpha<2$,
$|\eta(\tau)|\le C_\alpha e^{-\alpha\tau}$ on a sufficiently
distant tail. The difference $Z=z-z^0$ satisfies
$\dot Z=(2(I+S)/n+o(1))Z+O(\eta)$. Since $Z\to0$, its backward
variation-of-constants formula and the positive limiting eigenvalues
give
\begin{equation}
 |Z(\tau)|\le C\int_\tau^\infty
 e^{-(v-\tau)/n}|\eta(v)|\,dv=O(e^{-\alpha\tau}).
\end{equation}
In particular, $\eta\equiv0$ implies
$z=z^0$.

For two solutions tending to the cluster with
$\eta^{(1)},\eta^{(2)}\not\equiv0$, the backward
evolution for the $z$ equation gives
\begin{equation}
 |z^{(1)}(\tau)-z^{(2)}(\tau)|
 \le C\int_\tau^\infty e^{-(v-\tau)/n}
       |\eta^{(1)}(v)-\eta^{(2)}(v)|\,dv.
\end{equation}
The coefficient of $z^{(1)}-z^{(2)}$ is
$2(I+S)/n+E(\tau)$, with $\|E(\tau)\|\to0$. Since $S$ is real
symmetric and nonnegative, the Hermitian part of this coefficient is
bounded below by $I_n/n$ for sufficiently large $\tau$. The backward
propagator is therefore bounded by $e^{-(v-\tau)/n}$, which gives the
estimate.
For either solution, $\eta$ cannot vanish at a finite $\tau$.
The estimates for $z-z^0$ and the local Lipschitz continuity of $a$ give
\begin{equation}
 |a(z^{(1)},\eta^{(1)},\varepsilon)
  -a(z^{(2)},\eta^{(2)},\varepsilon)|
 \le C_\alpha e^{-\alpha\tau},\qquad 0<\alpha<2.
\end{equation}
Writing $a_j=a(z^{(j)},\eta^{(j)},\varepsilon)$, we have
\begin{equation}
 \frac{d}{d\tau}\left(\frac{\eta^{(1)}}{\eta^{(2)}}\right)
 =\frac{\eta^{(1)}}{\eta^{(2)}}(a_1-a_2).
\end{equation}
Since $a_1-a_2$ is integrable, the ratio tends to a finite nonzero limit.
If the limit is $1$, put
$\delta=\eta^{(1)}/\eta^{(2)}-1$. The displayed estimate and
the bound $|\eta^{(2)}(\tau)|\le C e^{-\alpha\tau}$ give
\begin{equation}
 |z^{(1)}(\tau)-z^{(2)}(\tau)|
 \le C e^{-\alpha\tau}
       \|\delta\|_{L^\infty[\tau,\infty)}.
\end{equation}
For large $\tau$, $|\delta|\le1$. The local Lipschitz bound for $a$
and the equation for the ratio give
\begin{equation}
 |\dot\delta(\tau)|\le C e^{-\alpha\tau}
       \|\delta\|_{L^\infty[\tau,\infty)}.
\end{equation}
Integration of $\dot\delta$ from infinity gives
\begin{equation}
 \|\delta\|_{L^\infty[\tau_0,\infty)}
 \le C e^{-\alpha\tau_0}\|\delta\|_{L^\infty[\tau_0,\infty)}.
\end{equation}
For large $\tau_0$, this gives $\delta=0$, and hence $z^{(1)}=z^{(2)}$.
The $O(\varepsilon)=O(\tau^{-1/2})$ terms are common to both solutions
and cancel in the logarithmic-derivative difference.

Proposition~\ref{prop:scalar-stable-amplitude} gives
$\eta_\kappa/\eta_1\to\kappa^2$ for every fixed nonzero complex
$\kappa$. If $\eta\equiv0$ for the given pair, then $v=0$ by
\eqref{eq:resonance-parametrization} and $z=z^0$ as proved above.
Otherwise $\eta/\eta_1$ has a finite nonzero limit. Choose either
square root $\kappa$ of this limit. Then $\eta/\eta_\kappa\to1$,
so the preceding uniqueness argument gives the same $(z,v)$ for
both pairs. In either case the zeros determine the monic $P$,
and interpolation of $V(\lambda_j,s)=s-\lambda_j^2+U_j$ determines
$V$. This proves the assertion and \eqref{eq:RH-scalar-amplitude}.
\end{proof}

\subsection{Selection from the RH asymptotics as $s\to-\infty$}
\label{sec:RH-HM-selection-proof}
We now apply Proposition~\ref{thm:positive-tail-inverse} to
$(P_{\rm RH},V_{\rm RH})$ from RH Problem~\ref{rh:family} at
$\rho=1/n$. Proposition~\ref{prop:cyclic-polynomial-flows} supplies
the evolution equations and the resonance condition, while
\eqref{eq:identification-positive-tail} gives \eqref{eq:inverse-cluster}.
Thus $(P_{\rm RH},V_{\rm RH})=(P_\kappa,V_\kappa)$ for all sufficiently
large positive $s$. In \eqref{eq:RH-scalar-amplitude} the numerator
is now $\eta_{\rm RH}:=\eta_{P_{\rm RH},V_{\rm RH}}$. To determine
$\kappa^2$ we use the asymptotics of the same RH solution as
$s\to-\infty$.

\begin{proposition}[Determination of $\kappa$ from the RH asymptotics]
\label{prop:kappa-selected}
Assume the two differentiated RH clusters
\eqref{eq:identification-positive-tail}--\eqref{eq:identification-negative-tail}
for the same physical RH solution at $\rho=1/n$. The scalar amplitude in
Proposition~\ref{thm:positive-tail-inverse} satisfies $\kappa=\pm1$. The
meromorphic continuation connecting the tails follows from
Lemma~\ref{lem:physical-meromorphic}.
\end{proposition}
\begin{proof}
If $\kappa=0$, the positive-tail equality and meromorphic continuation
give $V_{\rm RH}=V_0=s-x^2$ on the RH trajectory, including its
regular points on the negative tail. At the simple RH zeros on that tail
($s=-r$), \eqref{eq:P-flow} and the particle asymptotics give
\begin{equation}
 V_{\rm RH}(\lambda_j,-r)=
 \frac{\partial_x^2P_{\rm RH}(\lambda_j,-r)}{\partial_x P_{\rm RH}(\lambda_j,-r)}
 -n\lambda_j'=O(r^{1/4}),
 \qquad -r-\lambda_j^2=-r+O(r^{-1/2}).
\end{equation}
This contradicts $V_{\rm RH}=s-x^2$. For $\kappa\ne0$, continue
the scalar Painlev\'e II solution and the finite-dimensional auxiliary
system along paths avoiding the scalar poles, zeros of the Wronskian
leading coefficient and zeros of $\operatorname{Res}_x(a,b)$. The
resultant is nonzero on the initial tail: a common zero of $a$ and $b$
would be a zero of the Wronskian polynomial, whereas
$b(\lambda_j)=1+O(s^C\Ai(s)^2)$ at each of its zeros there. The
resultant therefore has only isolated zeros on each continuation branch.
Moreover, a common zero of $a$ and $b$ is a double zero of the
Wronskian: the first-order terms in $ab_x-ba_x$ cancel. Hence on either
tail, where the RH polynomial has simple zeros, the equality with that
polynomial also rules out common zeros. The scalar $u_\kappa$ is meromorphic by the
Painlev\'e property; its auxiliary coefficients continue analytically
along such paths, branchwise on the universal cover of the scalar-pole
complement. The RH pair $(P_{\rm RH},V_{\rm RH})$ is meromorphic in $s$.
For the chosen $u_\kappa$, write $(P_{\rm sc},V_{\rm sc})=(P_\kappa,V_\kappa)$.
On a scalar-pole-free domain, the coefficients of $P_{\rm sc}=W_h/w_n$
are meromorphic. Where $w_n\operatorname{Res}_x(a,b)\ne0$, the
polynomial gauge in Proposition~\ref{prop:dressing-polynomial} gives
\begin{equation}
 L_{\rm sc}=G_xG^{-1}+GA_0G^{-1}+\vartheta_x I_2,\qquad
 V_{\rm sc}=\bigl[2(L_{\rm sc})_{11}-(x^2-s)\bigr]\bmod P_{\rm sc}.
\end{equation}
The B\'ezout coefficients are rational in the coefficients of $a,b$;
thus the coefficients of $V_{\rm sc}$ are meromorphic. Neither $w_n$ nor the
resultant vanishes identically on a continuation branch, so their zeros
are isolated.
On the universal cover of the complement of the scalar poles and RH
exceptional points, the difference between the two polynomial pairs is
meromorphic and vanishes on the initial tail. The identity theorem
therefore gives equality throughout the connected cover. In particular,
$(P_{\rm sc},V_{\rm sc})=(P_{\rm RH},V_{\rm RH})$ on every
regular branch. Since the singular sets are discrete, regular points
on the negative RH tail satisfy the pair-equality hypothesis of
Lemma~\ref{lem:scalar-node-identities} and
Corollary~\ref{cor:scalar-square-tail}.

The node calculation in Corollary~\ref{cor:scalar-square-tail} does
not require $u_\kappa$ to be real. Consequently, on any sequence of
regular points satisfying $u_\kappa(-r)=O(r^{1/2})$ and
$u_\kappa'(-r)=o(r)$,
\begin{equation}\label{eq:kappa-sequence-square}
 \frac{u_\kappa(-r)^2}{r}\longrightarrow\frac12.
\end{equation}

If $\kappa\notin(-\infty,-1]\cup[1,\infty)$, then $u_\kappa$ has no
real poles by \cite[Theorem~1]{BCI}. The connection formula
\cite[equations~(1.10)--(1.11)]{BCI} applies with
$\kappa^2=1-e^{-2\pi i\beta}$ and $|\Re\beta|<1/2$. Its oscillatory
factor has magnitude $O(r^{3|\Re\beta|/2})$, while its error is
$O(r^{-2+3|\Re\beta|})$. Hence
\begin{equation}
 u_\kappa(-r)=O(r^a),\qquad
 a=-\frac14+\frac32|\Re\beta|<\frac12.
\end{equation}
The error term is of smaller order. On an interval of length
$r^{-1/2}$, the Painlev\'e equation gives
$u_\kappa''=O(r^{a+1})$; Taylor's formula then gives
$u_\kappa'=O(r^{a+1/2})=o(r)$. This contradicts
\eqref{eq:kappa-sequence-square}.

For real $|\kappa|>1$ and each fixed $c>0$, \cite[Theorem~4]{BCI}
gives the following asymptotics uniformly where
$|\cos\widetilde\phi|\ge c$:
\begin{equation}
 u_\kappa(-r)^2=\frac r{\cos^2\widetilde\phi}+O(r^{-1/2}),
 \qquad \widetilde\phi(r)=\frac23r^{3/2}
       +\frac{3\gamma}{2}\log r+\text{constant},
\end{equation}
where $\gamma=\frac1{2\pi}\log(\kappa^2-1)\in\mathbb R$. Choose a
sequence on which $\widetilde\phi$ is an integer multiple of $\pi$,
shifted by $o(r^{-3/4})$ if necessary to
avoid the discrete divisors. On a window of radius $r^{-3/4}$ around
such a point, the phase differs from that integer multiple by
$O(r^{-1/4})$. Thus the displayed asymptotics hold uniformly on the
window and give $u_\kappa=\pm\sqrt r+O(1)$ with constant sign. The
Painlev\'e equation gives $u_\kappa''=O(r^{3/2})$ there. A difference
quotient over a distance $r^{-3/4}$ and Taylor's formula then give
$u_\kappa'=O(r^{3/4})=o(r)$ at the selected point. Thus $u_\kappa^2/r\to1$,
contradicting \eqref{eq:kappa-sequence-square}. Only
$\kappa=\pm1$ remain.
\end{proof}

\begin{proposition}[Identification of the polynomial pair on the RH tail]\label{prop:RH-HM-selection}
Let $n\ge3$ and $\rho=1/n$. Choose the positive Hastings--McLeod
solution of Painlev\'e II and the auxiliary solution characterized by
\eqref{eq:forced-class}. After the scalar sign gauge, the resulting
polynomial pair and the physical RH pair satisfy
$(P_{\rm sc},V_{\rm sc})=(P_{\rm RH},V_{\rm RH})$ on a sufficiently
large positive-$s$ tail.
\end{proposition}
\begin{proof}
The differentiated RH asymptotics in
Theorem~\ref{thm:physical-asymptotics} permit the inverse construction
of Proposition~\ref{thm:positive-tail-inverse}, which gives the pair
$(P_\kappa,V_\kappa)$ constructed from $u_\kappa$ and the normalized
auxiliary solution. By Proposition~\ref{prop:kappa-selected},
$\kappa=\pm1$. The sign change
$(u,a,b,\chi_1,\chi_2)\mapsto(-u,-a,b,-\chi_1,\chi_2)$ preserves the
equations and normalization and changes the signs of both $W_h$
and $w_n$. Hence $P_{\rm sc}=W_h/w_n$ is unchanged, as is $V_{\rm sc}$
by the interpolation formula in the proof of
Proposition~\ref{prop:dressing-polynomial}. We may therefore take
$\kappa=1$, giving the asserted equality on the tail.
\end{proof}

\subsection{Identification with the Bloemendal--Vir\'ag solution}
We establish the boundary conditions for the function constructed from
the Hastings--McLeod solution and the auxiliary solution of
Proposition~\ref{prop:forced-branch}. Proposition~\ref{prop:RH-HM-selection} identifies
$(P_{\rm sc},V_{\rm sc})$ with $(P_{\rm RH},V_{\rm RH})$ on the
positive-$s$ tail. When using this equality there, we write $(P,V)$
for the common pair; away from it, a subscript specifies the construction
unless continuation of the stated identity has been justified.

\begin{proposition}[Bounds and spatial limits for $f$]\label{prop:HM-finite-strips}
Let $n\ge2$ and let $u$ be the positive Hastings--McLeod solution.
Let $\chi=(\chi_1,\chi_2)^T$ be the right-normalized solution column
of the Lax pair \eqref{eq:sec52-pii-lax} for this $u$, as defined in
Section~\ref{sec:scalar-pii-aux}. Thus, for fixed $s$,
$e^{\vartheta(x,s)}\chi(x,s)\to(0,1)^T$ as $x\to+\infty$.
Form $a,b$ by \eqref{eq:sec52-ab} from the auxiliary solution of
Proposition~\ref{prop:forced-branch} continued to $\mathbb R$, and set
$\gamma(s)=F_2(s)^{1/n}$ as in Section~\ref{sec:HM-auxiliary-selection}.
With these choices, \eqref{eq:aux-wave-f} specializes to
\begin{equation}\label{eq:physical-scalar-f}
 f(x,s)=\gamma(s)e^{x^3/6-sx/2}\bigl(a(x,s)\chi_1(x,s)
 +b(x,s)\chi_2(x,s)\bigr).
\end{equation}
Then $f$ is real and smooth on $\mathbb R^2$, is uniformly bounded in
$x$ on every finite $s$-strip, and
\begin{equation}
 \lim_{x\to-\infty}f(x,s)=0
\end{equation}
uniformly on each such strip. Its right spatial limit is
\eqref{eq:uphi-limit}, uniformly on compact $s$-sets.
\end{proposition}
\begin{proof}
Set $\vartheta=x^3/6-sx/2$. For $s$ in a compact subset of $\mathbb R$,
the solution column $\chi$ satisfies
\begin{equation}\label{eq:HM-column-limits}
 \chi(x,s)=e^{-\vartheta}\bigl(e_2+O(x^{-1})\bigr),\quad x\to+\infty,
 \qquad
 \chi(x,s)=-e^{\vartheta}\bigl(e_1+O(x^{-1})\bigr),\quad x\to-\infty.
\end{equation}
Put $\phi=e^\vartheta\chi_1$ and $\psi=e^\vartheta\chi_2$.
The second asymptotic follows from the reflection formula
\cite[(5.4)]{BV}:
$\chi_1(x,s)=-e^\vartheta\psi(-x,s)$ and
$\chi_2(x,s)=-e^\vartheta\phi(-x,s)$. For $s$ in a compact set $K$,
the $\beta=2$ probability bound in \cite{BV} gives $|\psi|\le C_K$.
The first spatial equation, integrated backwards from $+\infty$,
then gives $\phi(y,s)=O_K(y^{-1})$ as $y\to+\infty$. The
right-normalized expansion and its derivatives are uniform on $K$ by
the same integral equation. Reflection gives uniformity at $-\infty$.
At $+\infty$, the recursion defining $b_j$ cancels the polynomial
part of $a\chi_1/\chi_2$ and leaves \eqref{eq:uphi-limit}. At $-\infty$, the displayed asymptotics give
\begin{equation}
 f(x,s)=O_K\!\left((1+|x|)^{n-2}
 e^{x^3/3-sx}\right),\qquad s\in K,
\end{equation}
for every compact $K\subset\mathbb R$. Thus the left limit is zero,
uniformly for $s\in K$. The scalar Lax pair and the auxiliary system
have real coefficients and real normalizations, so $f$ is real and
smooth on $\mathbb R^2$. The two spatial limits give the bound on each
finite $s$-strip.
\end{proof}

\begin{proposition}[The Bloemendal--Vir\'ag solution and $F_{2n}$]
\label{prop:hm-physical-all-n}
Let $n\ge2$ and let $f$ be the function defined by
\eqref{eq:physical-scalar-f} in Proposition~\ref{prop:HM-finite-strips}.
Then $G(X,T)=f(n^{1/3}X,n^{2/3}T)$ is the nonexplosion probability
of the Bloemendal--Vir\'ag diffusion with $\beta=2n$. In particular,
\begin{equation}
 F_{2n}(n^{-2/3}s)=\gamma(s)\left(b_0(s)-\sum_{k=1}^{n-2}a_k(s)r_k(s)\right).
\end{equation}
\end{proposition}
\begin{proof}
By Proposition~\ref{prop:scalar-forward}, $f$ satisfies
\eqref{eq:scaled-BV}. Its smoothness, finite-strip bound and spatial
limits follow from Proposition~\ref{prop:HM-finite-strips}. We prove
that $f$ is uniformly bounded as $s\to+\infty$ and tends to $1$
uniformly for $x\ge0$. Put
\begin{equation}
 \vartheta=x^3/6-sx/2,\quad
 \phi=e^\vartheta\chi_1,\quad \psi=e^\vartheta\chi_2,\quad
 \gamma_1=\exp\left(\int_s^\infty\Omega(v)\,dv\right).
\end{equation}
By \cite[Theorem~1.9 and Fact~5.2]{BV}, $\gamma_1\psi$ is the
two-variable nonexplosion probability for $\beta=2$. The Lax-pair
functions in \cite{BV} are $(\psi,-\phi)$ with the same variables and
normalization at $x=+\infty$. The identities
$\Omega'=u^2$ and $\Omega(+\infty)=0$ give
\begin{equation}
 \gamma_1=\exp\left(-\int_s^\infty(v-s)u(v)^2\,dv\right)=F_2(s).
\end{equation}
For sufficiently large $s$, $0<\psi\le C$ on $\mathbb R$ and
\begin{equation}\label{eq:hm-b2-future}
 \sup_{x\ge0}|\psi(x,s)-1|\longrightarrow0.
\end{equation}
To prove the limit, \cite[(1.16)]{BV} gives
$\psi(0,s)=\exp(-\int_s^\infty u(v)\,dv)\to1$. The nonexplosion
probability is increasing in the starting point, so for $x\ge0$,
$\psi(x,s)\ge\psi(0,s)$. The probability bound also gives
$\psi(x,s)\le\gamma_1(s)^{-1}\to1$, proving
\eqref{eq:hm-b2-future}.

The scalar system gives
\begin{equation}\label{eq:hm-wave-components}
 \phi_x=(x^2-s-u^2)\phi+(xu-u')\psi,\qquad
 \psi_x=(xu+u')\phi+u^2\psi.
\end{equation}
The bounds for the auxiliary coefficients and the recursion for $r_j$
give, with $m=n-2$,
\begin{equation}\label{eq:hm-coefficient-bounds}
 \frac{|a(x,s)|}{u(s)}\le C s^{-1/2}
       \left(1+\frac{|x|}{\sqrt s}\right)^m,\qquad
 |b(x,s)-1|\le C\frac{u(s)^2}{s}
       \left(1+\frac{|x|}{\sqrt s}\right)^m.
\end{equation}

For $x\ge2\sqrt s$, the first equation in
\eqref{eq:hm-wave-components}, integrated backwards from infinity,
gives $|\phi|\le Cu/x$. Since $\psi\ge c>0$ there for large $s$, the
ratio $R=\phi/\psi$ satisfies
\begin{equation}
 R'=(x^2-s-2u^2)R+xu-u'-(xu+u')R^2.
\end{equation}
Set $R_m=-\sum_{j=1}^m r_jx^{-j}$. Substitution and the recursion for
$r_j$ give a residual bounded by $Cu s^{m/2}x^{1-m}$ on this interval;
for $m=0$ take $R_0=0$. The equation for $R-R_m$ has a coefficient at
least $x^2/2$. Its backward integral equation therefore gives
\begin{equation}\label{eq:hm-riccati-uniform}
 R(x,s)=-\sum_{j=1}^m\frac{r_j(s)}{x^j}
 +O\left(\frac{u(s)s^{m/2}}{x^{m+1}}\right),\qquad x\ge2\sqrt s.
\end{equation}
With $b_j=\sum_{k=j+1}^m a_kr_{k-j}$, the nonnegative powers of $x$
cancel and
\begin{equation}
 aR+b=b_0-\sum_{k=1}^m a_kr_k+O(u^2/s),\qquad x\ge2\sqrt s.
\end{equation}
These bounds, $\gamma\to1$, and \eqref{eq:hm-b2-future} give
$f\to1$ uniformly on this interval.

On $0\le x\le2\sqrt s$, integrate the first equation in
\eqref{eq:hm-wave-components} backwards from $2\sqrt s$. Since
\begin{equation}
 \max_{0\le x\le y\le2\sqrt s}
 \left[\frac{x^3-y^3}{3}-s(x-y)\right]
 =\frac23s^{3/2},
\end{equation}
the preceding bound at $x=2\sqrt{s}$ and $|u'|\le C\sqrt s\,u$ give
$|\phi|\le C u s e^{2s^{3/2}/3}$. In view of
\eqref{eq:hm-coefficient-bounds} and the Airy decay of $u$,
$\sup_{0\le x\le2\sqrt s}|a\phi|\to0$ and $\sup|b-1|\to0$.
Together with \eqref{eq:hm-b2-future} this proves
\begin{equation}\label{eq:hm-positive-future}
 \sup_{x\ge0}|f(x,s)-1|\longrightarrow0.
\end{equation}

For $x\le0$, the reflection formula \cite[(5.4)]{BV} gives
\begin{equation}
 \phi(x,s)=-e^{x^3/3-sx}\psi(-x,s),\qquad
 \psi(x,s)=-e^{x^3/3-sx}\phi(-x,s).
\end{equation}
On $-2\sqrt{s}\le x\le0$, its exponential is at most
$e^{2s^{3/2}/3}$. Since $\psi$ is bounded and $u(s)$ has Airy decay,
\eqref{eq:hm-coefficient-bounds} gives
\begin{equation}
 \sup_{-2\sqrt{s}\le x\le0}|a(x,s)\phi(x,s)|=O(s^{-3/4}),
 \qquad \sup_{-2\sqrt{s}\le x\le0}|b(x,s)\psi(x,s)|\le C.
\end{equation}
For $x=-y\le-2\sqrt{s}$, we have
$x^3/3-sx\le-y^3/12$. Together with $|\phi(y,s)|\le Cu/y$ and the
boundedness of $\psi(y,s)$, the same coefficient bounds show that
both $a\phi$ and $b\psi$ are uniformly bounded on this region. Hence
\begin{equation}\label{eq:hm-negative-future}
 \sup_{x\le0}|f(x,s)|\le C,\qquad s\ge S.
\end{equation}

Rescaling gives
$G_T+n^{-1}G_{XX}+(T-X^2)G_X=0$. Apply It\^o's formula to $G$ along
$d p_\nu=\sqrt{2/n}\,dB_\nu+(\nu-p_\nu^2)d\nu$, stopped at $\pm M$,
at a fixed future time, and at the first explosion to $-\infty$. The
finite-strip bound and left spatial limit control the boundary at
$-M$. On a fixed interval $[T_0,T_1]$, the diffusion satisfies before
explosion
\begin{equation}
 p_v\le p_{T_0}+\max(T_1,0)(T_1-T_0)
       +\sqrt{2/n}\,(B_v-B_{T_0}).
\end{equation}
Thus the probability of hitting $+M$ before $T_1$ tends to zero, and
we may let $M\to\infty$. By \eqref{eq:hm-negative-future} and
\eqref{eq:hm-positive-future}, we may then let the future time tend to
infinity. On nonexplosion paths $p_\nu/\sqrt\nu\to1$ by
\cite[Theorem~1.7]{BV}; on explosion paths the killed contribution
vanishes. Dominated convergence gives the nonexplosion probability $G$.
Taking its right spatial limit gives the formula for $F_{2n}$.

\end{proof}

\begin{proposition}[Nonvanishing of the leading auxiliary coefficient]\label{prop:leading-nonvanishing}
For the normalized auxiliary solution of
Proposition~\ref{prop:forced-branch},
\begin{equation}
 (-1)^{n-1}a_{n-2}(s)>0,\qquad s\in\mathbb R,\quad n\ge2.
\end{equation}
Consequently its leading Wronskian coefficient $w_n$ is nonzero for
all real $s$.
\end{proposition}
\begin{proof}
Put $m=n-2$ and $g=x^3/3-sx$. Substituting the asymptotics of $\chi$
as $x\to-\infty$ from \eqref{eq:HM-column-limits} into
\eqref{eq:physical-scalar-f} gives, uniformly on compact $s$-intervals,
\begin{equation}
 f(x,s)=\left[(-1)^{m+1}\gamma(s)a_m(s)(-x)^m
       +O\bigl(|x|^{m-1}\bigr)\right]e^{g},\qquad x\to-\infty.
\end{equation}
By \eqref{eq:forced-coefficients} and \eqref{eq:forced-leading-c}, the
coefficient of $(-x)^m$ is positive for sufficiently large $S$. Fix
$s_0<S$. The nonexplosion probability $f$ is strictly positive at every
finite $(x,s)$: the diffusion has positive probability to reach any
prescribed finite future neighborhood and then avoid explosion.

For $x<0$ and $s\in[s_0,S]$, set
\begin{equation}
 h(x,s)=c_0 e^{\delta(s-S)}(-x)^m e^{x^3/3-sx},
 \qquad c_0,\delta>0.
\end{equation}
Direct differentiation gives
\begin{equation}
 \frac{\bigl(n\partial_s+\partial_x^2+(s-x^2)\partial_x\bigr)h}{h}
 =n\delta-\frac{ms}{x}+\frac{m(m-1)}{x^2}.
\end{equation}
This is positive for $x<-M$, uniformly for $s\in[s_0,S]$, when $M$ is
sufficiently large. Taking $c_0$ sufficiently small gives $h(x,S)\le f(x,S)$ for
$x\le-M$ and $h(-M,s)\le f(-M,s)$ for $s_0\le s\le S$.
On $-N<x<-M$, the backward parabolic comparison principle and $f\ge0$
give $h-f\le\sup_{s_0\le s\le S}h(-N,s)$. The latter tends to zero as
$N\to\infty$. Hence $f\ge h$ on the half-strip. Letting $x\to-\infty$
at $s=s_0$ gives
$(-1)^{m+1}\gamma(s_0)a_m(s_0)\ge c_0e^{\delta(s_0-S)}>0$.
The stated sign follows because $s_0$ is arbitrary and $\gamma>0$.
Since $w_n=-a_m F_{2n}(n^{-2/3}s)/\gamma$ and $F_{2n}>0$, we also
have $w_n\ne0$ on $\mathbb R$.
\end{proof}

\begin{lemma}[Normalization from the scalar tail]\label{lem:scalar-tail-normalization}
For the physical RH solution on a sufficiently large positive-$s$
tail, the Hamiltonian density satisfies
\begin{equation}
 H(t)-\frac n8t^2+\frac12\tr q(t)
 =\frac{d}{dt}\log\!\left[\gamma(s)
 \left(b_0(s)-\sum_{k=1}^{n-2}a_k(s)r_k(s)\right)\right],
 \qquad s=-n(2n)^{-1/3}t,
\end{equation}
and is integrable as $t\to-\infty$. The spatial limit $f_0$ inside
the logarithm is uniquely determined by this differential identity
and the normalization $f_0(s)\to1$ as $s\to+\infty$.
\end{lemma}
\begin{proof}
By Proposition~\ref{prop:RH-HM-selection}, the RH polynomial pair agrees
with the polynomial pair from the positive Hastings--McLeod solution on a positive-$s$ tail.
The Hamiltonian and trace asymptotics at $\rho=1/n$ also give
\begin{equation}\label{eq:physical-density-decay}
 H(t)-\frac n8t^2+\frac12\operatorname{tr}q(t)
 =O(|t|^{-7/4}),\qquad t\to-\infty,
\end{equation}
since both the $\sqrt{|t|}$ and $|t|^{-1}$ terms cancel. Thus the
integrand is integrable at $-\infty$. Write
$P=x^n-e_1x^{n-1}+\cdots$ and let $f_0$ be the scalar spatial limit in
\eqref{eq:uphi-limit}. Comparing the remainders modulo $P$ in
\eqref{eq:sc-determinant} and \eqref{eq:residue-polynomial} gives
$c_{\rm sc}=c=(s^2-4c_nH)/(2n)$. By
Proposition~\ref{prop:dressing-polynomial}, the function $f$ in
\eqref{eq:physical-scalar-f} is the first component of a solution
$(f,g)^T$ of the polynomial Lax pair \eqref{eq:polynomial-pair}.
Substituting $g=(f_x-(x^2-s+V)f/2)/P$ into the first time equation
and using \eqref{eq:P-flow} gives
\begin{equation}
 f_s=-\frac{P_x}{nP}f_x+hf,\qquad
 2nh=-nx+nc+(x^2-s)\frac{P_x}{P}
 +\frac{P_{xx}}{P}+n\frac{P_s}{P}.
\end{equation}
In the expansion of \eqref{eq:physical-scalar-f} at $x\to+\infty$,
the positive powers of $x$ cancel by \eqref{eq:sec52-ab}. To expand
$f_x$ and $f_s$, first use \eqref{eq:sec52-pii-lax} to eliminate the
derivatives of $\chi$ and then substitute its right-normalized
expansion. Since the formal column satisfies both equations, the
resulting coefficients agree with those obtained by termwise
differentiation. Using also $P_x/P=n/x+e_1/x^2+O(x^{-3})$, we obtain
\begin{equation}
 f=f_0+O(x^{-1}),\qquad f_x=O(x^{-2}),\qquad
 f_s=f_0'+O(x^{-1}),\qquad
 h=\frac c2+\frac{e_1}{2n}+O(x^{-1}).
\end{equation}
Taking the limit in the time equation gives
\begin{equation}
 \frac{f_0'}{f_0}=\frac c2+\frac{e_1}{2n}.
\end{equation}
Substituting the expression for $c$ and using $e_1=-c_n\tr q$,
$ds/dt=-n/c_n$ and $c_n^3=2n$ gives the stated logarithmic derivative.
By Proposition~\ref{prop:forced-branch}, $f_0\to1$ as $s\to+\infty$,
which fixes its normalization.
\end{proof}

\begin{proposition}[RH solvability and a differential identity for $F_{2n}$]
\label{prop:RH-differential-identity}
Let $n\ge3$ and $\rho=1/n$. The scalar solution selected by the RH
polynomial pair is the Hastings--McLeod solution up to the sign gauge,
and RH Problem~\ref{rh:family} is solvable for every $t\in\mathbb R$.
Moreover,
\begin{equation}\label{eq:conditional-RH-identification}
 \frac{d}{dt}\log F_{2n}(-2^{-1/3}t)
 =H(t)-\frac n8t^2+\frac12\tr q(t),\qquad t\in\mathbb R.
\end{equation}
\end{proposition}
\begin{proof}
By Proposition~\ref{prop:RH-HM-selection}, the RH polynomial pair agrees
on the positive-$s$ tail with the pair constructed from the positive
Hastings--McLeod solution and the normalized auxiliary solution. Write
$P_{\rm sc}(x,s)=x^n-e_1(s)x^{n-1}+\cdots$ and define the scalar
spatial limit independently of the RH problem by
\begin{equation}
 F_{\rm sc}(s)=\gamma(s)\left(b_0(s)-\sum_{k=1}^{n-2}a_k(s)r_k(s)\right).
\end{equation}
The leading Wronskian coefficient is nonzero on $\mathbb R$ by
Proposition~\ref{prop:leading-nonvanishing}; hence $e_1$ is real
analytic there. By Proposition~\ref{prop:hm-physical-all-n},
$F_{\rm sc}(s)=F_{2n}(n^{-2/3}s)$. This quantity is strictly positive:
the diffusion can reach a sufficiently large positive point without
exploding and then avoid explosion with positive probability. The scalar
coefficients therefore extend holomorphically near each real $s$, and
$F_{\rm sc}$ is nonzero in a sufficiently small such neighborhood.

On the tail, equality of the polynomial pairs and
Lemma~\ref{lem:physical-meromorphic} give the meromorphic identity
\begin{equation}
 Q(t)=\tr q(t)=-(2n)^{-1/3}
 e_1\bigl(-n(2n)^{-1/3}t\bigr).
\end{equation}
Hence $Q$ extends holomorphically near every real $t$. Also, by
Lemma~\ref{lem:scalar-tail-normalization}, on the same tail
\begin{equation}
 H(t)=\frac{d}{dt}\log F_{\rm sc}\!\left(-n(2n)^{-1/3}t\right)
       -\frac12Q(t)+\frac n8t^2.
\end{equation}
The identity theorem continues this equality on the connected
neighborhood of the real axis, away from the RH exceptional points.
Thus $H$ also extends holomorphically near every real $t$. By
Proposition~\ref{prop:tau-divisor}, the RH problem is solvable for every
real $t$. Since $F_{\rm sc}(s)=F_{2n}(n^{-2/3}s)$ on $\mathbb R$,
equation~\eqref{eq:conditional-RH-identification} follows.
\end{proof}

\begin{proof}[Proof of Theorem~\ref{thm:structure}]
Proposition~\ref{prop:RH-differential-identity} gives solvability of
RH Problem~\ref{rh:family} for $\rho=1/n$ and every real $t$.
The jumps have determinant one, so $\det\Psi$ extends to an entire
function by the condition at zero and tends to one at infinity.
Thus $\det\Psi\equiv1$. For any two solutions, the quotient
$\Psi_1\Psi_2^{-1}$ is entire and tends to $I_{2n}$ at infinity.
Liouville's theorem gives uniqueness. The particle and Hamiltonian
asymptotics follow from Theorem~\ref{thm:physical-asymptotics} at $\rho=1/n$.

As shown in the proof of Proposition~\ref{prop:RH-differential-identity},
$H$ and $\tr q$ extend holomorphically near every real $t$.
Hence the density in \eqref{eq:conditional-RH-identification} is
real analytic, and \eqref{eq:physical-density-decay} implies its
absolute integrability on $(-\infty,b]$ for every real $b$.
Integrating \eqref{eq:conditional-RH-identification} from $-\infty$
to $t$ and using $F_{2n}(-2^{-1/3}t)\to1$ as $t\to-\infty$
gives \eqref{eq:conditional-physical}.
\end{proof}

\appendix
\section{Local parametrix models}\label{app:local-models}
We recall the local parametrices used in Section~\ref{sec:steepest}.

\subsection{Airy parametrix}\label{app:airy-model}
Let $\Ai$ be the Airy function \cite[Chapter~9]{DLMF}, and let
$\omega=e^{2\pi i/3}$. Define
\begin{equation}\label{eq:app-airy-model}
 \Phi^{(\mathrm{Ai})}(z)=\sqrt{2\pi}
 \begin{cases}
 \begin{pmatrix}
 \Ai(z)&\Ai(\omega z)\\
 \Ai'(z)&\omega\Ai'(\omega z)
 \end{pmatrix}\begin{pmatrix}1&0\\0&e^{i\pi/6}\end{pmatrix},
 &-\pi/3<\arg z<0,\\[2mm]
 \begin{pmatrix}
 \Ai(z)&\Ai(\omega^2z)\\
 \Ai'(z)&\omega^2\Ai'(\omega^2z)
 \end{pmatrix}\begin{pmatrix}1&0\\0&e^{-i\pi/6}\end{pmatrix},
 &0<\arg z<2\pi/3,\\[2mm]
 \begin{pmatrix}
 \Ai(\omega z)&\Ai(\omega^2z)\\
 \omega\Ai'(\omega z)&\omega^2\Ai'(\omega^2z)
 \end{pmatrix}\begin{pmatrix}e^{-i\pi/3}&0\\0&e^{-i\pi/6}\end{pmatrix},
 &2\pi/3<\arg z<4\pi/3,\\[2mm]
 \begin{pmatrix}
 \Ai(\omega z)&\Ai(z)\\
 \omega\Ai'(\omega z)&\Ai'(z)
 \end{pmatrix}\begin{pmatrix}e^{-i\pi/3}&0\\0&e^{-i\pi/2}\end{pmatrix},
 &4\pi/3<\arg z<5\pi/3.
 \end{cases}
\end{equation}
The matrix $\Phi^{(\mathrm{Ai})}$ satisfies the following RH problem;
cf.\ \cite{DeiftRH,DKMVZ,IP}.
\begin{rhproblem}
\begin{enumerate}
\item $\Phi^{(\mathrm{Ai})}$ is analytic in $\mathbb C\setminus\bigcup_{k=1}^4\Sigma_k$,
where $\Sigma_k$ is oriented away from the origin and has argument
$-\pi/3,0,2\pi/3,4\pi/3$ for $k=1,2,3,4$, respectively; see
Figure~\ref{fig:app-airy-contour}.
\item The boundary values satisfy
\begin{equation}
 \Phi^{(\mathrm{Ai})}_+(z)=\Phi^{(\mathrm{Ai})}_-(z)J_k,\qquad z\in\Sigma_k,\quad k=1,2,3,4,
\end{equation}
where
\begin{equation}\label{eq:app-airy-jumps}
 J_1=\begin{pmatrix}0&i\\i&0\end{pmatrix},\quad
 J_2=\begin{pmatrix}1&-i\\0&1\end{pmatrix},\quad
 J_3=\begin{pmatrix}1&0\\-i&1\end{pmatrix},\quad
 J_4=\begin{pmatrix}1&-i\\0&1\end{pmatrix}.
\end{equation}
\item As $z\to\infty$,
\begin{equation}\label{eq:app-airy-asymptotic}
 \Phi^{(\mathrm{Ai})}(z)=\frac1{\sqrt2}z^{-\sigma_3/4}
 \begin{pmatrix}1&1\\-1&1\end{pmatrix}
 \left(I_2+O(z^{-3/2})\right)e^{-\frac23z^{3/2}\sigma_3},
\end{equation}
where the powers use $-\pi/3<\arg z<5\pi/3$.
\item $\Phi^{(\mathrm{Ai})}$ is bounded as $z\to0$.
\end{enumerate}
\end{rhproblem}
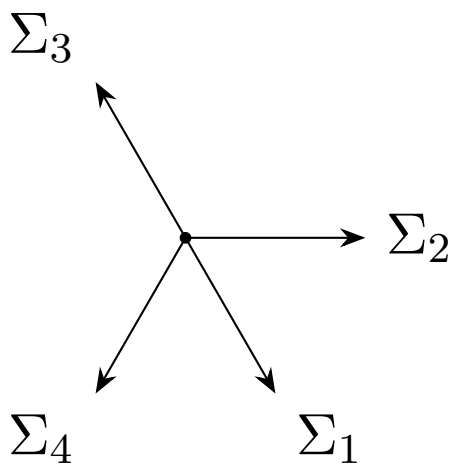
\begin{figure}[htbp]
\centering
\begin{tikzpicture}[>=Stealth,scale=0.85]
 \draw[->] (0,0)--(-60:1.4) node[below right] {$\Sigma_1$};
 \draw[->] (0,0)--(0:1.4) node[right] {$\Sigma_2$};
 \draw[->] (0,0)--(120:1.4) node[above left] {$\Sigma_3$};
 \draw[->] (0,0)--(240:1.4) node[below left] {$\Sigma_4$};
 \fill (0,0) circle (1.3pt);
\end{tikzpicture}
\caption{Jump contour for the Airy parametrix.}
\label{fig:app-airy-contour}
\end{figure}

\subsection{Modified Bessel parametrix}\label{app:bessel-model}
\begin{figure}[htbp]
\centering
\begin{tikzpicture}[>=Stealth,scale=0.85]
 \draw[->] (0,0)--(1.4,0) node[right] {$\Sigma_1$};
 \draw[->] (0,0)--(-1.4,0) node[left] {$\Sigma_2$};
 \fill (0,0) circle (1.3pt);
\end{tikzpicture}
\caption{Jump contour for the modified Bessel parametrix.}
\label{fig:app-bessel-contour}
\end{figure}
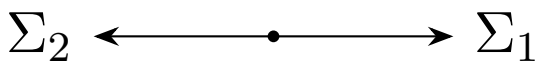

Let $\nu=1-1/n$ and let $K_\nu$ be the modified Bessel function of the
second kind \cite[Chapter~10]{DLMF}. For $-\pi<\arg z<\pi$, define
\begin{equation}\label{eq:app-bessel-model}
 \begin{aligned}
 \Phi^{(\mathrm B)}_\nu(z)={}&\frac{e^{3\pi i/4}\sqrt z}{\sqrt{2\pi}}
 e^{-i\pi\sigma_3/4}\begin{pmatrix}1&1\\-1&1\end{pmatrix}
 \begin{pmatrix}1&0\\\nu/z&1\end{pmatrix}\\[1mm]
 &{}\times\begin{cases}
 \begin{pmatrix}
 K_\nu(e^{i\pi}z)&K_\nu(z)\\
 -K_\nu'(e^{i\pi}z)&K_\nu'(z)
 \end{pmatrix},&-\pi<\arg z<0,\\[2mm]
 \begin{pmatrix}
 K_\nu(e^{-i\pi}z)&K_\nu(z)\\
 -K_\nu'(e^{-i\pi}z)&K_\nu'(z)
 \end{pmatrix}(-\sigma_3),&0<\arg z<\pi,
 \end{cases}
 \end{aligned}
\end{equation}
where $\sqrt z$ is the principal square root. The factors $e^{\pm i\pi}$
specify continuation by increasing or decreasing $\arg z$ by $\pi$,
respectively. The matrix $\Phi^{(\mathrm B)}_\nu$ satisfies the following RH problem;
cf.\ \cite{IP,Vanlessen2003}.
\begin{rhproblem}
\begin{enumerate}
\item $\Phi^{(\mathrm B)}_\nu$ is analytic in $\mathbb C\setminus\mathbb R$.
Let $\Sigma_1=(0,\infty)$ and $\Sigma_2=(-\infty,0)$, both oriented away
from the origin; see Figure~\ref{fig:app-bessel-contour}.
\item The boundary values satisfy
\begin{equation}
 \Phi^{(\mathrm B)}_{\nu,+}(z)=\Phi^{(\mathrm B)}_{\nu,-}(z)J_k,\qquad z\in\Sigma_k,\quad k=1,2,
\end{equation}
where
\begin{equation}\label{eq:app-bessel-jumps}
 J_1=\begin{pmatrix}1&0\\-2\cos(\pi\nu)&1\end{pmatrix},\qquad
 J_2=\begin{pmatrix}1&2\cos(\pi\nu)\\0&1\end{pmatrix}.
\end{equation}
\item As $z\to\infty$,
\begin{equation}\label{eq:app-bessel-infinity}
 \Phi^{(\mathrm B)}_\nu(z)=\left(I_2+O(z^{-1})\right)e^{z\sigma_3}.
\end{equation}
\item As $z\to0$, the model has the factorization
\begin{equation}\label{eq:app-bessel-origin}
 \Phi^{(\mathrm B)}_\nu(z)=\Phi^{(\mathrm B,0)}_\nu(z)z^{(1/2-\nu)\sigma_3}
 \begin{cases}
 \begin{pmatrix}
 2^{\nu-1}\Gamma(\nu)e^{-\pi i\nu}&2^{\nu-1}\Gamma(\nu)\\
 2^{-\nu}\nu\Gamma(-\nu)e^{\pi i\nu}&2^{-\nu}\nu\Gamma(-\nu)
 \end{pmatrix},&-\pi<\arg z<0,\\[2mm]
 \begin{pmatrix}
 -2^{\nu-1}\Gamma(\nu)e^{\pi i\nu}&2^{\nu-1}\Gamma(\nu)\\
 -2^{-\nu}\nu\Gamma(-\nu)e^{-\pi i\nu}&2^{-\nu}\nu\Gamma(-\nu)
 \end{pmatrix},&0<\arg z<\pi.
 \end{cases}
\end{equation}
Here $\Phi^{(\mathrm B,0)}_\nu$ is analytic and invertible at the origin, and
$z^{1/2-\nu}$ takes the principal branch.
\end{enumerate}
\end{rhproblem}

\subsection{Parabolic cylinder parametrices}\label{app:pc-model}
For $\alpha\ne0$, let $D_\nu(z)$ denote the parabolic cylinder function
\cite[Chapter~12]{DLMF}, and define
\begin{equation}\label{eq:appendix-weber-first}
 \begin{aligned}
 \Phi^{(\mathrm{PC})}_{\alpha,\beta}(z)&=
 \begin{pmatrix}1&0\\-\frac{z}{2\alpha}&\frac1\alpha\end{pmatrix}
 \\
 &\quad\times\begin{cases}
 \begin{pmatrix}D_{\alpha\beta}(iz)&D_{-\alpha\beta-1}(z)\\
 iD'_{\alpha\beta}(iz)&D'_{-\alpha\beta-1}(z)\end{pmatrix}
 \begin{pmatrix}e^{-\frac{\pi i}{2}\alpha\beta}&0\\0&-\alpha\end{pmatrix},
 &-\frac\pi4<\arg z<0,\\[1ex]
 \begin{pmatrix}D_{\alpha\beta}(-iz)&D_{-\alpha\beta-1}(z)\\
 -iD'_{\alpha\beta}(-iz)&D'_{-\alpha\beta-1}(z)\end{pmatrix}
 \begin{pmatrix}e^{\frac{\pi i}{2}\alpha\beta}&0\\0&-\alpha\end{pmatrix},
 &0<\arg z<\frac\pi2,\\[1ex]
 \begin{pmatrix}D_{\alpha\beta}(-iz)&D_{-\alpha\beta-1}(-z)\\
 -iD'_{\alpha\beta}(-iz)&-D'_{-\alpha\beta-1}(-z)\end{pmatrix}
 \begin{pmatrix}e^{\frac{\pi i}{2}\alpha\beta}&0\\0&\alpha e^{-\pi i\alpha\beta}\end{pmatrix},
 &\frac\pi2<\arg z<\pi,\\[1ex]
 \begin{pmatrix}D_{\alpha\beta}(iz)&D_{-\alpha\beta-1}(-z)\\
 iD'_{\alpha\beta}(iz)&-D'_{-\alpha\beta-1}(-z)\end{pmatrix}
 \begin{pmatrix}e^{\frac{3\pi i}{2}\alpha\beta}&0\\0&\alpha e^{-\pi i\alpha\beta}\end{pmatrix},
 &\pi<\arg z<\frac{3\pi}2,\\[1ex]
 \begin{pmatrix}D_{\alpha\beta}(iz)&D_{-\alpha\beta-1}(z)\\
 iD'_{\alpha\beta}(iz)&D'_{-\alpha\beta-1}(z)\end{pmatrix}
 \begin{pmatrix}e^{\frac{3\pi i}{2}\alpha\beta}&0\\0&-\alpha e^{-2\pi i\alpha\beta}\end{pmatrix},
 &\frac{3\pi}2<\arg z<\frac{7\pi}4.
 \end{cases}
 \end{aligned}
\end{equation}
We include $\alpha=0$ by continuity. The apparent singularities in
the first column are removable, since
$D_\nu'(w)+(w/2)D_\nu(w)=\nu D_{\nu-1}(w)$ gives
\[
 \alpha^{-1}(\partial_z-z/2)D_{\alpha\beta}(\pm iz)
   =\pm i\beta D_{\alpha\beta-1}(\pm iz).
\]
In the second column the explicit factor $\alpha$ cancels the
denominator. The sectorial matrices and their inverses are therefore
holomorphic at $\alpha=0$ (the determinant is one). This applies
to \eqref{eq:weber-coeff} at $\rho=0$.
The matrix $\Phi^{(\mathrm{PC})}_{\alpha,\beta}$ satisfies the following RH problem;
cf.\ \cite{FIKN,IP}.
\begin{rhproblem}
\begin{enumerate}
\item $\Phi^{(\mathrm{PC})}_{\alpha,\beta}$ is analytic in $\mathbb C\setminus\bigcup_{k=1}^5\Sigma_k$,
where $\Sigma_k$ is oriented away from the origin and has argument
$0,\pi/2,\pi,3\pi/2,7\pi/4$ for $k=1,2,3,4,5$, respectively; see
Figure~\ref{fig:app-weber-contours}.
\item The boundary values satisfy
\begin{equation}
 \Phi^{(\mathrm{PC})}_{\alpha,\beta,+}(z)=
 \Phi^{(\mathrm{PC})}_{\alpha,\beta,-}(z)J_k,\qquad z\in\Sigma_k,\quad k=1,\ldots,5,
\end{equation}
where
\begin{equation}\label{eq:appendix-weber-first-jumps}
 \begin{gathered}
 J_1=\begin{pmatrix}1&0\\-\dfrac{i\beta\sqrt{2\pi}}{\Gamma(1-\alpha\beta)}&1\end{pmatrix},\quad
 J_2=\begin{pmatrix}1&\dfrac{e^{-\pi i\alpha\beta}\alpha\sqrt{2\pi}}{\Gamma(1+\alpha\beta)}\\0&1\end{pmatrix},\quad
 J_3=\begin{pmatrix}1&0\\\dfrac{i e^{2\pi i\alpha\beta}\beta\sqrt{2\pi}}{\Gamma(1-\alpha\beta)}&1\end{pmatrix},\\[2mm]
 J_4=\begin{pmatrix}1&-\dfrac{e^{-3\pi i\alpha\beta}\alpha\sqrt{2\pi}}{\Gamma(1+\alpha\beta)}\\0&1\end{pmatrix},\quad
 J_5=\begin{pmatrix}e^{-2\pi i\alpha\beta}&0\\0&e^{2\pi i\alpha\beta}\end{pmatrix}.
 \end{gathered}
\end{equation}
\item As $z\to\infty$,
\begin{equation}\label{eq:appendix-weber-asymptotic}
 \Phi^{(\mathrm{PC})}_{\alpha,\beta}(z)=\left(I_2+\frac1z
 \begin{pmatrix}0&-\alpha\\\beta&0\end{pmatrix}+O(z^{-2})\right)
 z^{\alpha\beta\sigma_3}e^{z^2\sigma_3/4},
\end{equation}
where the cut for $z^{\alpha\beta}$ is $\arg z=-\pi/4$.
\item $\Phi^{(\mathrm{PC})}_{\alpha,\beta}$ is bounded as $z\to0$.
\end{enumerate}
\end{rhproblem}
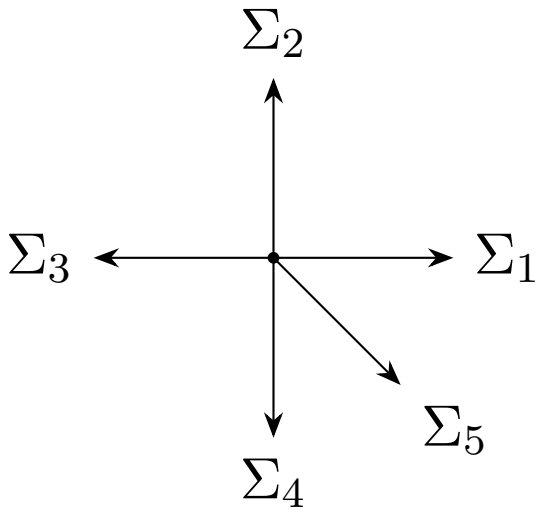
\begin{figure}[htbp]
\centering
\begin{tikzpicture}[>=Stealth,scale=0.85]
 \draw[->] (0,0)--(0:1.4) node[right] {$\Sigma_1$};
 \draw[->] (0,0)--(90:1.4) node[above] {$\Sigma_2$};
 \draw[->] (0,0)--(180:1.4) node[left] {$\Sigma_3$};
 \draw[->] (0,0)--(270:1.4) node[below] {$\Sigma_4$};
 \draw[->] (0,0)--(315:1.4) node[below right] {$\Sigma_5$};
 \fill (0,0) circle (1.3pt);
\end{tikzpicture}
\caption{Jump contour for the parabolic-cylinder parametrix.}
\label{fig:app-weber-contours}
\end{figure}

\subsection{Confluent hypergeometric parametrix}\label{app:whittaker-model}
For $n>2$ and $\alpha\ne0$, put
\begin{equation}
 \mu=\frac{n-1}{2n},\qquad \nu=\frac{\alpha\beta}{2}+\frac1{2n}.
\end{equation}
Let $W_{\kappa,\mu}$ be the Whittaker function \cite[Chapter~13]{DLMF},
and define
\begin{equation}
 \mathcal W_{a,b}(z)=
 \begin{pmatrix}
 W_{\nu,\mu}(e^{a\pi i}z^2/2)&W_{-\nu,\mu}(e^{b\pi i}z^2/2)\\
 -zW_{\nu,\mu}'(e^{a\pi i}z^2/2)&zW_{-\nu,\mu}'(e^{b\pi i}z^2/2)
 \end{pmatrix},
\end{equation}
where the primes denote derivatives with respect to the argument.
The arguments of the two Whittaker functions are continued with
arguments $2\arg z+a\pi$ and $2\arg z+b\pi$, respectively, without
reduction modulo $2\pi$. Define
\begin{equation}\label{eq:appendix-whittaker-explicit}
 \begin{aligned}
 \Phi^{(\mathrm W)}_{\alpha,\beta}(z)&=\frac1{\sqrt z}
 \begin{pmatrix}1&0\\-\dfrac{z}{2\alpha}-\dfrac1{n\alpha z}&\dfrac1\alpha\end{pmatrix}
 \\
 &\quad\times\begin{cases}
 \mathcal W_{1,2}(z)2^{\nu\sigma_3}
 \operatorname{diag}(e^{-i\pi\nu},-\alpha e^{2\pi i\nu}),
 &-3\pi/4<\arg z<-\pi/2,\\
 \mathcal W_{1,0}(z)2^{\nu\sigma_3}
 \operatorname{diag}(e^{-i\pi\nu},-\alpha),
 &-\pi/2<\arg z<0,\\
 \mathcal W_{-1,0}(z)2^{\nu\sigma_3}
 \operatorname{diag}(e^{i\pi\nu},-\alpha),
 &0<\arg z<\pi/2,\\
 \mathcal W_{-1,-2}(z)2^{\nu\sigma_3}
 \operatorname{diag}(e^{i\pi\nu},-\alpha e^{-2\pi i\nu}),
 &\pi/2<\arg z<\pi,\\
 \mathcal W_{-3,-2}(z)2^{\nu\sigma_3}
 \operatorname{diag}(-e^{3\pi i\nu},\alpha e^{-2\pi i\nu}),
 &\pi<\arg z<5\pi/4.
 \end{cases}
 \end{aligned}
\end{equation}
Here $\sqrt z$ is the principal square root, with $-\pi<\arg z<\pi$.
The matrix satisfies the differential equation
\begin{equation}\label{eq:Whittaker-ODE}
 \frac{d\Phi^{(\mathrm W)}_{\alpha,\beta}}{dz}
 =\left[\left(\frac z2+\frac\theta z\right)\sigma_3
       +\begin{pmatrix}0&\alpha\\\beta&0\end{pmatrix}\right]
 \Phi^{(\mathrm W)}_{\alpha,\beta}.
\end{equation}
The matrix $\Phi^{(\mathrm W)}_{\alpha,\beta}$ satisfies the following RH problem;
cf.\ \cite{DIK-FH,ItsKrasovsky,IP}.
\begin{rhproblem}
\begin{enumerate}
\item $\Phi^{(\mathrm W)}_{\alpha,\beta}$ is analytic in $\mathbb C\setminus\bigcup_{k=1}^5\Sigma_k$,
where $\Sigma_k$ is oriented away from the origin and has argument
$0,\pi/2,\pi,3\pi/2,5\pi/4$ for $k=1,2,3,4,5$, respectively; see
Figure~\ref{fig:app-whittaker-contour}.
\item The boundary values satisfy
\begin{equation}
 \Phi^{(\mathrm W)}_{\alpha,\beta,+}(z)=
 \Phi^{(\mathrm W)}_{\alpha,\beta,-}(z)J_k,\qquad z\in\Sigma_k,\quad k=1,\ldots,5,
\end{equation}
where
\begin{equation}\label{eq:appendix-whittaker-jumps}
 \begin{gathered}
 J_1=\begin{pmatrix}1&0\\
 \dfrac{i\pi 2^{1+2\nu}}{\alpha\Gamma(\frac1{2n}-\nu)\Gamma(\frac{2n-1}{2n}-\nu)}&1\end{pmatrix},\quad
 J_2=\begin{pmatrix}1&\dfrac{i\pi\alpha e^{-2\pi i\nu}2^{1-2\nu}}{\Gamma(\frac1{2n}+\nu)\Gamma(\frac{2n-1}{2n}+\nu)}\\0&1\end{pmatrix},\\[2mm]
 J_3=\begin{pmatrix}1&0\\
 \dfrac{i\pi 2^{1+2\nu}e^{4\pi i\nu}}{\alpha\Gamma(\frac1{2n}-\nu)\Gamma(\frac{2n-1}{2n}-\nu)}&1\end{pmatrix},\quad
 J_4=\begin{pmatrix}1&\dfrac{i\pi\alpha e^{2\pi i\nu}2^{1-2\nu}}{\Gamma(\frac1{2n}+\nu)\Gamma(\frac{2n-1}{2n}+\nu)}\\0&1\end{pmatrix},\\[2mm]
 J_5=\begin{pmatrix}e^{i\pi(1-4\nu)}&0\\0&e^{-i\pi(1-4\nu)}\end{pmatrix}.
 \end{gathered}
\end{equation}
\item As $z\to\infty$,
\begin{equation}\label{eq:appendix-whittaker-infinity}
 \Phi^{(\mathrm W)}_{\alpha,\beta}(z)=\left(I_2+\frac1z
 \begin{pmatrix}0&-\alpha\\\beta&0\end{pmatrix}+O(z^{-2})\right)
 z^{(2\nu-1/2)\sigma_3}e^{z^2\sigma_3/4},
\end{equation}
where $z^{2\nu-1/2}$ has its cut along $\arg z=-3\pi/4$.
\item In the sector $0<\arg z<\pi/2$, as $z\to0$,
\begin{equation}\label{eq:appendix-whittaker-origin}
 \Phi^{(\mathrm W)}_{\alpha,\beta}(z)=H_{\alpha,\beta}(z)
 z^{-(n-2)\sigma_3/(2n)}E_{1,\alpha,\beta},
\end{equation}
where $H_{\alpha,\beta}$ is analytic and invertible at the origin. The
local behavior in the remaining sectors follows from the jumps.
\end{enumerate}
\end{rhproblem}
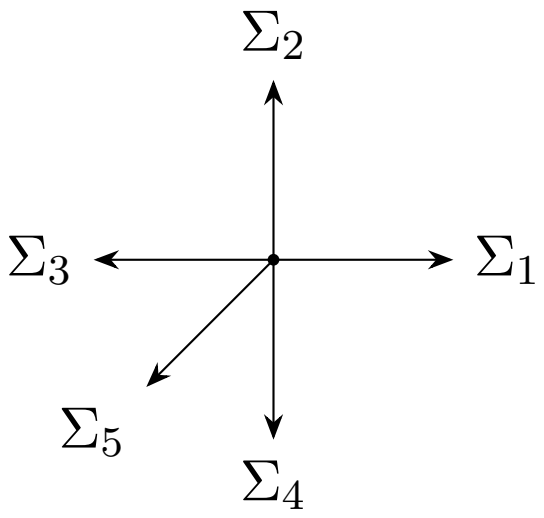
\begin{figure}[htbp]
\centering
\begin{tikzpicture}[>=Stealth,scale=0.85]
 \draw[->] (0,0)--(0:1.4) node[right] {$\Sigma_1$};
 \draw[->] (0,0)--(90:1.4) node[above] {$\Sigma_2$};
 \draw[->] (0,0)--(180:1.4) node[left] {$\Sigma_3$};
 \draw[->] (0,0)--(270:1.4) node[below] {$\Sigma_4$};
 \draw[->] (0,0)--(225:1.4) node[below left] {$\Sigma_5$};
 \fill (0,0) circle (1.3pt);
\end{tikzpicture}
\caption{Jump contour for the confluent hypergeometric parametrix.}
\label{fig:app-whittaker-contour}
\end{figure}
The analytic prefactor is normalized by $H_{\alpha,\beta}(0)=I_2$,
and $\det E_{1,\alpha,\beta}=1$, with
\begin{equation}\label{eq:appendix-whittaker-connection}
 E_{1,\alpha,\beta}=\!
 \begin{pmatrix}
 \dfrac{2^{\nu-1/(2n)}\Gamma(1-1/n)e^{\pi i(\nu-1/(2n))}}
 {\Gamma(1-1/(2n)-\nu)}&
 -\dfrac{\alpha 2^{-\nu-1/(2n)}\Gamma(1-1/n)}
 {\Gamma(1-1/(2n)+\nu)}\\[2mm]
 \dfrac{2(n-1)2^{\nu-1+1/(2n)}\Gamma(1/n-1)
 e^{\pi i(\nu-1+1/(2n))}}
 {n\alpha\Gamma(1/(2n)-\nu)}&
 -\dfrac{2(n-1)2^{-\nu-1+1/(2n)}\Gamma(1/n-1)}
 {n\Gamma(1/(2n)+\nu)}
 \end{pmatrix}.
\end{equation}
The reciprocal gamma factors are understood by analytic continuation.

\section{Supplementary proofs and estimates}\label{app:positive-jumps}

\subsection{Airy estimates for the auxiliary functions}
\begin{lemma}\label{lem:right-tail-airy}
Fix $n\ge2$ and let $u,a_k,b_j,r_j$ be the scalar and auxiliary
functions in Proposition~\ref{prop:forced-branch}. For every fixed
$j\ge0$, as $t\to+\infty$,
\begin{equation}\label{eq:app-right-tail-Airy}
 u(t)-\Ai(t)=O(t^C\Ai(t)^3),\qquad
 r_{j+1}(t)-(-\partial_t)^j\Ai(t)=O(t^C\Ai(t)^3),
\end{equation}
with the same exponential bounds after any fixed number of derivatives,
possibly with a larger $C$. Moreover,
$b_j(t)=\delta_{j0}+O(t^C\Ai(t)^2)$.
\end{lemma}
\begin{proof}
The Airy Green formula for \eqref{intro:HM} is
\begin{equation}
 u(t)-\Ai(t)=2\pi\int_t^\infty
 \bigl(\Ai(t)\operatorname{Bi}(v)-\operatorname{Bi}(t)\Ai(v)\bigr)u(v)^3\,dv,
\end{equation}
where $\operatorname{Bi}$ is the second Airy solution. Since
$u(v)\sim\Ai(v)$, the Airy bounds give the first estimate in
\eqref{eq:app-right-tail-Airy}; differentiating the integral and using
\eqref{intro:HM} gives the corresponding derivative bounds. The
recurrence \eqref{eq:sec52-ratio} then gives the estimate for
$r_{j+1}$ and its derivatives. Together with \eqref{eq:forced-class}
and \eqref{eq:sec52-ab}, these bounds give the estimate for $b_j$.
\end{proof}

\subsection{Volterra estimates on the positive tail}\label{app:right-tail-volterra}
\begin{lemma}\label{lem:right-tail-volterra}
Fix $n\ge2$ and let $a_k$ be the auxiliary coefficients in
Proposition~\ref{prop:forced-branch}.
For each fixed $N\ge0$, let $S_N$ be defined by
\eqref{eq:right-tail-truncated-vector}. Then
\begin{equation}\label{eq:app-right-tail-vector-remainder}
 \left\|\left(t^{-(n-2-k)/2}a_k(t)\right)_{k=0}^{n-2}-S_N(t)\right\|
 =O\!\left(\Ai(t)t^{-(n-1)/2-3(N+1)/2}\right).
\end{equation}
The same estimate holds for the first variation
\eqref{eq:scalar-linearized-volterra}. In addition, for $q=0,1$,
\begin{equation}\label{eq:app-right-tail-differentiated-remainder}
 \frac{d^q}{dt^q}\left(\xi_k(t)-\sum_{j=0}^{N}c_{k,j}t^{-3j/2}\right)
 =O\!\left(t^{-3(N+1)/2-q}\right),\qquad 0\le k\le n-2.
\end{equation}
The constants in these estimates may depend on the fixed indices.
\end{lemma}
\begin{proof}
Let $x=(t^{-(n-2-k)/2}a_k)_{k=0}^{n-2}$, as in
\eqref{eq:forced-scaled-system}. For $n=2$ this is a scalar
equation with $m=0$, $D=0$ and propagator $\Phi=1$, so the same
estimates apply with empty sums. By that equation,
\eqref{eq:forced-class}, and Lemma~\ref{lem:right-tail-airy}, we have
\begin{equation}\label{eq:app-volterra-scaled-forcing}
 x'(t)-D(t)x(t)
 =\frac{n-1}{n}\Ai(t)t^{-(n-2)/2}e_0
 +O(t^C\Ai(t)^3).
\end{equation}
On the other hand, the coefficient equations
\eqref{eq:right-tail-coefficient-recurrence} and the definition
\eqref{eq:right-tail-truncated-vector} give
\begin{equation}\label{eq:app-volterra-truncation-residual}
 S_N'(t)-D(t)S_N(t)
 =\frac{n-1}{n}\Ai(t)t^{-(n-2)/2}e_0
 +O\!\left(\Ai(t)t^{-(n-2)/2-3(N+1)/2}\right).
\end{equation}
Applying the Volterra equation \eqref{eq:forced-volterra} and the
propagator estimate \eqref{eq:forced-propagator-bound} to the difference,
we obtain
\begin{equation}\label{eq:app-volterra-integral-estimate}
 \begin{aligned}
 \|x(t)-S_N(t)\|\le C\int_t^\infty &\left(\frac vt\right)^C
 e^{\frac{2(n-2)}{3n}(v^{3/2}-t^{3/2})}\\
 &\times\left(\Ai(v)v^{-(n-2)/2-3(N+1)/2}
       +v^C\Ai(v)^3\right)dv.
 \end{aligned}
\end{equation}
Since $(n-2)/n<1$, the Airy decay dominates the exponential factor in
the integral. Thus integration gains a factor $t^{-1/2}$ and gives
\eqref{eq:app-right-tail-vector-remainder}. The first variation
\eqref{eq:scalar-linearized-volterra} has the same leading forcing, so
the same estimate holds for it.

For the differentiated remainder, use
\eqref{eq:app-right-tail-vector-remainder} with $N+1$ in place of $N$.
By \eqref{eq:app-volterra-scaled-forcing} and
\eqref{eq:app-volterra-truncation-residual}, with $D(t)=O(t^{1/2})$,
division by $\Ai(t)t^{-(n-1)/2}$ gives
\begin{equation}\label{eq:app-volterra-derivative-estimate}
 \frac{d}{dt}\left(\xi_k(t)-\sum_{j=0}^{N+1}c_{k,j}t^{-3j/2}\right)
 =O\!\left(t^{-3(N+1)/2-1}\right).
\end{equation}
Removing the $(N+1)$st term proves
\eqref{eq:app-right-tail-differentiated-remainder}
for $q=1$; the case $q=0$ follows directly from
\eqref{eq:app-right-tail-vector-remainder} and
\eqref{eq:right-tail-scaled-definitions}.
\end{proof}

\subsection{Proof of Lemma~\ref{lem:physical-meromorphic}}
\begin{proof}[Proof of Lemma~\ref{lem:physical-meromorphic}]
At the physical coupling,
\begin{equation}
 e^{-2\pi i\Lambda_{1/n}}=e^{-2\pi i/n}I_n,
\end{equation}
since the exceptional exponent differs from the others by an integer.
Thus the formal jump at infinity is central. Use a fixed small circle
about the origin. Outside it normalize by
$\Psi e^{-\Theta}z^{-I_2\otimes\Lambda_{1/n}}$; inside each sector use
$\Psi E_j^{-1}z^{\theta\diag(I_n,-I_n)}$. The cyclic condition makes the
piecewise circle jumps compatible. The remaining ray jumps are
unipotent matrices multiplied by fixed powers of $z$ and the factors
$e^{\pm i(z^3/3+tz)}$. On the prescribed Stokes rays they decay like
$e^{-c|z|^3+C_K|z|}$ uniformly for $t$ in every compact subset $K$ of
$\mathbb C$. The circle jumps are bounded and entire in $t$.

Zhou's Fredholm formulation on this fixed contour gives an
operator-norm analytic family of Fredholm operators \cite{Zhou}. Its
index is zero, since it is invertible at the assumed solvable point.
The analytic Fredholm theorem therefore gives a meromorphic inverse,
with a discrete exceptional set, on the connected $t$-plane. The
coefficient at infinity and $q,p$ are meromorphic extractions. The
cyclic-coordinate formulas are rational in these matrices, so $P,V$
are meromorphic wherever their cyclic determinant does not vanish;
that determinant is not identically zero by hypothesis. Finally, the
RH normalization gives uniqueness at a solvable point, so the two tail
solutions are restrictions of this same continuation.
\end{proof}

\end{document}